\documentclass[11pt,a4paper]{article}

\usepackage[margin=1.05in]{geometry}
\usepackage[utf8]{inputenc}
\usepackage[T1]{fontenc}
\usepackage{amsmath,amssymb,amsthm,mathtools}
\usepackage[expansion=false]{microtype}
\usepackage{xcolor}
\definecolor{linkblue}{rgb}{0.05,0.25,0.55}
\usepackage[colorlinks=true,linkcolor=linkblue,citecolor=linkblue,urlcolor=linkblue]{hyperref}
\usepackage[shortlabels]{enumitem}
\usepackage{booktabs}
\usepackage{tikz}
\usetikzlibrary{arrows.meta,positioning}
\newtheorem{mainthm}{Theorem}

\newtheorem{theorem}{Theorem}[section]
\newtheorem{thm}[theorem]{Theorem}
\newtheorem{proposition}[theorem]{Proposition}
\newtheorem{lemma}[theorem]{Lemma}
\newtheorem{corollary}[theorem]{Corollary}

\newtheorem{conjecture}[theorem]{Conjecture}
\theoremstyle{definition}
\newtheorem{dfn}[theorem]{Definition}
\newtheorem{remark}[theorem]{Remark}
\newtheorem{example}[theorem]{Example}

\DeclareMathOperator{\tr}{tr}
\DeclareMathOperator{\Sym}{Sym}
\DeclareMathOperator{\sym}{sym}
\DeclareMathOperator{\Ric}{Ric}
\DeclareMathOperator{\scal}{scal}
\DeclareMathOperator{\sect}{sec}

\DeclareMathOperator{\Cov}{Cov}
\newcommand{\grad}{\operatorname{grad}}
\newcommand{\R}{\mathbb{R}}
\newcommand{\set}[1]{\mathbb{#1}}
\newcommand{\E}{\mathbb{E}}
\newcommand{\Pos}{\mathcal{P}}
\newcommand{\M}{\mathcal{M}}
\newcommand{\norm}[1]{\left\lVert #1 \right\rVert}
\newcommand{\abs}[1]{\left\lvert #1 \right\rvert}
\newcommand{\ip}[2]{\langle #1, #2\rangle}
\newcommand{\hA}{\widehat{A}}
\newcommand{\ds}{\displaystyle}

\author{%
  Benjam\'in Cort\'es Oyarce\thanks{Facultad de Matem\'aticas, Pontificia
  Universidad Cat\'olica de Chile, Santiago, Chile.
  Email: \texttt{bicortes@uc.cl}}
  \and
  Mircea Petrache\thanks{Facultad de Matem\'aticas and Instituto de Ingenier\'ia
  Matem\'atica y Computacional, Pontificia Universidad Cat\'olica de Chile,
  Santiago, Chile; and Centro Nacional de Inteligencia Artificial (CenIA),
  Santiago, Chile. Email: \texttt{mpetrache@mat.uc.cl}.}%
}

\title{\bf Sectional curvature of the Fisher-Rao metric:\\ Gaussian models, exponential families\\ and Gaussian mixtures}
\date{}

\begin{document}
\maketitle

\begin{abstract}
\noindent
We study the sectional curvature of the Fisher-Rao metric on multivariate Gaussians, exponential families and Gaussian mixtures. For the manifold $\M_d$ of nondegenerate Gaussians on $\R^d$, we give a basis-free form of the curvature tensor of Skovgaard and Andai, and identify it with the Gauss equation of the Calvo-Oller hypersurface embedding $\M_d\hookrightarrow\Pos_{d+1}$. For $d\geq2$, the sectional curvatures at every point fill exactly $[-1,\tfrac27]$; we classify the extremal planes and show that all positive curvature is extrinsic. These bounds are not universal: every real number is a sectional curvature of some two-parameter natural exponential family generated by a finitely supported measure. Curvature is, however, controlled by skewness: if $\gamma(\theta)$ is the largest absolute skewness of a linear combination of the sufficient statistic under $p_\theta$, all sectional curvatures at $\theta$ lie in $[-\frac14\gamma(\theta)^2,\frac12\gamma(\theta)^2]$, and in $[-\frac1{16}\gamma(\theta)^2,\frac12\gamma(\theta)^2]$ for two-parameter families, with sharp constants. For Gaussians $\gamma\equiv2\sqrt2$, and the univariate normal family attains the lower bound everywhere. We also study the two-parameter families attaining this lower bound and bound the scalar curvature in terms of $\gamma$: sharply from below in every dimension, and from above by a bound sharp exactly in dimensions $2,5,8,14,26$. For mixtures of $n$ Gaussians with means separated by at least $S$, the Fisher metric converges with all derivatives, at rate $e^{-\kappa S^2}$, to an explicit multiply warped product of $n$ copies of $\M_d$ over an orthant of a round sphere; we compute its curvature tensor, whose sectional curvatures fill an interval determined by the lightest component.
\end{abstract}

\tableofcontents

\section{Introduction}

The Fisher-Rao metric turns a parametric family of probability distributions into a Riemannian manifold \cite{Rao1945,AmariNagaoka2000,ay2017information}. For univariate Gaussians this manifold is, up to a constant factor, the hyperbolic plane: normal densities become points of the Poincar\'e half-plane (after rescaling the mean by $1/\sqrt2$), and the Fisher-Rao distance between two of them is measured along a semicircle, or along a vertical line when their means agree. This picture has become a standard way of visualising and computing statistical distances \cite{AtkinsonMitchell1981,CostaSantosStrapasson2015}. In higher dimensions, and beyond Gaussians, the corresponding geometry is much less understood (for instance, no closed form is known for the Fisher-Rao distance between multivariate Gaussians \cite{PineleStrapassonCosta2020,Nielsen2023a}), although it is relevant in machine learning, where many methods work, often implicitly, on families of Gaussian or Gaussian-mixture distributions. Variational autoencoders encode data points as Gaussians \cite{KingmaWelling2014,RezendeMohamedWierstra2014}, and the pullback of the Fisher-Rao metric has been used to study their latent spaces \cite{ArvanitidisGonzalezDuque2022}; diffusion and flow-matching models move along paths of Gaussian mixtures \cite{SohlDickstein2015,HoJainAbbeel2020,Song2021,Lipman2023}; and natural-gradient and information-geometric optimisation methods use the Fisher-Rao geometry of Gaussian families \cite{Amari1998,Martens2020,OllivierArnoldAugerHansen2017,KhanRue2023,LinSchmidtKhan2020,ChenHuangHuangReichStuart2023}. When such problems are treated by Riemannian first-order methods, complexity bounds depend on bounds for the sectional curvature and, for some methods, on its covariant derivative \cite{ZhangSra2016,CriscitielloBoumal2022,Boumal2023}.For the most basic family, nondegenerate Gaussians on $\R^d$, the curvature has been known in coordinates since Skovgaard \cite{Skovgaard1984}, and it takes both signs \cite[Thm.~2.2]{Skovgaard1984}, \cite{SatoSugawaKawaguchi1979}; its exact range, however, does not seem to have been determined, and beyond Gaussians even its order of magnitude is not understood in general.

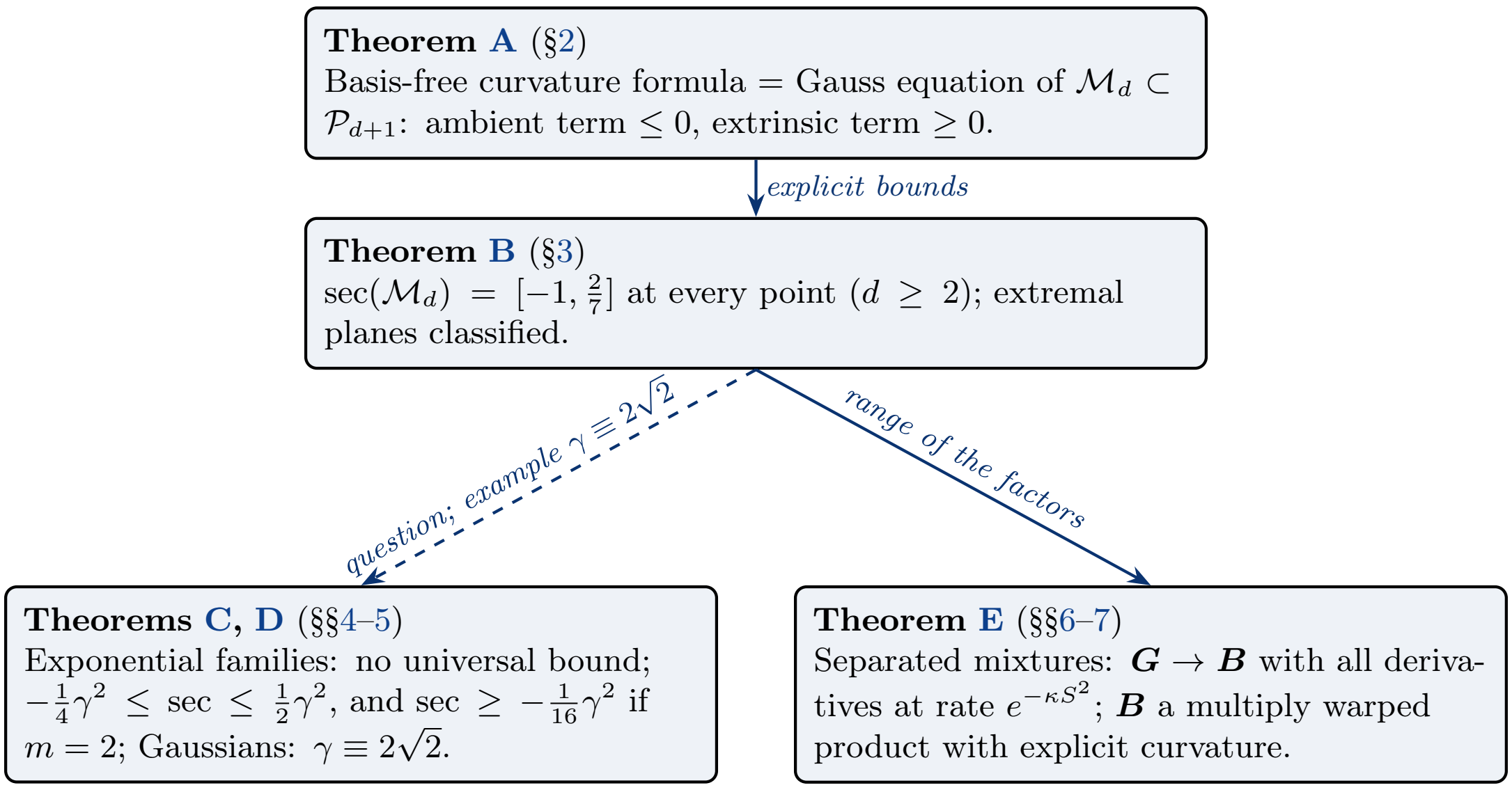
\begin{figure}[t]
\centering
\begin{tikzpicture}[
  main/.style={draw, rounded corners=3pt, thick, fill=linkblue!7, align=left, inner sep=5pt, font=\footnotesize, anchor=north},
  arr/.style={-{Stealth[length=2.2mm]}, thick, linkblue!80!black},
  lab/.style={font=\scriptsize\itshape, align=left, inner sep=2pt}]
\node[main, text width=8.2cm] (A) at (0,0) {\textbf{Theorem~\ref{thm:A}} (\S\ref{sec:geometry})\\ Basis-free curvature formula $=$ Gauss equation of $\M_d\subset\Pos_{d+1}$: ambient term $\le0$, extrinsic term $\ge0$.};
\node[main, text width=8.2cm] (B) at (0,-2.0) {\textbf{Theorem~\ref{thm:D}} (\S\ref{sec:range})\\ $\sect(\M_d)=[-1,\tfrac27]$ at every point ($d\ge2$); extremal planes classified.};
\node[main, text width=6.4cm] (C) at (-3.75,-5.5) {\textbf{Theorems~\ref{thm:no cota}, \ref{thm:cota asimetria}} (\S\S\ref{sec:exp}--\ref{sec:exp2})\\ Exponential families: no universal bound; $-\tfrac14\gamma^2\le\sect\le\tfrac12\gamma^2$, and $\sect\ge-\tfrac1{16}\gamma^2$ if $m=2$; Gaussians: $\gamma\equiv2\sqrt2$.};
\node[main, text width=6.4cm] (E) at (3.75,-5.5) {\textbf{Theorem~\ref{thm:mix}} (\S\S\ref{sec:mixtures}--\ref{sec:limit})\\ Separated mixtures: $\boldsymbol G\to\boldsymbol B$ with all derivatives at rate $e^{-\kappa S^2}$; $\boldsymbol B$ a multiply warped product with explicit curvature.};
\draw[arr] (A) -- node[lab, right]{explicit bounds} (B);
\draw[arr, dashed] (B.south) -- node[lab, above, sloped, pos=0.6]{question; example $\gamma\equiv2\sqrt2$} (C.north);
\draw[arr] (B.south) -- node[lab, above, sloped]{range of the factors} (E.north);
\end{tikzpicture}
\caption{The main results and how they depend on each other. Solid arrows are logical dependencies. The dashed arrow means that Theorem~\ref{thm:D} raises the question answered by Theorems~\ref{thm:no cota} and~\ref{thm:cota asimetria}, and provides an example for them, but their proofs do not use it.}
\label{fig:summary}
\end{figure}

Our results start from this and do some first steps around the following question: \emph{how curved can a statistical model be, and what controls its curvature?} We consider the Fisher metric as the standard choice, and in that setting we first answer it exactly for Gaussians. For $d\ge2$, the sectional curvatures of the Gaussian manifold $\M_d$ fill exactly the interval $[-1,\tfrac27]$ at every point, and all positive curvature comes from a single source: the mean directions are bent into the covariance directions, and this bending appears as the extrinsic term of an isometric embedding of $\M_d$ as a hypersurface of a symmetric space of nonpositive curvature (Theorems~\ref{thm:A} and~\ref{thm:D}). While the answer for Gaussians is clear, we find that among exponential families there is no bound for the curvature at all. What controls it is the skewness of the sufficient statistic, through sharp two-sided bounds (Theorems~\ref{thm:no cota} and~\ref{thm:cota asimetria}). For two-parameter families the lower bound is attained at every point by the univariate normal family; in this sense the univariate normal family is extremal and the multivariate ones are not. Finally we leave exponential families and turn to a class of mixtures in which the answer is clear-cut. For Gaussian mixtures with well-separated components the Fisher metric inherits the Gaussian constants, shifted by $\frac14$ and rescaled by the inverse weights, up to exponentially small errors, so that the lightest component determines the range of the curvature (Theorem~\ref{thm:mix}). Figure~\ref{fig:summary} shows how our results depend on each other.

\subsection{Setting and conventions}\label{subsec:conventions}

Let $\Pos_d$ be the open cone of positive definite matrices in the space $\Sym(d)$ of real symmetric $d\times d$ matrices. We identify nondegenerate Gaussians on $\R^d$ with the points of $\M_d=\R^d\times\Pos_d$, of dimension $\frac{d(d+3)}2$, and tangent vectors with pairs $(u,H)\in\R^d\times\Sym(d)$. The Fisher-Rao metric is the classical \cite{Rao1945,Skovgaard1984,AmariNagaoka2000}
\begin{equation}\label{eq:metric}
g_{(\mu,\Sigma)}\big((u,H),(v,K)\big)\;=\;u^{\!\top}\Sigma^{-1}v\;+\;\tfrac12\tr\big(\Sigma^{-1}H\Sigma^{-1}K\big).
\end{equation}
For $d=1$ this is the hyperbolic plane of curvature $-\frac12$ \cite{AtkinsonMitchell1981}, and each fibre $\{\mu\}\times\Pos_d$ is totally geodesic and isometric to $\Pos_d$ with one half of the affine-invariant metric, a symmetric space with $\sect\in[-1,0]$ \cite{Skovgaard1984,CalvoOller1990,Bhatia2007}. We use
\[
R(X,Y)Z=\nabla_X\nabla_YZ-\nabla_Y\nabla_XZ-\nabla_{[X,Y]}Z,\qquad
\sect(X,Y)=\frac{g(R(X,Y)Y,X)}{\abs{X}^2\abs{Y}^2-\ip{X}{Y}^2},
\]
so that the unit sphere has $\sect\equiv1$, and write $R(X,Y,Z,W)=g(R(X,Y)Z,W)$. On $\R^d$ we use the Euclidean $\ip{\cdot}{\cdot}$ and $\abs{\cdot}$; $\norm{A}^2=\tr(A^{\!\top}A)$ is the Frobenius norm, $\sym(A)=\frac12(A+A^{\!\top})$, $[H,K]=HK-KH$, and $o=(0,I_d)$ is the standard Gaussian. In Sections~\ref{sec:geometry} and~\ref{sec:range}, $X=(u,H)$ and $Y=(v,K)$ are tangent vectors at $o$; since the affine group acts transitively by isometries (Proposition~\ref{prop:homog}), this is no loss of generality.

\subsection{The curvature of the Gaussian manifold}\label{subsec:results}

The curvature tensor of $\M_d$ has long been known in coordinates, but a coordinate formula is poorly suited to the question we want to answer: the range of $\sect$ is an optimisation problem over all $2$-planes, and the extremal planes need not be aligned with any coordinate system. We therefore look for an invariant description. A natural one comes from the second-moment map: if $X\sim N(\mu,\Sigma)$, then $\mathbb E\big[(X,1)(X,1)^{\!\top}\big]$ is a positive definite $(d+1)\times(d+1)$ matrix with last entry $1$, and this identifies $\M_d$ with a hypersurface of the cone $\Pos_{d+1}$, a symmetric space of nonpositive curvature.

Concretely, let $\Pos_{d+1}$ carry the metric $\tilde g_P(A,B)=\frac12\tr(P^{-1}AP^{-1}B)$, and let
\begin{equation}\label{eq:CO}
\Phi:\M_d\longrightarrow \Pos_{d+1},\qquad
\Phi(\mu,\Sigma)=\begin{pmatrix}\Sigma+\mu\mu^{\!\top} & \mu\\[2pt] \mu^{\!\top} & 1\end{pmatrix}
\end{equation}
be this second-moment map, the Calvo-Oller embedding \cite{CalvoOller1990}, so that $d\Phi_o(u,H)=\hA:=\begin{psmallmatrix} H & u\\ u^{\!\top} & 0\end{psmallmatrix}$, and similarly $\widehat B:=d\Phi_o(v,K)$.

\begin{mainthm}[Curvature formula]\label{thm:A}
For all $X=(u,H)$, $Y=(v,K)$ at $o$,
\begin{equation}\label{eq:master}
\boxed{\;R(X,Y,Y,X)=\tfrac14\Big(\abs{u}^2\abs{v}^2-\ip{u}{v}^2\Big)\;-\;\tfrac14\norm{Hv-Ku}^2\;+\;\tfrac12\ip{[H,K]u}{v}\;-\;\tfrac18\norm{[H,K]}^2 .\;}
\end{equation}
Moreover, $\Phi$ is an isometric embedding of $\M_d$ as a hypersurface of $\Pos_{d+1}$ whose shape operator at $o$, with respect to the unit normal $\sqrt2\,e_{d+1}e_{d+1}^{\!\top}$ at $\Phi(o)=I_{d+1}$, is $-\frac1{\sqrt2}$ times the projection onto the mean directions, and the Gauss equation of $\Phi$ reads
\begin{equation}\label{eq:structural}
\boxed{\;R(X,Y,Y,X)\;=\;-\tfrac18\norm{[\hA,\widehat B]}^2\;+\;\tfrac12\Big(\abs{u}^2\abs{v}^2-\ip{u}{v}^2\Big),\;}
\end{equation}
the sum of the curvature of the ambient symmetric space, which is $\le0$, and of an extrinsic term, which is $\ge0$.
\end{mainthm}

The curvature tensor of $\M_d$ is due to Skovgaard \cite[Thm.~2.1]{Skovgaard1984}, \cite{Skovgaard1981}, who gave it in components, together with the connection \cite[(2.7)]{Skovgaard1984}; see also \cite[\S3.1]{GlobkeQuirogaBarranco2021}, where it is written in matrix form, block by block \cite[(3.3)]{GlobkeQuirogaBarranco2021}, and, for a two-parameter family of metrics containing \eqref{eq:metric}, \cite[Thm.~5.1]{Andai2009}. That $\Phi$ is an isometric embedding of codimension one is due to Calvo and Oller \cite[Thm.~3.1]{CalvoOller1990}, who also computed its second fundamental form \cite[App.]{CalvoOller1990}.  What Theorem~\ref{thm:A} adds is the assembly of these blocks into a single expression \eqref{eq:master} for $R(X,Y,Y,X)$ on an arbitrary plane, and its reading \eqref{eq:structural} through the Gauss equation, which follows at once from the results of Calvo and Oller and agrees term by term with \eqref{eq:master} (Lemma~\ref{lem:hatcomm}). Together they explain where the positive curvature comes from, and they are what makes the extremal problem below tractable.

Formula \eqref{eq:structural} already shows where the difficulty lies. The ambient term is nonpositive and, by a commutator inequality, bounded below by $-1$; the extrinsic term is nonnegative and at most $\frac12$. The two terms are not independent, however: both involve the mean parts $u,v$, and the commutator $[\hA,\widehat B]$ can partially cancel the bivector $u\wedge v$ that produces the positive curvature. Pure mean planes give $\sect=\frac14$, and the question is how much more can be gained by tilting a plane towards the covariance directions. The answer is a little, but not much.

\begin{mainthm}[Exact range of the sectional curvature]\label{thm:D}
Let $d\ge 2$. At every point of $\M_d$ the set of sectional curvatures is exactly $[-1,\tfrac27]$. Moreover, at $o$ (and at any other point after transport by the isometries of Proposition~\ref{prop:homog}):
\begin{enumerate}[label=\textup{(\alph*)},leftmargin=2.2em]
\item $\sect=\tfrac27$ exactly on the planes spanned, for some orthonormal $v_1,v_2\in\R^d$, by
\[
X=\Big(\sqrt{\tfrac67}\,v_1,\ \tfrac1{\sqrt7}\big(v_1v_1^{\!\top}-v_2v_2^{\!\top}\big)\Big),
\qquad
Y=\Big(\sqrt{\tfrac67}\,v_2,\ -\tfrac1{\sqrt7}\big(v_1v_2^{\!\top}+v_2v_1^{\!\top}\big)\Big);
\]
\item $\sect\ge -1$ always;
\item $\sect=-1$ exactly on the covariance planes spanned, for some orthonormal $v_1,v_2\in\R^d$, by
\[
X=\big(0,\ v_1v_1^{\!\top}-v_2v_2^{\!\top}\big),\qquad
Y=\big(0,\ v_1v_2^{\!\top}+v_2v_1^{\!\top}\big).
\]
\end{enumerate}
For $d=1$, $\sect\equiv-\tfrac12$.
\end{mainthm}

Positive curvature on planes of two mean directions ($\sect=\frac14$) goes back to Skovgaard \cite[Thm.~2.2]{Skovgaard1984}, who computed all coordinate planes containing a mean direction; for $d=2$ all ten coordinate planes were computed in \cite{SatoSugawaKawaguchi1979}. These values lie in $[-\frac12,\frac14]$, and the bound $-1$ was known only on the totally geodesic cone $\Pos_d$ \cite[App.~I]{CriscitielloBoumal2022}. Both bounds of Theorem~\ref{thm:D}, as statements over \emph{all} planes, appear to be new; note that the maximum $\frac27$ is attained only on planes that mix mean and covariance directions, and is therefore invisible on coordinate planes (Theorem~\ref{thm:C}). The Ricci and scalar curvature, due to Andai \cite[Thm.~5.2]{Andai2009}, and further consequences, such as the fact that $\M_d$ is neither symmetric nor NPC \cite{Nielsen2023b} and has no conjugate points along geodesics of length $<\pi\sqrt{7/2}$, are collected in \S\ref{sec:ricci}.

\subsection{Exponential families: curvature and skewness}\label{subsec:intro-exp}

The Gaussian manifold is an exponential family, and it is natural to ask whether the bounds of Theorem~\ref{thm:D} are an instance of a bound valid for all exponential families. They are not, but the curvature of an exponential family is controlled by a single statistical quantity.

Let $\nu$ be a $\sigma$-finite measure on a measurable space $\mathcal X$ and $T:\mathcal X\to\R^m$ a measurable map, and consider the natural exponential family
\[
    p_\theta=\exp\bigl(\ip\theta T-\psi(\theta)\bigr)\ \ (\text{densities with respect to }\nu),\qquad \psi(\theta)=\log\int_{\mathcal X}e^{\ip\theta T}\,d\nu ,
\]
for $\theta$ in the interior $\Theta$ of the set where $\psi<\infty$. We assume that the family is \emph{minimal}, i.e.\ that $T$ has a nonsingular covariance matrix under every $p_\theta$, and call $m$ its dimension. Its Fisher metric is $g=\nabla^2\psi$. For a $g$-unit vector $X\in T_\theta\Theta=\R^m$ the random variable $\ip XT$ has variance $1$ under $p_\theta$, and we put
\[
    \gamma(\theta):=\max\Bigl\{\bigl\lvert\E_\theta\bigl[(\ip XT-\E_\theta\ip XT)^3\bigr]\bigr\rvert:\ g(X,X)=1\Bigr\},
\]
the largest absolute skewness of a linear combination of $T$ under $p_\theta$. As we shall see in \S\ref{sec:exp-setting}, $\gamma(\theta)$ is the norm of the Amari--Chentsov tensor at $\theta$ viewed as a cubic form on $(T_\theta\Theta,g_\theta)$, and it does not depend on the parametrisation. Following the usual terminology, the family \emph{generated} by a measure $\nu$ on $\R^m$ is the one with $T(y)=y$.

\begin{mainthm}[No universal bound]\label{thm:no cota}
    For every $m\geq2$ and every $c\in\R$ there is a minimal natural exponential family of dimension $m$, generated by a finitely supported probability measure on $\R^m$ and defined for all $\theta\in\R^m$, which has a plane of sectional curvature $c$ at $\theta=0$.
\end{mainthm}

\begin{mainthm}[Sharp skewness bound]\label{thm:cota asimetria}
    For every minimal exponential family of dimension $m\geq2$, every $\theta\in\Theta$ and every plane $\Pi\subset T_\theta\Theta$,
    \begin{equation}\label{eq:cota general}
        -\tfrac14\,\gamma(\theta)^2\ \leq\ \sect(\Pi)\ \leq\ \tfrac12\,\gamma(\theta)^2 .
    \end{equation}
    If $m=2$, moreover
    \begin{equation}\label{eq:cota m2}
        \sect(\Pi)\ \geq\ -\tfrac1{16}\,\gamma(\theta)^2 .
    \end{equation}
    The constants are sharp: for every $m\geq2$ the upper bound is attained, for every $m\geq3$ the lower bound in \eqref{eq:cota general} is attained, and \eqref{eq:cota m2} is attained, at every point, by the univariate normal family.
\end{mainthm}

In particular a large curvature, of either sign, forces a large skewness, and if all third cumulants of $T$ vanish at $\theta$ (for instance at $\theta=0$ when $\nu$ is a symmetric measure on $\R^m$ with $0\in\Theta$ and $T(y)=y$), then all sectional curvatures vanish at $\theta$. For the Gaussian manifold $\gamma\equiv2\sqrt2$ (Proposition~\ref{prop:gauss}): for $d=1$ the lower bound \eqref{eq:cota m2} is attained at every point, while for $d\geq2$ the interval $[-2,4]$ given by \eqref{eq:cota general} strictly contains the exact range $[-1,\frac27]$ of Theorem~\ref{thm:D}. Thus, from the point of view of Theorem~\ref{thm:cota asimetria}, the univariate normal family is extremal, and the multivariate ones are not.

Both theorems rest on the classical expression of the curvature of a Hessian metric in terms of the third derivatives of the potential \cite{Duistermaat2001,Totaro2004,Shima2007}, which here are the third cumulants of $T$. Theorem~\ref{thm:no cota} follows by showing that every symmetric trilinear form is the third cumulant tensor of a finitely supported measure (Lemma~\ref{lem:realizacion}), and Theorem~\ref{thm:cota asimetria} from a theorem of Banach on symmetric multilinear forms \cite{Banach1938}. The algebraic setting of Theorem~\ref{thm:cota asimetria}, in which the curvature of a statistical structure is a quadratic function of its cubic form, is that of Opozda's sectional $K$-curvature \cite{Opozda2016}. For Hessian structures her $K$-curvature is minus the sectional curvature, and her Lemma~3.14 gives, in our notation, $\sect\ge-\frac1{16}\gamma^2$ on every plane containing a direction of maximal skewness, together with its equality case; for $m=2$ this is the lower bound in \eqref{eq:cota m2} at a point. Opozda also bounds the Ricci and scalar curvature of statistical structures in terms of the Frobenius norms of the cubic form and of its trace \cite{Opozda2022}. That Hessian metrics in general can have arbitrarily large curvature of either sign is easy to see, since every analytic metric in dimension two is locally Hessian \cite{AmariArmstrong2014}; the point of Theorem~\ref{thm:no cota} is that this already happens within natural exponential families generated by finitely supported measures. We have not found in the literature the bounds of Theorem~\ref{thm:cota asimetria} in general dimension, their sharpness within exponential families, Theorem~\ref{thm:no cota}, or the bounds of Section~\ref{sec:exp2} in terms of $\gamma$. In Section~\ref{sec:exp2} we complement Theorem~\ref{thm:cota asimetria}: every two-parameter family attaining \eqref{eq:cota m2} at every point has constant curvature (Theorem~\ref{thm:estructura}), and besides the univariate normal family there are at least two other such families (Propositions~\ref{prop:dual} and~\ref{prop:equidistante}); we also bound the scalar curvature in terms of $\gamma$ and $m$, sharply from below in every dimension, while the upper bound is attained exactly in dimensions $2,5,8,14,26$ and its sharp constant is not known in the other dimensions (Theorems~\ref{thm:scal sup} and~\ref{thm:scal inf}). For the beta family, Proposition~\ref{prop:beta} explains the limiting value $-\frac12$ of its curvature along the diagonal, found by Qi \cite{Qi2021} in connection with a conjecture of Le Brigant and Puechmorel \cite{LeBrigantPuechmorel2019}.

\subsection{Gaussian mixtures in the separated regime}

Gaussian mixtures are the simplest models in which the Fisher metric is no longer explicit, and its curvature is not accessible by direct computation. When the components are far apart they barely interact, and one expects the geometry to decouple into $n$ copies of $\M_d$. The weights, however, couple the copies: the $k$-th component carries only the fraction $w_k$ of the probability mass, which rescales its share of the Fisher information. Mixtures are not exponential families, and Theorem~\ref{thm:cota asimetria} does not apply to them. The next result makes the picture above exact in the limit and quantitative at finite separation, and it shows how Theorem~\ref{thm:D} transfers to mixtures.

Consider mixtures $\sum_{k=1}^nw_k\mathcal N(\mu_k,\Sigma_k)$ with $w_k\ge w_{\min}>0$ and $\lambda_{\min}I\preceq\Sigma_k\preceq\lambda_{\max}I$, parametrised by $(w_1,\dots,w_{n-1},\theta_1,\dots,\theta_n)$ with $\theta_k=(\mu_k,\Sigma_k)\in\M_d$, and let $S:=\min_{i\ne j}\abs{\mu_i-\mu_j}$ denote the separation of the means. The Fisher metric $\boldsymbol G$ of this family has no closed form.

\begin{mainthm}[Separated mixtures]\label{thm:mix}
Let $n\ge2$, let $0<\kappa<(8\lambda_{\max})^{-1}$, and let
\[
\boldsymbol B:=g_\Delta+\sum_{k=1}^nw_k\,G_k,
\]
where $g_\Delta$ is the Fisher metric of the weights and $G_k$ is the metric \eqref{eq:metric} in the variable $\theta_k$.
\begin{enumerate}[label=\textup{(\roman*)},leftmargin=2.2em]
\item For every multi-index $\eta$ in the parameters, $\norm{\partial^\eta\boldsymbol G-\partial^\eta\boldsymbol B}\le C_{\abs\eta}\,e^{-\kappa S^2}$, with $C_{\abs\eta}$ depending only on $\abs\eta,\kappa,n,d,w_{\min},\lambda_{\min},\lambda_{\max}$ (in particular not on the means).
\item $\boldsymbol B$ is the multiply warped product $\mathcal S_+\times_{f_1}\M_d\times\cdots\times_{f_n}\M_d$, where $\mathcal S_+$ is the open positive orthant of the sphere of radius $2$ in $\R^n$ and $f_k=\sqrt{w_k}$.
\item The curvature tensor of $\boldsymbol B$ is that of constant curvature $\frac14$ plus $\sum_kw_k\bigl(R^{\M_d}-\frac14G_k\wedge G_k\bigr)$ in the component variables. In particular every plane spanned by vectors of two different factors has curvature $\frac14$, and, for $d\ge2$, the set of sectional curvatures of $\boldsymbol B$ at a point with weights $w$ is exactly
\[
\Big[-\frac{5-w_*}{4w_*},\ \frac{1+7w_*}{28w_*}\Big],\qquad w_*:=\min_kw_k ,
\]
the extreme values being attained on planes inside the lightest component.
\end{enumerate}
In particular, there is $S_1$ depending only on $\kappa,n,d,w_{\min},\lambda_{\min},\lambda_{\max}$ such that for $S\ge S_1$, uniformly over all planes and all parameters in this regime, the sectional curvature of the mixture is that of $\boldsymbol B$ up to $O(e^{-\kappa S^2})$.
\end{mainthm}

This combines Theorems~\ref{teo warped}, \ref{thm:tensor B} and~\ref{thm:rango B todos}, Proposition~\ref{prop:B multiply warped} and Corollary~\ref{cor:mezcla todos}. The curvature tensor is obtained from the observation that $\boldsymbol B$ is, up to a factor, the link of a product of $n$ metric cones over $\M_d$ (Proposition~\ref{prop:conos}). Multiply warped products were introduced by \"Unal \cite{unal2000multiply} and their curvature studied by Dobarro and \"Unal \cite{dobarro2005curvature}; that the simplex with its Fisher metric is a piece of a round sphere is classical \cite{ay2017information}. The constants in (i) do not depend on the configuration of the means, also for $n\ge3$; this requires the re-centring estimate of Lemma~\ref{lem:transferencia}.

\subsection{Organisation of the paper}

Section~\ref{sec:geometry} computes the connection and the curvature tensor of $\M_d$ and relates them to the Calvo-Oller embedding; it proves Theorem~\ref{thm:A}. Section~\ref{sec:range} proves Theorem~\ref{thm:D} and collects the Ricci and scalar curvature and some consequences. Section~\ref{sec:exp} proves Theorems~\ref{thm:no cota} and~\ref{thm:cota asimetria} and computes $\gamma$ for Gaussian and other classical families, and Section~\ref{sec:exp2} studies the two-parameter families attaining \eqref{eq:cota m2} at every point and the Ricci and scalar curvature of exponential families. Sections~\ref{sec:mixtures} and~\ref{sec:limit} prove Theorem~\ref{thm:mix}: the first one states the convergence of the Fisher metric of separated mixtures, the second one studies the geometry of the limit metric. Section~\ref{sec:open} summarises the results and their limitations and lists some open problems. The commutator inequality used for the curvature bounds is proved in Appendix~\ref{app:BW}, and the analytic estimates behind the convergence of the mixture metric in Appendix~\ref{app:convergencia}.

\section{The geometry of the Gaussian manifold}\label{sec:geometry}

This section proves Theorem~\ref{thm:A}. We recall the Fisher metric and its isometries (\S\ref{sec:setup}), the Levi-Civita connection (\S\ref{sec:connection}) and the curvature tensor (\S\ref{sec:curvature}), and identify the latter with the Gauss equation of the Calvo-Oller embedding (\S\ref{sec:embedding}).

\subsection{The Fisher metric and homogeneity}\label{sec:setup}

\begin{proposition}\label{prop:metric}
Let $t\mapsto(\mu(t),\Sigma(t))$ be a smooth curve in $\M_d$ and let $p_t$ be the density of $N(\mu(t),\Sigma(t))$. Then
\[
\mathbb{E}_{p_t}\Big[\big(\partial_t\log p_t\big)^2\Big]
=\dot\mu^{\!\top}\Sigma^{-1}\dot\mu+\tfrac12\tr\big((\Sigma^{-1}\dot\Sigma)^2\big),
\]
i.e.\ the Fisher information metric is \eqref{eq:metric}.
\end{proposition}

This is classical: the metric goes back to Rao \cite{Rao1945}, and the formula for $\mathcal N(\mu,\Sigma)$ is in \cite{AtkinsonMitchell1981,Skovgaard1984}; see also \cite[\S3]{CalvoOller1990}.
%[v1] proof omitted:
\iffalse
\begin{proof}
With $\log p_t(x)=-\tfrac12\log\det(2\pi\Sigma)-\tfrac12(x-\mu)^{\!\top}\Sigma^{-1}(x-\mu)$ and $\partial_t\Sigma^{-1}=-\Sigma^{-1}\dot\Sigma\Sigma^{-1}$,
\[
\partial_t\log p_t=-\tfrac12\tr(\Sigma^{-1}\dot\Sigma)+(x-\mu)^{\!\top}\Sigma^{-1}\dot\mu+\tfrac12(x-\mu)^{\!\top}\Sigma^{-1}\dot\Sigma\Sigma^{-1}(x-\mu).
\]
Substitute $z=\Sigma^{-1/2}(x-\mu)\sim N(0,I)$, $b=\Sigma^{-1/2}\dot\mu$, $A=\Sigma^{-1/2}\dot\Sigma\Sigma^{-1/2}$, so that
$\partial_t\log p_t=z^{\!\top}b+\tfrac12\big(z^{\!\top}\!Az-\tr A\big)$, which has mean $0$. The two summands are uncorrelated because odd third moments of $z$ vanish, and
$\mathbb{E}[(z^{\!\top}b)^2]=\abs{b}^2=\dot\mu^{\!\top}\Sigma^{-1}\dot\mu$, $\operatorname{Var}(z^{\!\top}\!Az)=2\tr(A^2)=2\tr((\Sigma^{-1}\dot\Sigma)^2)$. Adding gives the claim; polarisation yields \eqref{eq:metric}.
\end{proof}
\fi

Let $\mathrm{GA}(d)=\{x\mapsto Ax+b:\ A\in GL(d,\R),\,b\in\R^d\}$ act on $\M_d$ by pushforward of measures:
\begin{equation}\label{eq:action}
\varphi_{A,b}(\mu,\Sigma)=(A\mu+b,\ A\Sigma A^{\!\top}),\qquad d\varphi_{A,b}(u,H)=(Au,\ AHA^{\!\top}).
\end{equation}

The following is well known \cite[Lemma~3.3]{GlobkeQuirogaBarranco2021}, \cite[\S3]{CalvoOller1990}; we omit the proof.

\begin{proposition}\label{prop:homog}
$\mathrm{GA}(d)$ acts transitively on $\M_d$ by isometries of $g$, with isotropy $O(d)$ at $o=(0,I)$. Consequently $(\M_d,g)$ is a homogeneous, hence geodesically complete, Riemannian manifold, and it suffices to compute all curvature quantities at $o$.
\end{proposition}

%[v1] proof omitted:
\iffalse
\begin{proof}
Isometry: with $\Sigma'=A\Sigma A^{\!\top}$, $u'=Au$, $H'=AHA^{\!\top}$ we get $\Sigma'^{-1}=A^{-\top}\Sigma^{-1}A^{-1}$, hence
$u'^{\top}\Sigma'^{-1}v'=u^{\!\top}\Sigma^{-1}v$ and $\tr(\Sigma'^{-1}H'\Sigma'^{-1}K')=\tr(\Sigma^{-1}H\Sigma^{-1}K)$. Transitivity: $\varphi_{\Sigma^{1/2},\mu}$ maps $o$ to $(\mu,\Sigma)$. The isotropy of $o$ consists of the $(A,0)$ with $AA^{\!\top}=I$. Completeness: by the local existence theorem for geodesics there is $\varepsilon>0$ such that every unit-speed geodesic through $o$ is defined on $(-\varepsilon,\varepsilon)$; since isometries map geodesics to geodesics and the action is transitive, the same $\varepsilon$ works at every point. Hence every geodesic can be extended indefinitely, and $\M_d$ is complete by the Hopf-Rinow theorem \cite[Ch.~7]{doCarmo1992}.
\end{proof}
\fi

\begin{remark}
The Fisher metric is also invariant under $x\mapsto -x$, i.e.\ under $\iota(\mu,\Sigma)=(-\mu,\Sigma)$, whose differential at $o$ is $(u,H)\mapsto(-u,H)$. Since curvature tensors are isometry-invariant, every component of $R$ at $o$ with an \emph{odd} number of ``mean'' slots vanishes. This structural fact is visible in \eqref{eq:master}: each summand is of even degree in $(u,v)$.
\end{remark}

\subsection{The Levi-Civita connection}\label{sec:connection}

Because $\M_d$ is an open subset of the vector space $\R^d\times\Sym(d)$, every $(u,H)$ determines a \emph{constant} vector field, still denoted $(u,H)$, and any two constant fields commute. All computations below use constant fields.

\begin{proposition}\label{prop:connection}
For constant fields $X=(u,H)$, $Y=(v,K)$, at the point $(\mu,\Sigma)$,
\begin{equation}\label{eq:conn}
\nabla_XY=\Big(-\tfrac12\big(H\Sigma^{-1}v+K\Sigma^{-1}u\big),\ \ \sym(uv^{\!\top})-\tfrac12\big(H\Sigma^{-1}K+K\Sigma^{-1}H\big)\Big).
\end{equation}
In particular at $o=(0,I)$:
\begin{align}
\nabla_XX&=\big(-Hu,\ uu^{\!\top}-H^2\big),\label{eq:cXX}\\
\nabla_XY&=\big(-\tfrac12(Hv+Ku),\ \sym(uv^{\!\top})-\tfrac12(HK+KH)\big).\label{eq:cXY}
\end{align}
\end{proposition}

\begin{proof}[Sketch of proof]
Formula \eqref{eq:conn} is \cite[(2.7)]{Skovgaard1984}. At $\Sigma=I$ it follows from the Koszul formula $2g(\nabla_XY,Z)=X\,g(Y,Z)+Y\,g(X,Z)-Z\,g(X,Y)$ for commuting constant fields, using that the derivative of $\Sigma\mapsto\Sigma^{-1}$ at $I$ in the direction $H$ is $-H$; the general case follows by naturality of the connection under the linear isometries $\varphi_{A,0}$ of \eqref{eq:action}.
\end{proof}

\begin{remark}\label{rem:fibres}
Formula \eqref{eq:conn} shows at once that $\{\mu=\mathrm{const}\}$ is totally geodesic (if $u=v=0$ then $\nabla_XY$ has zero mean part), whereas the fibres $\{\Sigma=\mathrm{const}\}$ are \emph{not}: for $H=K=0$ one gets $\nabla_XY=(0,\sym(uv^{\!\top}))\neq0$. Both facts are known \cite[\S2]{Skovgaard1984}, \cite[Props.~3.1-3.2]{GlobkeQuirogaBarranco2021}. The second one is the source of the positive curvature.
\end{remark}

\subsection{The curvature tensor}\label{sec:curvature}

\begin{proof}[Proof of \eqref{eq:master} in Theorem~\ref{thm:A}]
Let $X=(u,H)$, $Y=(v,K)$ be constant fields, so $[X,Y]=0$ and
$R(X,Y,Y,X)=g\big(\nabla_X\nabla_YY-\nabla_Y\nabla_XY,\ X\big)$.
By metric compatibility and $\nabla_YX=\nabla_XY$,
\begin{equation}\label{eq:Qsplit}
R(X,Y,Y,X)=\underbrace{X\,g(\nabla_YY,X)}_{(\mathrm{I})}-\underbrace{g(\nabla_YY,\nabla_XX)}_{(\mathrm{II})}-\underbrace{Y\,g(\nabla_XY,X)}_{(\mathrm{III})}+\underbrace{\norm{\nabla_XY}^2_g}_{(\mathrm{IV})}.
\end{equation}
Each term is now computed from \eqref{eq:conn}, all evaluations being at $o$; recall $\partial_H(\Sigma^{-1})|_{I}=-H$.

\smallskip\noindent\textbf{(I).} By \eqref{eq:conn} with $Y$ in both slots, $\nabla_YY=(-K\Sigma^{-1}v,\ vv^{\!\top}-K\Sigma^{-1}K)$, so
\[
f_1(\Sigma):=g(\nabla_YY,X)=-v^{\!\top}\Sigma^{-1}K\Sigma^{-1}u+\tfrac12 v^{\!\top}\Sigma^{-1}H\Sigma^{-1}v-\tfrac12\tr\big(\Sigma^{-1}K\Sigma^{-1}K\Sigma^{-1}H\big).
\]
Differentiating in the direction $H$ (one term per occurrence of $\Sigma^{-1}$) and setting $\Sigma=I$,
\[
(\mathrm{I})=v^{\!\top}(HK+KH)u-\abs{Hv}^2+\tr(H^2K^2)+\tfrac12\tr\big((HK)^2\big).
\]

\smallskip\noindent\textbf{(II).} From \eqref{eq:cXX}, $\nabla_XX=(-Hu,uu^{\!\top}-H^2)$ and $\nabla_YY=(-Kv,vv^{\!\top}-K^2)$ at $o$, so
\[
(\mathrm{II})=v^{\!\top}KHu+\tfrac12\ip{u}{v}^2-\tfrac12\abs{Hv}^2-\tfrac12\abs{Ku}^2+\tfrac12\tr(H^2K^2).
\]

\smallskip\noindent\textbf{(III).} Using \eqref{eq:conn} and $\tr\big(\Sigma^{-1}\sym(uv^{\!\top})\Sigma^{-1}H\big)=v^{\!\top}\Sigma^{-1}H\Sigma^{-1}u$, two terms cancel and
\[
f_2(\Sigma):=g(\nabla_XY,X)=-\tfrac12u^{\!\top}\Sigma^{-1}K\Sigma^{-1}u-\tfrac12\tr\big(\Sigma^{-1}H\Sigma^{-1}H\Sigma^{-1}K\big).
\]
Differentiating in the direction $K$ and setting $\Sigma=I$,
\[
(\mathrm{III})=\abs{Ku}^2+\tr(H^2K^2)+\tfrac12\tr\big((HK)^2\big).
\]

\smallskip\noindent\textbf{(IV).} With $\nabla_XY=(q,Q)$, $q=-\tfrac12(Hv+Ku)$, $Q=\sym(uv^{\!\top})-\tfrac12(HK+KH)$, and using
$\tr\big(\sym(uv^{\!\top})^2\big)=\tfrac12\big(\ip{u}{v}^2+\abs{u}^2\abs{v}^2\big)$,
$\tr\big(\sym(uv^{\!\top})(HK+KH)\big)=v^{\!\top}(HK+KH)u$ and
$\tr\big((HK+KH)^2\big)=2\tr((HK)^2)+2\tr(H^2K^2)$,
\[
(\mathrm{IV})=\abs{q}^2+\tfrac12\tr(Q^2)
=\tfrac14\norm{Hv+Ku}^2+\tfrac14\big(\ip{u}{v}^2+\abs{u}^2\abs{v}^2\big)-\tfrac12 v^{\!\top}(HK+KH)u+\tfrac14\tr\big((HK)^2\big)+\tfrac14\tr(H^2K^2).
\]

\smallskip
Substituting into \eqref{eq:Qsplit} and collecting coefficients (expanding $\tfrac14\norm{Hv+Ku}^2=\tfrac14\abs{Hv}^2+\tfrac12 v^{\!\top}HKu+\tfrac14\abs{Ku}^2$) gives, term by term:
\begin{center}
\begin{tabular}{lrrrrr}
\toprule
& (I) & $-$(II) & $-$(III) & (IV) & total\\
\midrule
$\abs{u}^2\abs{v}^2$ & $0$ & $0$ & $0$ & $\tfrac14$ & $\tfrac14$\\
$\ip{u}{v}^2$ & $0$ & $-\tfrac12$ & $0$ & $\tfrac14$ & $-\tfrac14$\\
$\abs{Hv}^2$ & $-1$ & $\tfrac12$ & $0$ & $\tfrac14$ & $-\tfrac14$\\
$\abs{Ku}^2$ & $0$ & $\tfrac12$ & $-1$ & $\tfrac14$ & $-\tfrac14$\\
$v^{\!\top}HKu$ & $1$ & $0$ & $0$ & $-\tfrac12+\tfrac12$ & $1$\\
$v^{\!\top}KHu$ & $1$ & $-1$ & $0$ & $-\tfrac12$ & $-\tfrac12$\\
$\tr(H^2K^2)$ & $1$ & $-\tfrac12$ & $-1$ & $\tfrac14$ & $-\tfrac14$\\
$\tr\big((HK)^2\big)$ & $\tfrac12$ & $0$ & $-\tfrac12$ & $\tfrac14$ & $\tfrac14$\\
\bottomrule
\end{tabular}
\end{center}
Hence
\[
R(X,Y,Y,X)=\tfrac14\big(\abs{u}^2\abs{v}^2-\ip{u}{v}^2\big)-\tfrac14\abs{Hv}^2-\tfrac14\abs{Ku}^2+v^{\!\top}HKu-\tfrac12v^{\!\top}KHu+\tfrac14\Big[\tr\big((HK)^2\big)-\tr(H^2K^2)\Big].
\]
Finally, $\tr([H,K]^2)=2\tr((HK)^2)-2\tr(H^2K^2)$ and $[H,K]$ is antisymmetric, so
$\tr((HK)^2)-\tr(H^2K^2)=\tfrac12\tr([H,K]^2)=-\tfrac12\norm{[H,K]}^2$; and, using $v^{\!\top}HKu=\ip{Hv}{Ku}$, $v^{\!\top}KHu=\ip{Hu}{Kv}$,
\[
-\tfrac14\abs{Hv}^2-\tfrac14\abs{Ku}^2+v^{\!\top}HKu-\tfrac12 v^{\!\top}KHu=-\tfrac14\norm{Hv-Ku}^2+\tfrac12\ip{[H,K]u}{v}.
\]
This is exactly \eqref{eq:master}.
\end{proof}

\begin{remark}[Consistency checks]
Putting $Y=X$ in \eqref{eq:master} gives $0$, as it must. Putting $H=K=0$ and $u\perp v$ unit gives $+\tfrac14$, in agreement with \cite[Thm.~2.2(i)]{Skovgaard1984}; putting $u=v=0$ gives $-\tfrac18\norm{[H,K]}^2$, the known curvature of $(\Pos_d,\tfrac12\tr(\Sigma^{-1}\cdot\Sigma^{-1}\cdot))$ \cite{Bhatia2007,Moakher2005}. For $d=1$ the only planes are spanned by $(1,0)$ and $(0,\sqrt2)$, giving $-\tfrac14\cdot 2=-\tfrac12$, i.e.\ the hyperbolic plane of curvature $-\tfrac12$ \cite{AtkinsonMitchell1981}. Formula \eqref{eq:master} has additionally been verified by exact symbolic computation of the Christoffel symbols and the Riemann tensor for $d=2$, and numerically for $d=3$.
\end{remark}

\begin{corollary}[Curvature at an arbitrary point]\label{cor:general-point}
At $(\mu,\Sigma)\in\M_d$, for tangent vectors $X=(u,H)$, $Y=(v,K)$,
\[
R(X,Y,Y,X)\big|_{(\mu,\Sigma)}=R(\tilde X,\tilde Y,\tilde Y,\tilde X)\big|_{o},
\qquad
\tilde X=\big(\Sigma^{-1/2}u,\ \Sigma^{-1/2}H\Sigma^{-1/2}\big),
\]
and similarly for $\tilde Y$. Consequently the \emph{set} of sectional curvatures is the same at every point of $\M_d$.
\end{corollary}

\begin{proof}
$\varphi_{\Sigma^{-1/2},-\Sigma^{-1/2}\mu}$ is an isometry taking $(\mu,\Sigma)$ to $o$ with differential $(u,H)\mapsto(\Sigma^{-1/2}u,\Sigma^{-1/2}H\Sigma^{-1/2})$ by \eqref{eq:action}; curvature is isometry-invariant.
\end{proof}

\subsection{The Calvo-Oller embedding and the Gauss equation}\label{sec:embedding}

From now on $\Pos_{N}$ carries the metric
$\tilde g_P(A,B)=\tfrac12\tr(P^{-1}AP^{-1}B)$, $A,B\in\Sym(N)$; this is one half of the affine-invariant trace metric \cite{Bhatia2007,Moakher2005}. Specialising Proposition~\ref{prop:connection} and Theorem~\ref{thm:A} to $u=v=0$ (the totally geodesic factor) gives, at $P=I$,
\begin{equation}\label{eq:SPD}
\nabla_AB=-\tfrac12(AB+BA),\qquad
R^{\Pos}(A,B)C=-\tfrac14\big[[A,B],C\big],\qquad
R^{\Pos}(A,B,B,A)=-\tfrac18\norm{[A,B]}^2 .
\end{equation}
(The middle identity follows from the first exactly as in \S\ref{sec:curvature}; it is the standard symmetric-space formula, and the third follows from it using $\tr\big([[A,B],B]A\big)=\norm{[A,B]}^2$.)

\begin{proposition}[The embedding {\cite[Thm.~3.1]{CalvoOller1990}}]\label{prop:CO}
The map $\Phi$ of \eqref{eq:CO} is a smooth embedding onto the closed hypersurface
\[
\mathcal N:=\{P\in\Pos_{d+1}:\ P_{d+1,d+1}=1\}
\]
of $\Pos_{d+1}$, it is equivariant,
\begin{equation}\label{eq:equivariance}
\Phi\big(A\mu+b,\ A\Sigma A^{\!\top}\big)=\widetilde A\,\Phi(\mu,\Sigma)\,\widetilde A^{\!\top},\qquad
\widetilde A=\begin{pmatrix}A&b\\0&1\end{pmatrix},
\end{equation}
and is isometric: $\Phi^*\tilde g=g$.
\end{proposition}

\begin{proof}
That $\Phi$ is an embedding onto $\mathcal N$ is \cite[Thm.~3.1]{CalvoOller1990}, and \eqref{eq:equivariance} follows by multiplying out the block matrices. For the isometry:
%[v1] omitted:
\iffalse
\emph{Embedding.} Since
\[
\Phi(\mu,\Sigma)=\begin{pmatrix}I&\mu\\0&1\end{pmatrix}\begin{pmatrix}\Sigma&0\\0&1\end{pmatrix}\begin{pmatrix}I&0\\ \mu^{\!\top}&1\end{pmatrix}
\]
is congruent to a positive definite matrix, $\Phi$ takes values in $\mathcal N$. Conversely, let $P=\begin{psmallmatrix}A&b\\ b^{\!\top}&1\end{psmallmatrix}\in\mathcal N$. For $x\in\R^d\setminus\{0\}$ the vector $(x,-b^{\!\top}x)\neq0$ gives $0<(x,-b^{\!\top}x)P(x,-b^{\!\top}x)^{\!\top}=x^{\!\top}(A-bb^{\!\top})x$, so $A-bb^{\!\top}\in\Pos_d$ and $P=\Phi(b,A-bb^{\!\top})$. Hence $\Phi:\M_d\to\mathcal N$ is a bijection whose inverse $P\mapsto(b,A-bb^{\!\top})$ is the restriction of a polynomial map. The function $P\mapsto P_{d+1,d+1}$ has nonzero differential $E\mapsto E_{d+1,d+1}$ at every point, so $\mathcal N$ is a closed embedded submanifold of $\Pos_{d+1}$ of codimension $1$, and $\Phi$ is a diffeomorphism of $\M_d$ onto $\mathcal N$, i.e.\ an embedding. Note that $\dim\Pos_{d+1}-\dim\M_d=\tfrac{(d+1)(d+2)}{2}-\tfrac{d(d+3)}{2}=1$, as it must.

\emph{Equivariance.} Multiply out:
\[
\widetilde A\begin{pmatrix}\Sigma+\mu\mu^{\!\top}&\mu\\ \mu^{\!\top}&1\end{pmatrix}\widetilde A^{\!\top}
=\begin{pmatrix}A\Sigma A^{\!\top}+(A\mu+b)(A\mu+b)^{\!\top}&A\mu+b\\ (A\mu+b)^{\!\top}&1\end{pmatrix}.
\]
\fi
Both metrics are invariant under the respective actions (Proposition~\ref{prop:homog}; and $\tilde g$ is invariant under $P\mapsto \widetilde AP\widetilde A^{\!\top}$ since $(\widetilde AP\widetilde A^{\!\top})^{-1}\widetilde AX\widetilde A^{\!\top}=\widetilde A^{-\top}P^{-1}X\widetilde A^{\!\top}$ and the trace is invariant under conjugation), and the action on $\M_d$ is transitive, so it suffices to verify $\Phi^*\tilde g=g$ at $o$. There $\Phi(o)=I_{d+1}$ and
\begin{equation}\label{eq:hat}
d\Phi_o(u,H)=\widehat{(u,H)}:=\begin{pmatrix}H&u\\ u^{\!\top}&0\end{pmatrix},
\end{equation}
since $\tfrac{d}{dt}\big|_0(\Sigma+\mu\mu^{\!\top})=H$ when $\mu(0)=0$. Now
$\tr\big(\widehat{(u,H)}^{\,2}\big)=\tr(H^2+uu^{\!\top})+\abs{u}^2=\norm{H}^2+2\abs{u}^2$, hence
\[
\tilde g_{I}\big(d\Phi_o X,d\Phi_o X\big)=\tfrac12\tr\big(\hA^2\big)=\abs{u}^2+\tfrac12\norm{H}^2=g_o(X,X).
\]
Polarising gives $\Phi^*\tilde g=g$ at $o$, hence everywhere.
\end{proof}

Thus $\Phi(\M_d)$ is a hypersurface of $\Pos_{d+1}$. By \eqref{eq:hat} the tangent space at $I_{d+1}$ is
$V=\{\hA:\ \hA_{d+1,d+1}=0\}$, whose $\tilde g$-orthogonal complement is the line $\R\,E$, $E:=e_{d+1}e_{d+1}^{\!\top}$. We take the unit normal $\mathbf n=\sqrt2\,E$.

\begin{proposition}[Shape operator {\cite[App., Thms.~A.3-A.4]{CalvoOller1990}}]\label{prop:shape}
At $o$ the scalar second fundamental form of $\Phi$ with respect to $\mathbf n$ is
\[
h(X,Y)=\tilde g\big(\mathrm{I\!I}(X,Y),\mathbf n\big)=-\tfrac{1}{\sqrt2}\ip{u}{v}.
\]
Hence the shape operator is $-\tfrac1{\sqrt2}$ times the orthogonal projection of $T_o\M_d$ onto the mean directions $\{(u,0)\}$; its eigenvalues are $-\tfrac1{\sqrt2}$ with multiplicity $d$ and $0$ with multiplicity $\tfrac{d(d+1)}2$.
\end{proposition}

Calvo and Oller state this with the opposite sign conventions for the normal and the Weingarten map: their second fundamental form is $2^{-1/2}\,\eta^{\!\top}\Sigma^{-1}\xi$ for tangent vectors with mean parts $\xi,\eta$ \cite[Thm.~A.4]{CalvoOller1990}. We include the short proof in our notation.

\begin{proof}
Take the curve $c(t)=(tu,\ I+tH)$ in $\M_d$, so $c(0)=o$, $\dot c(0)=X$. Then
\[
\Phi(c(t))=\begin{pmatrix} I+tH+t^2uu^{\!\top}& tu\\ tu^{\!\top}&1\end{pmatrix},\qquad
\frac{d}{dt}\Big|_0\Phi\circ c=\hA,\qquad \frac{d^2}{dt^2}\Big|_0\Phi\circ c=\begin{pmatrix}2uu^{\!\top}&0\\0&0\end{pmatrix}.
\]
By \eqref{eq:SPD}, the covariant acceleration in $\Pos_{d+1}$ of a curve $P(t)$ at $P=I$ is $\ddot P-\dot P\dot P$. Since
$\hA^2=\begin{psmallmatrix} H^2+uu^{\!\top}& Hu\\ u^{\!\top}H&\abs{u}^2\end{psmallmatrix}$, the covariant acceleration equals
\begin{equation}\label{eq:accel}
\begin{pmatrix}uu^{\!\top}-H^2&-Hu\\ -(Hu)^{\!\top}&-\abs{u}^2\end{pmatrix}.
\end{equation}
Its normal part is $-\abs{u}^2E$, so $\mathrm{I\!I}(X,X)=-\abs{u}^2E$ and
$h(X,X)=\tfrac12\tr\big((-\abs{u}^2E)(\sqrt2 E)\big)=-\tfrac{1}{\sqrt2}\abs{u}^2$. Polarise.
\end{proof}

\begin{remark}
The \emph{tangential} part of \eqref{eq:accel} is $\widehat{(-Hu,\;uu^{\!\top}-H^2)}$, i.e.\ exactly $\nabla_XX$ from \eqref{eq:cXX}: an independent confirmation of Proposition~\ref{prop:connection}.
\end{remark}

We can now state the structure theorem, which contains the second half of Theorem~\ref{thm:A}.

\begin{theorem}[Structure]\label{thm:B}
$\Phi$ is an isometric embedding onto a \emph{hypersurface} of $\Pos_{d+1}$ \textup{\cite[Thm.~3.1]{CalvoOller1990}}, equivariant for the affine group \textup{(Proposition~\ref{prop:CO})}. With respect to the unit normal $\mathbf n=\sqrt2\,E$, its shape operator is $-\tfrac{1}{\sqrt2}$ times the orthogonal projection onto the ``mean'' directions; its principal curvatures are $-\tfrac1{\sqrt2}$ with multiplicity $d$ and $0$ with multiplicity $\tfrac{d(d+1)}{2}$. Writing $\hA=\begin{psmallmatrix} H & u\\ u^{\!\top} & 0\end{psmallmatrix}$ and $\widehat B=\begin{psmallmatrix} K & v\\ v^{\!\top} & 0\end{psmallmatrix}$ for the images of $X,Y$ under $d\Phi_o$, the Gauss equation takes the form \eqref{eq:structural} of Theorem~\ref{thm:A}.
\end{theorem}

That $\Phi$ is an isometric embedding of codimension one, not totally geodesic, is \cite[Thm.~3.1]{CalvoOller1990}, where it was used to obtain a lower bound for the Fisher-Rao distance (see also \cite{Nielsen2023b}); the second fundamental form is \cite[App., Thms.~A.3-A.4]{CalvoOller1990}. A different, non-isometric identification of $\M_d$ with $SL(d+1)/SO(d+1)$ was proposed in \cite{LovricMinOoRuh2000} and compared with the Fisher metric in \cite{GlobkeQuirogaBarranco2021}. The intrinsic counterparts are also known: the fibres $\{\Sigma=\mathrm{const}\}$ are flat, parallel and not totally geodesic, with second fundamental form $\mathrm{I\!I}(u,v)=(0,\sym(uv^{\!\top}))$ \cite[Props.~3.1-3.2]{GlobkeQuirogaBarranco2021}. What we add is the compact form \eqref{eq:structural} of the Gauss equation and its use in Section~\ref{sec:range}.

\begin{proof}[Proof of Theorem~\ref{thm:B}]
Everything except \eqref{eq:structural} is Propositions~\ref{prop:CO} and \ref{prop:shape}. For \eqref{eq:structural}, the Gauss equation for a hypersurface \cite[Ch.~6]{doCarmo1992} gives, for $X,Y$ spanning a plane,
\[
R^{\M_d}(X,Y,Y,X)=R^{\Pos_{d+1}}(\hA,\widehat B,\widehat B,\hA)+h(X,X)h(Y,Y)-h(X,Y)^2,
\]
and by Proposition~\ref{prop:shape} the extrinsic term equals $\tfrac12(\abs{u}^2\abs{v}^2-\ip{u}{v}^2)$, while the ambient term is $-\tfrac18\norm{[\hA,\widehat B]}^2$ by \eqref{eq:SPD}.
\end{proof}

It is instructive to verify \eqref{eq:structural} purely algebraically. If the curvature of $\Pos_{d+1}$ in \eqref{eq:SPD} is taken from the standard formula for symmetric spaces, rather than obtained by specialising Theorem~\ref{thm:A}, this gives a second, independent proof of Theorem~\ref{thm:A}.

\begin{lemma}[Commutator of hatted matrices]\label{lem:hatcomm}
With $W:=uv^{\!\top}-vu^{\!\top}$ and $C:=[H,K]$,
\begin{equation}\label{eq:hatcomm}
[\hA,\widehat B]=\begin{pmatrix}C+W& Hv-Ku\\ (Ku-Hv)^{\!\top}&0\end{pmatrix},
\qquad
\norm{[\hA,\widehat B]}^2=\norm{C+W}^2+2\norm{Hv-Ku}^2 .
\end{equation}
Moreover, with $P:=\abs{u}^2\abs{v}^2-\ip{u}{v}^2$,
\begin{equation}\label{eq:Wexpand}
\norm{W}^2=2P,\qquad \ip{C}{W}=-2\ip{Cu}{v},
\end{equation}
so that
\begin{equation}\label{eq:ambexpand}
-\tfrac18\norm{[\hA,\widehat B]}^2=-\tfrac18\norm{C}^2+\tfrac12\ip{Cu}{v}-\tfrac14 P-\tfrac14\norm{Hv-Ku}^2 .
\end{equation}
\end{lemma}

\begin{proof}
Direct multiplication gives
$\hA\widehat B=\begin{psmallmatrix}HK+uv^{\!\top}&Hv\\ u^{\!\top}K&\ip{u}{v}\end{psmallmatrix}$ and similarly for $\widehat B\hA$, whence \eqref{eq:hatcomm} (the two off-diagonal blocks contribute equally to the Frobenius norm). For \eqref{eq:Wexpand}: $W^2=\ip{u}{v}(uv^{\!\top}+vu^{\!\top})-\abs{v}^2uu^{\!\top}-\abs{u}^2vv^{\!\top}$ has trace $2\ip{u}{v}^2-2\abs{u}^2\abs{v}^2$, and $W$ is antisymmetric so $\norm{W}^2=-\tr(W^2)=2P$; and $\ip{C}{W}=\tr(C^{\!\top}W)=-\tr(CW)=-\big(v^{\!\top}Cu-u^{\!\top}Cv\big)=-2\ip{Cu}{v}$ since $C$ is antisymmetric. Finally expand $\norm{C+W}^2=\norm{C}^2+2\ip{C}{W}+\norm{W}^2$ and substitute.
\end{proof}

Adding $\tfrac12 P$ to \eqref{eq:ambexpand} reproduces \eqref{eq:master} exactly, which proves \eqref{eq:structural} and re-proves Theorem~\ref{thm:A}. Polarising \eqref{eq:structural} and using \eqref{eq:SPD} gives the full curvature tensor at $o$:
\begin{equation}\label{eq:full04}
\boxed{\;R(X,Y,Z,T)=-\tfrac18\tr\Big(\big[[\hA,\widehat B],\widehat C\big]\widehat D\Big)+\tfrac12\Big(\ip{u}{w_D}\ip{v}{w_C}-\ip{u}{w_C}\ip{v}{w_D}\Big),\;}
\end{equation}
where $Z=(w_C,C_0)$, $T=(w_D,D_0)$ and $\widehat C,\widehat D$ are their hatted images \eqref{eq:hat}. Both summands separately satisfy all the algebraic curvature identities.

\begin{remark}[Reading \eqref{eq:structural}]
The identity says: \emph{the Gaussian manifold is a hypersurface of a symmetric space of nonpositive curvature, bent by a rank-$d$ shape operator}. The ambient term is $\le 0$ always; all positive curvature of $\M_d$ comes from the extrinsic term, i.e.\ from the fact that the mean parameter is ``curved into'' the covariance directions. This is also visible as an O'Neill effect \cite{ONeill1966}: $\pi(\mu,\Sigma)=\Sigma$ is a Riemannian submersion $\M_d\to\Pos_d$ with integrable horizontal distribution and flat, non-totally-geodesic fibres $\R^d$, whose second fundamental form $\mathrm{I\!I}(u,v)=(0,\sym(uv^{\!\top}))$ \cite[Prop.~3.2]{GlobkeQuirogaBarranco2021} produces exactly the $+\tfrac14$ of Theorem~\ref{thm:C}(i).
\end{remark}

\section{The range of the sectional curvature}\label{sec:range}

This section proves Theorem~\ref{thm:D}. We first compute the sectional curvature on three canonical families of planes (\S\ref{sec:families}), which already shows that it takes both signs but misses its supremum. We then introduce some notation and basic estimates (\S\ref{sec:bounds}), prove the sharp lower and upper bounds (\S\S\ref{ssec:lower}-\ref{ssec:upper}), and finally collect the Ricci and scalar curvature and some consequences (\S\ref{sec:ricci}).

\subsection{Three canonical families of planes}\label{sec:families}

\begin{theorem}[Canonical families and signs]\label{thm:C}
Let $X=(u,H),Y=(v,K)$ be $g$-orthonormal at $o$.
\begin{enumerate}[label=\textup{(\roman*)},leftmargin=2.2em]
\item \emph{Mean planes} $(H=K=0)$: $\sect\equiv+\tfrac14$. These exist iff $d\ge2$.
\item \emph{Mixed planes} $(v=0,\,H=0)$: $\sect=-\tfrac14\abs{Ku}^2\in[-\tfrac12,0]$, equal to $0$ iff $Ku=0$ and to $-\tfrac12$ iff $K=\pm\sqrt2\,ee^{\!\top}$ with $u=\pm e$, $\abs{e}=1$.
\item \emph{Covariance planes} $(u=v=0)$: $\sect=-\tfrac18\norm{[H,K]}^2\in[-1,0]$, equal to $0$ iff $[H,K]=0$ and to $-1$ exactly on the planes described in Theorem~\ref{thm:D}\,(c).
\end{enumerate}
In particular, for $d\ge 2$ the sectional curvature of $\M_d$ takes both signs at every point, and the three families do \emph{not} exhaust the curvature: the maximum $2/7$ of Theorem~\ref{thm:D} is attained on none of them.
\end{theorem}

Most of Theorem~\ref{thm:C} is known. Skovgaard computed the sectional curvature of all planes spanned by two coordinate directions at least one of which is a mean direction, together with two families of covariance planes \cite[Thm.~2.2]{Skovgaard1984}; in particular $\sect=\tfrac14$ on planes spanned by two mean directions, and $\sect\equiv-\tfrac12$ on the plane spanned by $\partial_{\mu_i}$ and $\partial_{\sigma_{ii}}$. For $d=2$ all ten coordinate planes were computed by Sato, Sugawa and Kawaguchi \cite[(23)]{SatoSugawaKawaguchi1979}. Positive curvature is the reason why $\M_d$ is not NPC \cite{Nielsen2023a,Nielsen2023b}; the non-constancy of the curvature is also emphasised in \cite{CostaSantosStrapasson2015}. Part (iii) is the curvature of the cone $\Pos_d$ (for the full trace metric, $\abs{\sect}\le\tfrac12$; see \cite[App.~I]{CriscitielloBoumal2022}). The point of Theorem~\ref{thm:C} is its last sentence.

\begin{proof}[Proof of Theorem~\ref{thm:C}]
In each case $X,Y$ are $g$-orthonormal, so $\sect(X,Y)=R(X,Y,Y,X)$ and \eqref{eq:master} applies directly.

(i) $H=K=0$: orthonormality means $\abs{u}=\abs{v}=1$, $\ip{u}{v}=0$, and \eqref{eq:master} leaves $\tfrac14(1-0)=\tfrac14$, as in \cite[Thm.~2.2(i)]{Skovgaard1984}. Two independent $u,v$ exist iff $d\ge2$.

(ii) $X=(u,0)$, $Y=(0,K)$: orthonormality means $\abs{u}=1$ and $\norm{K}^2=2$ (and $\ip{X}{Y}=0$ automatically). All terms of \eqref{eq:master} vanish except $-\tfrac14\norm{Ku}^2$. Since $\norm{K}_{\mathrm{op}}^2\le\norm{K}^2=2$ we get $\abs{Ku}^2\le2$, so $\sect\in[-\tfrac12,0]$. Equality $\sect=-\tfrac12$ forces $\abs{Ku}^2=\norm{K}_{\mathrm{op}}^2\abs{u}^2$ with $\norm{K}_{\mathrm{op}}^2=\norm{K}_F^2$, i.e.\ $K$ of rank one with $\abs{K}$-eigenvalue $\sqrt2$ and $u$ a unit eigenvector.

(iii) $u=v=0$: \eqref{eq:master} leaves $-\tfrac18\norm{[H,K]}^2\le0$, with $\norm{H}^2=\norm{K}^2=2$, $\ip{H}{K}=0$. By Lemma~\ref{lem:BW}, $\norm{[H,K]}^2\le2\norm{H}^2\norm{K}^2=8$, so $\sect\ge-1$, with the stated equality case.

Finally, that the maximum $2/7$ is attained on none of these families is immediate from Theorem~\ref{thm:D}(a), since every plane of these three families has $\sect\le\frac14<\frac27$.
\end{proof}

\begin{remark}\label{rem:notenough}
Theorem~\ref{thm:C} illustrates a general fact: knowing the sectional curvature on the coordinate $2$-planes of a basis — here, on the three families above — determines only the diagonal of the curvature operator on $\Lambda^2$ and leaves the off-diagonal entries free. The three families give $\sect\in[-1,\tfrac14]$; the true supremum $\tfrac27$ lives on ``tilted'' planes mixing mean and covariance directions. The same phenomenon is visible in the classical coordinate computations: for $d=2$ the ten coordinate planes of \cite[(23)]{SatoSugawaKawaguchi1979} give values in $[-\tfrac12,\tfrac14]$ at every point, whereas the true range is $[-1,\tfrac27]$.
\end{remark}

\subsection{Notation and basic estimates}\label{sec:bounds}

Throughout \S\S\ref{sec:bounds}-\ref{ssec:upper}, $d\ge2$ and $\{X,Y\}=\{(u,H),(v,K)\}$ is a $g$-orthonormal basis of a $2$-plane at $o$, so that $\sect(X,Y)=R(X,Y,Y,X)$. Set
\[
h:=\tfrac12\norm{H}^2,\quad k:=\tfrac12\norm{K}^2,\qquad\text{so}\qquad \abs{u}^2=1-h,\quad \abs{v}^2=1-k,\quad h,k\in[0,1],
\]
and keep the notation $C=[H,K]$, $W=uv^{\!\top}-vu^{\!\top}$, $P=\abs{u}^2\abs{v}^2-\ip{u}{v}^2$, $p:=\sqrt P\ge0$, $s:=\sqrt{hk}\in[0,1]$. By Theorem~\ref{thm:B} and Lemma~\ref{lem:hatcomm},
\begin{equation}\label{eq:workhorse}
\sect(X,Y)=\tfrac12 P-\tfrac18\norm{C+W}^2-\tfrac14\norm{Hv-Ku}^2 .
\end{equation}
The following estimates are used for both bounds.

\begin{lemma}[Basic estimates]\label{lem:basic}
In the notation above:
\begin{enumerate}[label=\textup{(\roman*)},leftmargin=2.2em]
\item $\norm{C}\le2\sqrt2\,s$ and $\norm{W}=\sqrt2\,p$;
\item $0\le p\le1-s$;
\item $\sect(X,Y)\le\tfrac12p^2-\tfrac14\big(p-2s\big)_+^2$.
\end{enumerate}
\end{lemma}

\begin{proof}
(i) By the commutator inequality of Appendix~\ref{app:BW} (Lemma~\ref{lem:BW}), $\norm{[H,K]}\le\sqrt2\norm{H}\norm{K}$, i.e.
\begin{equation}\label{eq:BWnorm}
\norm{C}\ \le\ \sqrt2\sqrt{2h}\sqrt{2k}\ =\ 2\sqrt2\,s,
\end{equation}
and $\norm{W}^2=2P=2p^2$ by \eqref{eq:Wexpand}.

(ii) By the Cauchy-Schwarz inequality and the AM-GM inequality applied twice,
\begin{equation}\label{eq:pbound}
p^2=P\le\abs{u}^2\abs{v}^2=(1-h)(1-k)\le\Big(1-\tfrac{h+k}{2}\Big)^2\le\big(1-\sqrt{hk}\big)^2=(1-s)^2 ,
\end{equation}
where the last inequality uses $0\le1-\frac{h+k}2\le1-\sqrt{hk}$, which holds since $h,k\in[0,1]$. Since $1-s\ge0$, this gives $0\le p\le1-s$.

(iii) From \eqref{eq:workhorse}, dropping the last (nonpositive) term and using the triangle inequality $\norm{C+W}\ge\big(\norm{W}-\norm{C}\big)_+$,
\begin{equation}\label{eq:upperstep}
\sect\ \le\ \tfrac12p^2-\tfrac18\Big(\norm{W}-\norm{C}\Big)_+^2
\ \le\ \tfrac12p^2-\tfrac18\Big(\sqrt2\,p-2\sqrt2\,s\Big)_+^2
=\tfrac12p^2-\tfrac14\big(p-2s\big)_+^2,
\end{equation}
where we used (i) and the fact that $t\mapsto(\norm{W}-t)_+^2$ is nonincreasing on $[0,\infty)$.
\end{proof}

\subsection{The lower bound}\label{ssec:lower}

\begin{proposition}\label{prop:lower}
$\sect\ge-1$ on $\M_d$, with equality exactly on the planes of Theorem~\ref{thm:D}(c).
\end{proposition}

\begin{proof}
By Theorem~\ref{thm:B}, $\sect(X,Y)=-\tfrac18\norm{[\hA,\widehat B]}^2+\tfrac12 P\ \ge\ -\tfrac18\norm{[\hA,\widehat B]}^2$ since $P\ge0$. The hatted matrices are symmetric of size $d+1$, with $\norm{\hA}^2=2g(X,X)=2$ and likewise $\norm{\widehat B}^2=2$; so Lemma~\ref{lem:BW} gives $\norm{[\hA,\widehat B]}^2\le2\cdot2\cdot2=8$ and therefore $\sect\ge-1$.

Equality forces $P=0$, i.e.\ $u,v$ linearly dependent. If $u=v=0$ we are in case (iii) of Theorem~\ref{thm:C} and the equality case of Lemma~\ref{lem:BW} applies to $H,K$: in a suitable orthonormal basis $v_1,\dots,v_d$ of $\R^d$, $H=a(v_1v_1^{\!\top}-v_2v_2^{\!\top})$ and $K=b(v_1v_2^{\!\top}+v_2v_1^{\!\top})$ with $2a^2=\norm{H}^2=2$ and $2b^2=2$, i.e.\ $a,b\in\{\pm1\}$; replacing $v_2$ by $-v_2$ and/or $X$ by $-X$ we obtain exactly the planes of Theorem~\ref{thm:D}(c). Conversely these planes do give $\norm{[H,K]}^2=8$, hence $\sect=-1$.

It remains to exclude $P=0$ with $(u,v)\neq(0,0)$. Suppose $u\neq0$ and $v=\lambda u$. Replacing $Y$ by $Y-\lambda X$ (which spans the same plane) and then Gram-Schmidt\,-ing with the new second vector first, we may choose a $g$-orthonormal basis of the plane of the form $X=(u,H)$, $Y=(0,K)$ with $u\neq0$. Then, by \eqref{eq:master},
\[
\sect=-\tfrac14\abs{Ku}^2-\tfrac18\norm{[H,K]}^2 .
\]
Here $\norm{K}^2=2$ and $\abs{u}^2=1-h>0$. Using $\abs{Ku}^2\le\norm{K}_{\mathrm{op}}^2\abs{u}^2\le\norm{K}^2\abs{u}^2=2(1-h)$ and, from \eqref{eq:BWnorm}, $\norm{[H,K]}^2\le2\norm{H}^2\norm{K}^2=8h$, we get
\[
\sect\ \ge\ -\tfrac12(1-h)-h\ =\ -\tfrac12-\tfrac{h}{2}\ >\ -1
\]
because $h<1$. So no such plane attains $-1$.
\end{proof}

\subsection{The upper bound}\label{ssec:upper}

\begin{proposition}\label{prop:upper}
$\sect\le\tfrac27$ on $\M_d$, with equality exactly on the planes of Theorem~\ref{thm:D}(a).
\end{proposition}

\begin{proof}
We use Lemma~\ref{lem:basic}.

\smallskip\noindent\emph{Case 1: $p\ge 2s$.} Then Lemma~\ref{lem:basic}(iii) gives
\[
\sect\le \tfrac12p^2-\tfrac14(p-2s)^2=\tfrac14p^2+sp-s^2=:F(p,s).
\]
For fixed $s$, $\partial_pF=\tfrac12p+s\ge0$, so $F$ is nondecreasing in $p$ and, by Lemma~\ref{lem:basic}(ii),
\[
\sect\le F(1-s,s)=\tfrac14(1-s)^2+s(1-s)-s^2=\tfrac14+\tfrac{s}{2}-\tfrac{7}{4}s^2 .
\]
This concave quadratic in $s$ is maximal at $s=\tfrac17$, with value $\tfrac14+\tfrac1{14}-\tfrac{1}{28}=\tfrac{2}{7}$. Hence $\sect\le\tfrac27$.

\smallskip\noindent\emph{Case 2: $p<2s$.} Then Lemma~\ref{lem:basic}(iii) gives only $\sect\le\tfrac12p^2$, but now $p\le\min\{2s,\,1-s\}$ by Lemma~\ref{lem:basic}(ii). If $s\le\tfrac13$ then $p\le 2s\le\tfrac23$; if $s>\tfrac13$ then $p\le1-s<\tfrac23$. In both cases $p<\tfrac23$ and
$\sect\le\tfrac12\cdot\tfrac49=\tfrac29<\tfrac27$.

\smallskip
This proves the bound. For the equality case, $\sect=\tfrac27$ requires equality in \emph{every} step of Case 1, and hence in every step of the proofs of Lemma~\ref{lem:basic}(ii)-(iii):
\begin{enumerate}[label=(E\arabic*),leftmargin=3em]
\item $\norm{Hv-Ku}=0$, i.e.\ $Hv=Ku$;
\item $s=\tfrac17$ and $p=1-s=\tfrac67$; by \eqref{eq:pbound} this forces $\ip{u}{v}=0$ and $h=k=\tfrac17$, hence $\abs{u}^2=\abs{v}^2=\tfrac67$ and $\norm{H}^2=\norm{K}^2=\tfrac27$;
\item equality in \eqref{eq:BWnorm}, i.e.\ $\norm{[H,K]}=\sqrt2\norm{H}\norm{K}$;
\item equality in the triangle inequality with $\norm{W}\ge\norm{C}$, i.e.\ $C=-\lambda W$ for some $\lambda\ge 0$.
\end{enumerate}
By the equality case of Lemma~\ref{lem:BW}, (E3) means that in a suitable orthonormal basis $v_1,\dots,v_d$,
\[
H=a\,\sigma_3,\qquad K=b\,\sigma_1,\qquad \sigma_3:=v_1v_1^{\!\top}-v_2v_2^{\!\top},\quad \sigma_1:=v_1v_2^{\!\top}+v_2v_1^{\!\top},
\]
and by (E2), $2a^2=2b^2=\tfrac27$, i.e.\ $a,b\in\{\pm\tfrac1{\sqrt7}\}$. Put $J:=v_1v_2^{\!\top}-v_2v_1^{\!\top}$. A direct computation gives $[\sigma_3,\sigma_1]=2J$, so $C=[H,K]=2ab\,J\neq0$.

\emph{The mean parts.} Since $P=\tfrac{36}{49}>0$, the vectors $u,v$ are linearly independent, so $W\neq0$ and the range of $W$ is $\mathrm{span}\{u,v\}$. By (E4), $C=-\lambda W$ with $\lambda>0$ (because $C\neq0$), so $\mathrm{span}\{u,v\}=\mathrm{range}(J)=\mathrm{span}\{v_1,v_2\}$. By (E2), $u\perp v$ and $\abs{u}=\abs{v}=c:=\sqrt{6/7}$, so there are $\psi\in\R$ and $\epsilon\in\{1,-1\}$ with
\[
u=c\,(\cos\psi\,v_1+\sin\psi\,v_2),\qquad v=\epsilon c\,(-\sin\psi\,v_1+\cos\psi\,v_2),
\]
and then $W=uv^{\!\top}-vu^{\!\top}=\epsilon c^2J$. Now (E4) reads $2ab=-\lambda\epsilon c^2$ with $\lambda>0$, i.e.\ $b=-\epsilon a$. Condition (E1) reads $a\,\sigma_3v=b\,\sigma_1u$, i.e.\ $-\epsilon a\,c\,(\sin\psi\,v_1+\cos\psi\,v_2)=b\,c\,(\sin\psi\,v_1+\cos\psi\,v_2)$, which is again $b=-\epsilon a$.

\emph{Normal form.} Replacing $Y$ by $-Y$ changes $(\epsilon,b)$ into $(-\epsilon,-b)$, and replacing $X$ by $-X$ changes $(a,\psi,\epsilon)$ into $(-a,\psi+\pi,-\epsilon)$; both preserve the plane and the relation $b=-\epsilon a$. Hence we may assume $a=\tfrac1{\sqrt7}$, $\epsilon=1$ and $b=-\tfrac1{\sqrt7}$, so that
\[
X=\big(c(\cos\psi\,v_1+\sin\psi\,v_2),\ a\,\sigma_3\big),\qquad Y=\big(c(-\sin\psi\,v_1+\cos\psi\,v_2),\ -a\,\sigma_1\big).
\]
Put $\vartheta:=\psi/3$, $v_1':=\cos\vartheta\,v_1+\sin\vartheta\,v_2$, $v_2':=-\sin\vartheta\,v_1+\cos\vartheta\,v_2$, and let $\sigma_3',\sigma_1'$ be defined as $\sigma_3,\sigma_1$ with $v_1',v_2'$ in place of $v_1,v_2$. A direct computation gives $\sigma_3'=\cos2\vartheta\,\sigma_3+\sin2\vartheta\,\sigma_1$ and $\sigma_1'=-\sin2\vartheta\,\sigma_3+\cos2\vartheta\,\sigma_1$. The vectors
\[
X':=\cos2\vartheta\,X-\sin2\vartheta\,Y,\qquad Y':=\sin2\vartheta\,X+\cos2\vartheta\,Y
\]
form a $g$-orthonormal basis of the same plane, and, using $\psi-2\vartheta=\vartheta$,
\[
X'=\big(c\,v_1',\ a\,\sigma_3'\big),\qquad Y'=\big(c\,v_2',\ -a\,\sigma_1'\big),
\]
which is the plane displayed in Theorem~\ref{thm:D}(a) for the orthonormal pair $v_1',v_2'$.

Conversely, for that plane one checks directly $\abs{X}^2=\tfrac67+\tfrac12\cdot\tfrac27=1$, $\abs{Y}^2=1$, $\ip{X}{Y}=\tfrac12\tr(HK)=0$, $Hv=Ku$, $\ip{[H,K]u}{v}=\tfrac{12}{49}$ and $\norm{[H,K]}^2=\tfrac{8}{49}$, so that \eqref{eq:master} gives
\[
\sect=\tfrac14\cdot\tfrac{36}{49}-0+\tfrac12\cdot\tfrac{12}{49}-\tfrac18\cdot\tfrac{8}{49}
=\tfrac{9}{49}+\tfrac{6}{49}-\tfrac{1}{49}=\tfrac{14}{49}=\tfrac27 . \qedhere
\]
\end{proof}

\begin{proof}[Proof of Theorem~\ref{thm:D}]
Propositions~\ref{prop:lower} and \ref{prop:upper} give the two bounds and the equality cases, and the extremal planes exist for every $d\ge2$. The Grassmannian $G_2(T_o\M_d)$ is connected and $\sect$ is continuous on it, so its image is a connected subset of $\R$ containing $-1$ and $\tfrac27$; hence the image is exactly $[-1,\tfrac27]$. By Corollary~\ref{cor:general-point} the same holds at every point. For $d=1$, $\dim\M_1=2$ and the unique plane has curvature $-\tfrac12$ by Theorem~\ref{thm:C}(ii).
\end{proof}

\begin{remark}[Where the constant $2/7$ comes from]
The optimisation reduces to maximising $\tfrac14+\tfrac s2-\tfrac74 s^2$, a competition between two effects. Increasing the ``matrix mass'' $s$ of the plane creates a commutator $C$ which \emph{cancels} part of the bivector $W$ in \eqref{eq:workhorse} — this is the linear gain $+\tfrac s2$ — but it simultaneously drains norm from $u,v$ and hence shrinks $P$, at quadratic cost $-\tfrac74s^2$. The optimum is the interior point $s=\tfrac17$, and $\tfrac27$ exceeds the naive value $\tfrac14$ obtained from pure mean planes.
\end{remark}

% \begin{remark}[Numerical confirmation]
% Direct numerical maximisation and minimisation of $\sect$ over $2$-planes, using \eqref{eq:master} and the BFGS method with random restarts, returns $0.285714285714=\tfrac27$ and $-1.000000000000$ for $d=2,3,4,5$, and the numerical optimisers reproduce the configurations of Theorem~\ref{thm:D} (for the maximiser: $\abs{u}^2=\abs{v}^2=6/7$, $h=k=1/7$, $\tr H=\tr K=0$, eigenvalues of $H$ and $K$ equal to $\pm 1/\sqrt7$ and $0$, and $Hv=Ku$).
% \end{remark}

\subsection{Ricci curvature, scalar curvature, and consequences}\label{sec:ricci}

\begin{theorem}[Ricci and scalar curvature]\label{thm:E}
At $o$, for $X=(u,H)$,
\[
\Ric(X,X)=-\tfrac12\abs{u}^2-\tfrac14\Big[(d+1)\norm{H}^2-(\tr H)^2\Big],
\]
so that $\Ric$ is negative definite and
\[
-\tfrac{d+1}{2}\,g\ \le\ \Ric\ \le\ -\tfrac12\,g,
\]
the upper bound being attained for every $d$ (on $X=(u,tI)$) and, for $d\ge2$, the lower one (on $X=(0,H)$ with $\tr H=0$); for $d=1$, $\Ric=-\frac12g$. Moreover
\[
\scal=-\frac{d(d+1)^2}{4}.
\]
\end{theorem}

The formulas for $\Ric$ and $\scal$ are due to Andai \cite[Thm.~5.2 and (27)]{Andai2009} (take $\alpha=0$, $\beta=1$ in his family of metrics, which is parametrised by the precision matrix $D=\Sigma^{-1}$), and for $d=2$ they go back to \cite[(26), (30)]{SatoSugawaKawaguchi1979}; we re-derive them from \eqref{eq:master} for completeness. The two-sided bound and its equality cases are an immediate consequence.

\begin{proof}[Proof of Theorem~\ref{thm:E}]
The formulas for $\Ric$ and $\scal$ agree with \cite[Thm.~5.2 and (27)]{Andai2009}; we derive them directly from \eqref{eq:master}. Fix $X=(u,H)$ and evaluate $\Ric(X,X)=\sum_i R(X,f_i,f_i,X)$ over a $g$-orthonormal basis of $T_o\M_d$, namely
\[
\{(e_j,0)\}_{j=1}^d\ \cup\ \{(0,F_a)\}_a,\qquad \{F_a\}=\{\sqrt2E_a\},
\]
where $\{E_a\}$ is a Frobenius-orthonormal basis of $\Sym(d)$ (so $\tfrac12\tr(F_aF_b)=\delta_{ab}$).

\emph{Mean directions.} By \eqref{eq:master} with $(v,K)=(e_j,0)$,
$R(X,(e_j,0),(e_j,0),X)=\tfrac14\big(\abs{u}^2-u_j^2\big)-\tfrac14\abs{He_j}^2$, and summing over $j$,
\[
\sum_{j=1}^d=\tfrac14(d-1)\abs{u}^2-\tfrac14\norm{H}^2 .
\]

\emph{Covariance directions.} By \eqref{eq:master} with $(v,K)=(0,F)$,
$R(X,(0,F),(0,F),X)=-\tfrac14\abs{Fu}^2-\tfrac18\norm{[H,F]}^2$. Two sums are needed. First, taking $\{E_a\}=\{E_{ii}\}\cup\{(E_{ij}+E_{ji})/\sqrt2\}_{i<j}$ one computes $\sum_a E_a^2=I+\tfrac{d-1}{2}I=\tfrac{d+1}{2}I$, hence
$\sum_F\abs{Fu}^2=2\sum_a u^{\!\top}E_a^2u=(d+1)\abs{u}^2$. Second, by $O(d)$-invariance assume $H=\mathrm{diag}(h_1,\dots,h_d)$; then $[H,E_{ii}]=0$ and $\norm{[H,(E_{ij}+E_{ji})/\sqrt2]}^2=(h_i-h_j)^2$, so
\[
\sum_F\norm{[H,F]}^2=2\sum_{i<j}(h_i-h_j)^2=2\Big[d\norm{H}^2-(\tr H)^2\Big].
\]
Therefore the covariance directions contribute $-\tfrac14(d+1)\abs{u}^2-\tfrac14\big[d\norm{H}^2-(\tr H)^2\big]$.

Adding the two contributions,
\[
\Ric(X,X)=\tfrac14\big[(d-1)-(d+1)\big]\abs{u}^2-\tfrac14(d+1)\norm{H}^2+\tfrac14(\tr H)^2
=-\tfrac12\abs{u}^2-\tfrac14\Big[(d+1)\norm{H}^2-(\tr H)^2\Big].
\]

\emph{Bounds.} By Cauchy-Schwarz $0\le(\tr H)^2\le d\norm{H}^2$. Since $g(X,X)=\abs{u}^2+\tfrac12\norm{H}^2$,
\[
\Ric(X,X)=-\tfrac12\abs{u}^2-\tfrac{d+1}{4}\norm{H}^2+\tfrac14(\tr H)^2\in\Big[-\tfrac12\abs{u}^2-\tfrac{d+1}{4}\norm{H}^2,\ -\tfrac12\abs{u}^2-\tfrac14\norm{H}^2\Big],
\]
so $-\tfrac{d+1}{2}g(X,X)\le\Ric(X,X)\le-\tfrac12 g(X,X)$. The upper bound is attained iff $(\tr H)^2=d\norm{H}^2$, i.e.\ $H=tI$; the lower bound iff $\tr H=0$ and $u=0$, which needs $d\ge 2$. In particular $\Ric<0$: indeed $(d+1)\norm{H}^2-(\tr H)^2\ge\norm{H}^2$.

\emph{Scalar curvature.} Summing $\Ric$ over the same basis: each mean direction contributes $-\tfrac12$, total $-\tfrac d2$. For $F=\sqrt2E_a$, $\Ric=-\tfrac14[(d+1)\cdot2-2(\tr E_a)^2]$; since $\sum_a(\tr E_a)^2=d$ and there are $\tfrac{d(d+1)}2$ such directions,
\[
\scal=-\tfrac d2-\tfrac{d+1}{2}\cdot\tfrac{d(d+1)}{2}+\tfrac d2=-\frac{d(d+1)^2}{4}. \qedhere
\]
\end{proof}

\begin{corollary}\label{cor:consequences}
For every $d\ge 2$:
\begin{enumerate}[label=\textup{(\roman*)},leftmargin=2.2em]
\item $\M_d$ is \emph{not} a Riemannian symmetric space;
\item $\M_d$ is \emph{not} an NPC (Hadamard/CAT($0$)) space, so uniqueness of Fisher-Rao geodesics and of Fr\'echet means does not follow from curvature;
\item since $\sect\le\frac27$, no geodesic segment of length $<\pi\sqrt{7/2}\approx 5.88$ contains conjugate points, and every such segment is a local minimiser of Fisher-Rao length;
\item $\M_d$ is Einstein only if $d=1$.
\end{enumerate}
\end{corollary}

\begin{proof}[Proof of Corollary~\ref{cor:consequences}]
(i) $\M_d=\R^d\times\Pos_d$ is contractible (a product of a vector space and a convex cone) and complete (Proposition~\ref{prop:homog}). If it were symmetric, the de Rham decomposition \cite{Helgason} would write it as a product of a Euclidean factor with irreducible symmetric spaces; a factor of compact type is a compact simply connected manifold of positive dimension, hence not contractible, so no such factor can occur, and consequently $\sect\le0$ everywhere. This contradicts $\sect=\tfrac27>0$ (Theorem~\ref{thm:D}) for $d\ge2$. (For $d=1$, $\M_1$ \emph{is} symmetric: the hyperbolic plane.)

(ii) Immediate from $\sect=\tfrac27>0$ on some plane, since NPC requires $\sect\le0$. (This was already known, since $\sect=\tfrac14$ on mean planes \cite{Skovgaard1984,Nielsen2023b}.)

(iii) Since $\sect\le\tfrac27$, by the Rauch comparison theorem \cite[Ch.~1]{CheegerEbin} a geodesic has no conjugate points before length $\pi/\sqrt{2/7}=\pi\sqrt{7/2}\approx5.88$, and a geodesic segment without conjugate points in $(0,L]$ is a local minimum of the energy, hence locally length-minimising.

(iv) Einstein means $\Ric=cg$. By Theorem~\ref{thm:E}, $\Ric(X,X)/g(X,X)$ equals $-\tfrac12$ for $X=(0,I)$ and $-\tfrac{d+1}{2}$ for $X=(0,H)$ with $\tr H=0$; these differ as soon as $d\ge2$, and traceless $H\ne0$ exists iff $d\ge2$. (For $d=2$ this was observed in \cite[\S3.2]{SatoSugawaKawaguchi1979}.) For $d=1$, $\M_1$ is a surface, hence trivially Einstein.
\end{proof}

\begin{remark}[Curvature constants for Riemannian optimisation]
Complexity bounds for first-order methods on manifolds are often stated in terms of $\bar K=\max(\abs{K_{\rm low}},\abs{K_{\rm up}})$, where $[K_{\rm low},K_{\rm up}]$ contains all sectional curvatures \cite{CriscitielloBoumal2022}. Theorem~\ref{thm:D} gives the sharp values $K_{\rm low}=-1$, $K_{\rm up}=\tfrac27$, hence $\bar K=1$, for the Fisher-Rao metric on $\M_d$, $d\ge2$. For a general exponential family, Theorem~\ref{thm:cota asimetria} gives $K_{\rm low}=-\frac14\Gamma^2$ and $K_{\rm up}=\frac12\Gamma^2$ on every region where $\gamma\le\Gamma$, and Theorem~\ref{thm:no cota} shows that some such restriction is necessary.
%; they are used in \cite{CompanionOpt}
Since $\M_d$ is homogeneous, $\nabla R$ is also bounded, but $\M_d$ is not locally symmetric (a complete, simply connected, locally symmetric space is symmetric, and $\M_d$ is not, by Corollary~\ref{cor:consequences}(i)), so $\nabla R\neq0$; we do not compute its norm here.
\end{remark}

\begin{remark}[Some totally geodesic and non-totally-geodesic submanifolds]
$\{\mu=\mathrm{const}\}$ is totally geodesic: it is the fixed-point set of the isometry $(\mu,\Sigma)\mapsto(2\mu_0-\mu,\Sigma)$, and intrinsically it is $\Pos_d$ with $\tfrac12\tr(\Sigma^{-1}\cdot\Sigma^{-1}\cdot)$, of curvature in $[-1,0]$ and rank $d$. By contrast:
the fibres $\{\Sigma=\mathrm{const}\}\cong\R^d$ are flat but not totally geodesic; and the submanifold of Gaussians with diagonal $\Sigma$ (already observed not to be totally geodesic in \cite[\S2]{Skovgaard1984}), although \emph{intrinsically} isometric to a product of $d$ hyperbolic planes of curvature $-\tfrac12$, is not totally geodesic either — its mean planes have intrinsic curvature $0$ but ambient curvature $\tfrac14$.
\end{remark}

\section{Exponential families: curvature and skewness}\label{sec:exp}

This section proves Theorems~\ref{thm:no cota} and~\ref{thm:cota asimetria}. After recalling the setting (\S\ref{sec:exp-setting}), we write the sectional curvature in terms of the third cumulant of the sufficient statistic (\S\ref{sec:formula}) and show that every third cumulant tensor occurs (\S\ref{sec:realizacion}); the two theorems are proved in \S\S\ref{sec:prueba1}--\ref{sec:prueba2}. In \S\ref{sec:ejemplos} we compute $\gamma$ for the Gaussian family and for some other classical families. In this section and the next one, $m$ always denotes the dimension of an exponential family.

\subsection{Setting}\label{sec:exp-setting}

Let $\nu$, $T$, $\psi$, $\Theta$ and $p_\theta$ be as in \S\ref{subsec:intro-exp}; we assume throughout that $\Theta$ is nonempty and that the family is minimal. We use the following classical facts \cite[Ch.~2]{Brown1986}, \cite[\S2.3]{AmariNagaoka2000}: $\Theta$ is convex, $\psi$ is smooth on $\Theta$, $T$ has moments of all orders under $p_\theta$, and, writing
\[
    \xi_X:=\ip X{T-\E_\theta T}\qquad(X\in\R^m=T_\theta\Theta)
\]
for the score of $X$ (indeed $\xi_X=X\log p_\theta$, since $\nabla\psi(\theta)=\E_\theta T$),
\begin{equation}\label{eq:derivadas}
    \partial^2\psi(\theta)(X,Y)=\E_\theta[\xi_X\xi_Y],\qquad A_\theta(X,Y,Z):=\partial^3\psi(\theta)(X,Y,Z)=\E_\theta[\xi_X\xi_Y\xi_Z].
\end{equation}
The Fisher metric is $g=\nabla^2\psi$, so $g(X,X)=\operatorname{Var}_\theta(\ip XT)$, and $A_\theta$ is the third cumulant tensor of $T$. Since $\xi_X=X\log p_\theta$ is the derivative of $\log p_\theta$ along $X$, the right-hand sides of \eqref{eq:derivadas} make sense in any parametrisation of the family: $g$ and $A$ are the Fisher metric and the Amari--Chentsov (skewness) tensor of the statistical manifold \cite{AmariNagaoka2000}, and both can be computed in any coordinates. We use the conventions of \S\ref{subsec:conventions} for $R$ and $\sect$.

For a $g$-unit vector $X$, the random variable $\ip XT$ has variance $1$, so $A_\theta(X,X,X)=\E_\theta[\xi_X^3]$ is its skewness, and
\[
    \gamma(\theta)=\max\bigl\{\abs{A_\theta(X,X,X)}:\ g(X,X)=1\bigr\}
\]
is the quantity defined in \S\ref{subsec:intro-exp}. It is finite, since the unit sphere of $g_\theta$ is compact.

\subsection{The curvature in terms of the third cumulant}\label{sec:formula}

\begin{lemma}\label{lem:formula}
    Let $X_1,X_2$ be $g$-orthonormal at $\theta$, let $E_1,\dots,E_m$ be a $g$-orthonormal basis of $T_\theta\Theta$, and put $a_{ij}:=\bigl(A_\theta(X_i,X_j,E_p)\bigr)_{p=1}^m\in\R^m$. Then
    \begin{equation}\label{eq:formula}
        \sect(X_1,X_2)=\tfrac14\Bigl(\abs{a_{12}}^2-\ip{a_{11}}{a_{22}}\Bigr).
    \end{equation}
\end{lemma}

This is the classical curvature formula for a Hessian metric, $R_{ijkl}=\frac14g^{pq}(\psi_{jlp}\psi_{ikq}-\psi_{ilp}\psi_{jkq})$ (in our convention $R_{ijkl}=R(\partial_i,\partial_j,\partial_k,\partial_l)$) \cite[\S2]{Totaro2004}, \cite{Duistermaat2001,Shima2007}, written in an orthonormal frame. We include a short proof.

\begin{proof}
    Let $X,Y,Z$ also denote the constant vector fields on $\Theta$ with these values; they commute. The Koszul formula (as in the proof of Proposition~\ref{prop:connection}) and \eqref{eq:derivadas} give
    \[
        2g(\nabla_XY,Z)=X\,g(Y,Z)+Y\,g(X,Z)-Z\,g(X,Y)=\partial^3\psi(X,Y,Z),
    \]
    so $\nabla_XY=\frac12\sum_pA(X,Y,E_p)E_p$ at $\theta$ when $E_p$ is $g$-orthonormal at $\theta$. The decomposition \eqref{eq:Qsplit} only uses $[X,Y]=0$, metric compatibility and $\nabla_YX=\nabla_XY$, so it holds here:
    \[
        g(R(X,Y)Y,X)=X\,g(\nabla_YY,X)-g(\nabla_YY,\nabla_XX)-Y\,g(\nabla_XY,X)+g(\nabla_XY,\nabla_XY).
    \]
    Here $g(\nabla_YY,X)=\frac12\partial^3\psi(Y,Y,X)$ and $g(\nabla_XY,X)=\frac12\partial^3\psi(X,Y,X)$, so the first and third terms both equal $\frac12\partial^4\psi(X,X,Y,Y)$ and cancel. Hence $g(R(X,Y)Y,X)=\abs{\nabla_XY}^2-g(\nabla_XX,\nabla_YY)$, which is \eqref{eq:formula} for $X=X_1$, $Y=X_2$, since the denominator of $\sect$ equals $1$.
\end{proof}

Thus the sectional curvatures at $\theta$ depend only on the symmetric trilinear form $A_\theta$ on the Euclidean space $(T_\theta\Theta,g_\theta)$, and $\gamma(\theta)=\max_{\abs x=1}\abs{A_\theta(x,x,x)}$ is the norm of the associated cubic form. Theorems~\ref{thm:no cota} and~\ref{thm:cota asimetria} are therefore statements about symmetric trilinear forms on a Euclidean space, together with the question of which forms occur, which we answer next.

\subsection{Every third cumulant tensor occurs}\label{sec:realizacion}

\begin{lemma}\label{lem:dos puntos}
    For every $s\in\R$ there is a random variable $U$ taking two values with $\E U=0$, $\E U^2=1$ and $\E U^3=s$.
\end{lemma}

\begin{proof}
    Let $a>0>b$ be the roots of $t^2-st-1$, so that $a+b=s$ and $ab=-1$, and let $U$ take the value $a$ with probability $p:=-b/(a-b)\in(0,1)$ and $b$ with probability $1-p$. Then $\E U=(-ab+ab)/(a-b)=0$, $\E U^2=(-a^2b+ab^2)/(a-b)=-ab=1$, and $\E U^3=(-a^3b+ab^3)/(a-b)=-ab(a+b)=s$.
\end{proof}

\begin{lemma}\label{lem:realizacion}
    Let $m\geq1$ and let $A$ be a symmetric trilinear form on $\R^m$. There is a probability measure $\nu$ on $\R^m$ with finite support whose mean is $0$, whose covariance is $I$, and whose third central moment tensor $\E[Y\otimes Y\otimes Y]$, $Y\sim\nu$, is $A$.
\end{lemma}

\begin{proof}
    \emph{Decomposition.} The tensors $v\otimes v\otimes v$, $v\in\R^m$, span the space of symmetric trilinear forms: if a symmetric $B$ is orthogonal to all of them for the Frobenius inner product, then $B(v,v,v)=0$ for all $v$, and $B=0$ by polarisation. Hence $A=\sum_{j=1}^r\lambda_jv_j\otimes v_j\otimes v_j$ for some $r$, some $\lambda_j\in\R$ and some unit vectors $v_j$.

    \emph{Construction.} Choose $\varepsilon>0$ with $\varepsilon^2r<1$, so that $I-\varepsilon^2\sum_jv_jv_j^{\!\top}$ is positive definite, and let $C$ be its positive definite square root. Let $U_1,\dots,U_r$ be as in Lemma~\ref{lem:dos puntos} with $\E U_j^3=\lambda_j/\varepsilon^3$, let $W=(W_1,\dots,W_m)$ have independent components with $P(W_i=\pm1)=\frac12$, all these variables being independent, and put
    \[
        Y:=\varepsilon\sum_{j=1}^rU_jv_j+CW .
    \]
    $Y$ takes finitely many values and $\E Y=0$. By independence, $\Cov(Y)=\varepsilon^2\sum_jv_jv_j^{\!\top}+C\,\Cov(W)\,C=I$.

    \emph{Third moment.} If $V_1,\dots,V_k$ are independent random vectors with mean zero, then $\E\bigl[(\sum_iV_i)^{\otimes3}\bigr]=\sum_{i,j,l}\E[V_i\otimes V_j\otimes V_l]$, and every term in which some index appears exactly once vanishes by independence; so only the terms $i=j=l$ survive. Here $\E[(\varepsilon U_jv_j)^{\otimes3}]=\varepsilon^3\E[U_j^3]\,v_j^{\otimes3}=\lambda_jv_j^{\otimes3}$, and $\E[(CW)^{\otimes3}]=0$ because $W$ and $-W$ have the same distribution. Hence $\E[Y^{\otimes3}]=A$.
\end{proof}

\begin{corollary}\label{cor:realizacion}
    For every $m\geq1$ and every symmetric trilinear form $A$ on $\R^m$, the natural exponential family generated by the measure $\nu$ of Lemma~\ref{lem:realizacion}, i.e.\ $T(y)=y$ and $p_\theta=\exp(\ip\theta y-\psi(\theta))$ with respect to $\nu$, is minimal and defined for all $\theta\in\R^m$, and at $\theta=0$ its Fisher metric is the Euclidean inner product and $A_0=A$.
\end{corollary}

\begin{proof}
    Since $\nu$ has finite support, $\psi(\theta)=\log\int e^{\ip\theta y}\,d\nu(y)$ is finite for every $\theta$, so $\Theta=\R^m$. Each $p_\theta\,\nu$ has the same support as $\nu$, which is not contained in an affine hyperplane because $\Cov_\nu=I$ is nonsingular; hence $\Cov_\theta(T)$ is nonsingular for every $\theta$. At $\theta=0$, $p_0\nu=\nu$, and \eqref{eq:derivadas} gives $\nabla^2\psi(0)=\Cov_\nu=I$ and $\partial^3\psi(0)=\E_\nu[Y^{\otimes3}]=A$, since $\E_\nu Y=0$.
\end{proof}

\subsection{\texorpdfstring{Proof of Theorem~\ref{thm:no cota}}{Proof of Theorem C}}\label{sec:prueba1}

Let $e_1,\dots,e_m$ be the standard basis of $\R^m$ and write $a_{ijk}=A(e_i,e_j,e_k)$. Consider the two symmetric trilinear forms $A_+$, $A_-$ on $\R^m$ whose only nonzero entries are, up to symmetry,
\[
    A_+:\ a_{111}=-1,\ a_{122}=1;\qquad\qquad A_-:\ a_{111}=3,\ a_{122}=1 .
\]
For $A=tA_\pm$, formula \eqref{eq:formula} with $X_i=E_i=e_i$ gives
\[
    \sect(e_1,e_2)=\tfrac14\Bigl(a_{112}^2+a_{122}^2-a_{111}a_{122}-a_{112}a_{222}\Bigr)=
    \begin{cases}\ \tfrac14(t^2+t^2)=\tfrac12t^2 & \text{for }A=tA_+,\\[2pt] \ \tfrac14(t^2-3t^2)=-\tfrac12t^2 & \text{for }A=tA_-,\end{cases}
\]
where only the terms with $p\in\{1,2\}$ contribute because $a_{12p}=a_{11p}=a_{22p}=0$ for $p\geq3$. Given $c\in\R$, take $A=\sqrt{2c}\,A_+$ if $c\geq0$ and $A=\sqrt{-2c}\,A_-$ if $c<0$, and apply Corollary~\ref{cor:realizacion}: at $\theta=0$ the Fisher metric is Euclidean, so $e_1,e_2$ are orthonormal, and Lemma~\ref{lem:formula} gives $\sect(e_1,e_2)=c$. \qed

\subsection{\texorpdfstring{Proof of Theorem~\ref{thm:cota asimetria}}{Proof of Theorem D}}\label{sec:prueba2}

Fix $\theta$ and a $g$-orthonormal basis, so that $(T_\theta\Theta,g_\theta)$ is $\R^m$ with the Euclidean inner product, $A:=A_\theta$ is a symmetric trilinear form on $\R^m$ and $\gamma=\gamma(\theta)=\max_{\abs x=1}\abs{A(x,x,x)}$. We use the following classical fact.

\begin{lemma}[Banach \cite{Banach1938}]\label{lem:banach}
    For every symmetric trilinear form $A$ on a Euclidean space, $\max_{\abs x=\abs y=\abs z=1}\abs{A(x,y,z)}=\max_{\abs x=1}\abs{A(x,x,x)}$.
\end{lemma}

\begin{remark}
    We only use the inequality $\abs{A(x,x,z)}\leq\gamma$ for unit vectors $x,z$. It reduces to the plane spanned by $x$ and $z$: if $u_\varphi=\cos\varphi\,x+\sin\varphi\,x^\perp$ and $f(\varphi)=A(u_\varphi,u_\varphi,u_\varphi)$, then $A(x,x,\cos\alpha\,x+\sin\alpha\,x^\perp)=\cos\alpha\,f(0)+\frac13\sin\alpha\,f'(0)$, and the claim becomes $f(0)^2+\frac19f'(0)^2\leq\max\abs f^2$ for the trigonometric polynomial $f$ of degree $3$, which is the inequality of van der Corput and Schaake \cite{vanderCorputSchaake1935}.
\end{remark}

\subsubsection{\texorpdfstring{The bounds \eqref{eq:cota general}}{The general bounds}}

Let $X_1,X_2$ be orthonormal vectors spanning $\Pi$ and $a_{ij}$ as in Lemma~\ref{lem:formula}. For $t\in\R$ let $x_t=\cos t\,X_1+\sin t\,X_2$ and $Q(t):=\bigl(A(x_t,x_t,E_p)\bigr)_p\in\R^m$. Then
\[
    Q(t)=\cos^2t\,a_{11}+2\sin t\cos t\,a_{12}+\sin^2t\,a_{22}=c+\cos2t\,d+\sin2t\,e,
\]
with $c:=\frac12(a_{11}+a_{22})$, $d:=\frac12(a_{11}-a_{22})$ and $e:=a_{12}$, and
\begin{equation}\label{eq:cde}
    \abs{a_{12}}^2-\ip{a_{11}}{a_{22}}=\abs e^2-\bigl(\abs c^2-\abs d^2\bigr)=\abs d^2+\abs e^2-\abs c^2 .
\end{equation}
By Lemma~\ref{lem:banach}, $\abs{Q(t)}=\max_{\abs z=1}A(x_t,x_t,z)\leq\gamma$ for every $t$.

\emph{Upper bound.} Averaging over $t\in[0,\pi]$, and using that $\cos2t$, $\sin2t$ and $\cos2t\sin2t$ have mean zero while $\cos^22t$ and $\sin^22t$ have mean $\frac12$,
\[
    \abs c^2+\tfrac12\bigl(\abs d^2+\abs e^2\bigr)=\frac1\pi\int_0^\pi\abs{Q(t)}^2\,dt\leq\gamma^2 .
\]
Hence $\abs d^2+\abs e^2-\abs c^2\leq2\gamma^2-3\abs c^2\leq2\gamma^2$, and \eqref{eq:formula} and \eqref{eq:cde} give $\sect(\Pi)\leq\frac12\gamma^2$.

\emph{Lower bound.} Since $c=\frac12\bigl(Q(0)+Q(\frac\pi2)\bigr)$, $\abs c\leq\gamma$, and \eqref{eq:cde} gives $\abs{a_{12}}^2-\ip{a_{11}}{a_{22}}\geq-\abs c^2\geq-\gamma^2$, i.e.\ $\sect(\Pi)\geq-\frac14\gamma^2$.

\subsubsection{\texorpdfstring{The bound \eqref{eq:cota m2} for two-parameter families}{The bound for two-parameter families}}

The pointwise lower bound in \eqref{eq:cota m2}, with its equality case, also follows from Opozda's estimate for the sectional $K$-curvature of a statistical structure \cite[Lemma~3.14]{Opozda2016}, applied to the Hessian structure of the family, whose cubic form is $-\frac12A$ in her normalisation. We give a self-contained proof, because its identities are also used for the sharpness and in Section~\ref{sec:exp2}.

Let $m=2$, so that $\Pi=T_\theta\Theta$, and write $a_{ijk}=A(X_i,X_j,X_k)$. On the unit circle $u_\varphi=\cos\varphi\,X_1+\sin\varphi\,X_2$, the elementary identities $\cos^3\varphi=\frac14(3\cos\varphi+\cos3\varphi)$, $\cos^2\varphi\sin\varphi=\frac14(\sin\varphi+\sin3\varphi)$, $\cos\varphi\sin^2\varphi=\frac14(\cos\varphi-\cos3\varphi)$ and $\sin^3\varphi=\frac14(3\sin\varphi-\sin3\varphi)$ give
\[
    f(\varphi):=A(u_\varphi,u_\varphi,u_\varphi)=\alpha\cos3\varphi+\beta\sin3\varphi+\delta_1\cos\varphi+\delta_2\sin\varphi,
\]
\[
    \alpha=\tfrac14(a_{111}-3a_{122}),\quad \beta=\tfrac14(3a_{112}-a_{222}),\quad \delta_1=\tfrac34(a_{111}+a_{122}),\quad \delta_2=\tfrac34(a_{112}+a_{222}).
\]
Put $\rho_3:=\sqrt{\alpha^2+\beta^2}$ and $\rho_1:=\sqrt{\delta_1^2+\delta_2^2}$. Expanding,
\begin{align*}
    \tfrac12\rho_3^2-\tfrac1{18}\rho_1^2&=\tfrac1{32}\Bigl[(a_{111}-3a_{122})^2+(3a_{112}-a_{222})^2-(a_{111}+a_{122})^2-(a_{112}+a_{222})^2\Bigr]\\
    &=\tfrac14\bigl(a_{112}^2+a_{122}^2-a_{111}a_{122}-a_{112}a_{222}\bigr),
\end{align*}
so, by \eqref{eq:formula},
\begin{equation}\label{eq:armonicos}
    \sect(\Pi)=\tfrac12\rho_3^2-\tfrac1{18}\rho_1^2 .
\end{equation}
Since $A$ is homogeneous of degree three, $\gamma=\max_\varphi\abs{f(\varphi)}$. Write $h_3(\varphi)=\alpha\cos3\varphi+\beta\sin3\varphi$ and choose $\varphi_1$ with $\delta_1\cos\varphi+\delta_2\sin\varphi=\rho_1\cos(\varphi-\varphi_1)$. Then $f(\varphi_1)=\rho_1+h_3(\varphi_1)$ and $\abs{h_3}\leq\rho_3$, so
\[
    \gamma\geq\rho_1-\rho_3 .
\]
If $\rho_1\geq\rho_3$, then $\gamma^2\geq(\rho_1-\rho_3)^2$ and
\[
    \sect(\Pi)+\tfrac1{16}\gamma^2\ \geq\ \tfrac12\rho_3^2-\tfrac1{18}\rho_1^2+\tfrac1{16}(\rho_1-\rho_3)^2=\tfrac1{144}\bigl(\rho_1-9\rho_3\bigr)^2\ \geq\ 0 .
\]
If $\rho_1<\rho_3$, then $\sect(\Pi)\geq\frac12\rho_3^2-\frac1{18}\rho_3^2>0$ unless $A=0$. In both cases $\sect(\Pi)\geq-\frac1{16}\gamma^2$.

\emph{Equality.} If $A\neq0$, equality forces $\rho_1\geq\rho_3$, $\rho_1=9\rho_3$ and $\gamma=\rho_1-\rho_3$, hence $h_3(\varphi_1)=-\rho_3$. After the rotation $\varphi\mapsto\varphi+\varphi_1$ this means $f(\varphi)=\rho_3\bigl(9\cos\varphi-\cos3\varphi\bigr)=4\rho_3\bigl(3\cos\varphi-\cos^3\varphi\bigr)$, i.e.\ $A(x,x,x)=4\rho_3\bigl(2x_1^3+3x_1x_2^2\bigr)$ in suitable orthonormal coordinates. Conversely, for this form $f'(\varphi)=-12\rho_3\sin^3\varphi$, so $\max\abs f=f(0)=8\rho_3=\rho_1-\rho_3$, and equality holds.

\subsubsection{Sharpness}

Every symmetric trilinear form occurs as $A_\theta$ in some minimal exponential family, with $g_\theta$ Euclidean (Corollary~\ref{cor:realizacion}). So, for $m\geq3$ and for the upper bound, it suffices to exhibit forms.

\emph{Upper bound, $m\geq2$.} For $A_+$ of \S\ref{sec:prueba1}, $A_+(x,x,x)=-x_1^3+3x_1x_2^2$, which on the unit circle of the $(x_1,x_2)$-plane is $-\cos3\varphi$. Since $A_+(x,x,x)$ depends only on $(x_1,x_2)$ and is homogeneous of degree three, its maximum over the unit sphere of $\R^m$ is attained in that plane, so $\gamma=1$, while $\sect(e_1,e_2)=\frac12$.

\emph{Lower bound, $m\geq3$.} Let $A$ have, up to symmetry, the nonzero entries $a_{113}=a_{223}=1$ and $a_{333}=-1$. Then $A(x,x,x)=3(x_1^2+x_2^2)x_3-x_3^3$, which on the unit sphere of $\R^3$ equals $3(1-s^2)s-s^3=-(4s^3-3s)$ with $s=x_3\in[-1,1]$: this is minus the Chebyshev polynomial of degree three, so $\gamma=1$ (also in $\R^m$, $m\geq3$, by the argument above). Here $a_{11}=a_{22}=e_3$ and $a_{12}=0$, so \eqref{eq:formula} gives $\sect(e_1,e_2)=-\frac14=-\frac14\gamma^2$.

\emph{Lower bound, $m=2$.} By Proposition~\ref{prop:gauss}(ii) below, \eqref{eq:cota m2} is an equality at every point of the univariate normal family $\M_1$.

This completes the proof of Theorem~\ref{thm:cota asimetria}. \qed

\subsection{Examples}\label{sec:ejemplos}

The following two invariance properties reduce many computations to a single point.

\begin{lemma}\label{lem:invariancias}
    \begin{enumerate}[(i)]
        \item Let $F$ be an affine bijection of $\Theta$ onto itself, with linear part $L$, such that $\psi\circ F-\psi$ is affine. Then $L:(T_\theta\Theta,g_\theta)\to(T_{F\theta}\Theta,g_{F\theta})$ is an isometry carrying $A_\theta$ to $A_{F\theta}$. In particular $\gamma$, all sectional curvatures, and equality in \eqref{eq:cota general} or \eqref{eq:cota m2}, are the same at $\theta$ and at $F\theta$.
        \item If $\lambda>0$ and $\lambda\psi$ is also the log-partition function of an exponential family on $\Theta$, then the sectional curvatures and $\gamma^2$ of the new family are those of the old one divided by $\lambda$. In particular equality in \eqref{eq:cota general} or \eqref{eq:cota m2} is preserved.
    \end{enumerate}
\end{lemma}

\begin{proof}
    (i) Differentiating $\psi\circ F=\psi+{}$affine twice and three times gives $\nabla^2\psi(F\theta)(LX,LY)=\nabla^2\psi(\theta)(X,Y)$ and $\partial^3\psi(F\theta)(LX,LY,LZ)=\partial^3\psi(\theta)(X,Y,Z)$; since $\gamma$, the sectional curvatures (Lemma~\ref{lem:formula}) and the equality cases are defined in terms of $g_\theta$ and $A_\theta$ only, they are preserved. (ii) $g$ and $A$ are multiplied by $\lambda$, so the components of $A$ in a $g$-orthonormal frame are multiplied by $\lambda\cdot\lambda^{-3/2}=\lambda^{-1/2}$; now use \eqref{eq:formula} and the definition of $\gamma$.
\end{proof}

\subsubsection{Gaussian families}\label{sec:gauss}

The manifold $\M_d$ of nondegenerate Gaussians on $\R^d$ is the exponential family with $T(x)=(x,xx^{\!\top})$ (the second component being viewed in $\Sym(d)$), of dimension $m=\frac{d(d+3)}2$, and its Fisher metric is \eqref{eq:metric} in the coordinates $(\mu,\Sigma)$. Since $g$ and $A_\theta$ can be computed in any parametrisation (\S\ref{sec:exp-setting}), we work in these coordinates. At the standard Gaussian $o=(0,I)$, the score of $(u,H)$ is $\xi=\ip ux+\frac12\bigl(x^{\!\top}Hx-\tr H\bigr)$ with $x\sim\mathcal N(0,I)$, as can be found by differentiating $\log\mathcal N(x;tu,I+tH)=-\tfrac12\log\det\bigl(2\pi(I+tH)\bigr)-\tfrac12(x-tu)^{\!\top}(I+tH)^{-1}(x-tu)$ at $t=0$.

\begin{proposition}\label{prop:gauss}
    \begin{enumerate}[(i)]
        \item $\gamma\equiv2\sqrt2$ on $\M_d$, for every $d\geq1$.
        \item For $d=1$ the sectional curvature is $-\frac12=-\frac1{16}\gamma^2$ at every point, so \eqref{eq:cota m2} is attained at every point of the univariate normal family.
        \item For $d\geq2$ the set of sectional curvatures at every point is $[-1,\frac27]$ (Theorem~\ref{thm:D}), strictly inside the interval $[-2,4]$ given by \eqref{eq:cota general}.
    \end{enumerate}
\end{proposition}

\begin{proof}
    (i) Let $\varphi=\varphi_{A,b}$ be as in \eqref{eq:action}, and write $p_\theta$ for the density of $\theta\in\M_d$. Then $p_{\varphi(\theta)}(Ax+b)\,\abs{\det A}=p_\theta(x)$ for all $\theta$ and $x$; differentiating the logarithm along a curve through $\theta$ with velocity $X$ shows that the score of $d\varphi\,X$ at $\varphi(\theta)$, evaluated at $Ax+b$, equals the score of $X$ at $\theta$, evaluated at $x$. Since $x\sim p_\theta$ implies $Ax+b\sim p_{\varphi(\theta)}$, the third moments of the scores agree, and $d\varphi$ is an isometry (Proposition~\ref{prop:homog}); hence $\gamma(\varphi(\theta))=\gamma(\theta)$. The action being transitive, $\gamma$ is constant and it suffices to compute it at $o$. By the invariance of $\mathcal N(0,I)$ under rotations we may assume $H=\operatorname{diag}(h_1,\dots,h_d)$. Write $\xi=\ell+q$ with $\ell=\ip ux$ and $q=\frac12\sum_ih_i(x_i^2-1)$. Odd moments of $x$ vanish, so $\E[\ell^3]=\E[\ell q^2]=0$. Moreover $\E[\ell^2q]=\frac12\sum_ih_iu_i^2\,\E[x_i^2(x_i^2-1)]=\sum_ih_iu_i^2=u^{\!\top}Hu$, and, since the variables $x_i^2-1$ are independent with mean zero and $\E[(x_i^2-1)^3]=15-9+3-1=8$, $\E[q^3]=\frac18\sum_ih_i^3\cdot8=\tr H^3$. Hence
    \[
        \E[\xi^3]=3u^{\!\top}Hu+\tr H^3 ,\qquad\text{subject to}\qquad \abs u^2+\tfrac12\norm H^2=1 .
    \]
    Let $L:=\max_i\abs{h_i}\leq\norm H=\sqrt{2(1-\abs u^2)}$. Then $\abs{\E[\xi^3]}\leq3L\abs u^2+L\norm H^2=L\bigl(2+\abs u^2\bigr)\leq\sqrt2\,\sqrt{1-s}\,(2+s)$ with $s=\abs u^2\in[0,1]$. The derivative of $s\mapsto\sqrt{1-s}(2+s)$ is $-\frac{3s}{2\sqrt{1-s}}\leq0$, so the maximum is at $s=0$, with value $2\sqrt2$. It is attained for $u=0$ and $H=\sqrt2\,e_1e_1^{\!\top}$, for which $\E[\xi^3]=\tr H^3=2\sqrt2$.

    (ii) $\M_1$ is the hyperbolic plane of curvature $-\frac12$ (\S\ref{subsec:conventions}; \cite{AtkinsonMitchell1981}), and $\frac1{16}\gamma^2=\frac8{16}=\frac12$.

    (iii) For $d\geq2$, $m\geq5$, and \eqref{eq:cota general} gives $[-\frac14\cdot8,\frac12\cdot8]=[-2,4]$.
\end{proof}

By the equality case in \S\ref{sec:prueba2}, (ii) means that at every point of $\M_1$ the cubic form of $A$ is, in suitable orthonormal coordinates, a multiple of $2x_1^3+3x_1x_2^2$. This can also be checked directly: for $(u,h)$ with $u^2+\frac12h^2=1$, (i) gives $\E[\xi^3]=3u^2h+h^3$, which with $h=\sqrt2\,x_1$, $u=x_2$ is $\sqrt2\,(2x_1^3+3x_1x_2^2)$.

\subsubsection{Some classical families}\label{sec:clasicas}

\begin{proposition}[Wishart]\label{prop:wishart}
    Let $d\geq2$ and $n>d-1$, and consider the Wishart family $W_d(n,\Sigma)$, $\Sigma\in\Pos_d$, with $T(X)=X\in\Sym(d)$ and $\ip\Omega X=\tr(\Omega X)$. Then the natural parameter $\Omega=-\frac12\Sigma^{-1}$ ranges over $-\Pos_d$, $\psi(\Omega)=-\frac n2\log\det(-\Omega)+\mathrm{const}$, and at every point
    \[
        \gamma=2\sqrt{2/n},\qquad\text{the set of sectional curvatures is }\bigl[-\tfrac1n,0\bigr],
    \]
    whereas \eqref{eq:cota general} gives $[-\frac2n,\frac4n]$.
\end{proposition}

\begin{proof}
    The expression of $\psi$ and of the natural parameter space is classical \cite[\S3.2]{Muirhead1982}. For $P\in GL(d)$ the linear map $\Omega\mapsto P\Omega P^{\!\top}$ preserves $-\Pos_d$, acts transitively on it, and changes $\psi$ by the constant $-n\log\abs{\det P}$; by Lemma~\ref{lem:invariancias}(i), $\gamma$ is constant and the set of sectional curvatures is the same at every point. Since $D\log\det(-\Omega)[H]=\tr(\Omega^{-1}H)$ and $D(\Omega^{-1})[K]=-\Omega^{-1}K\Omega^{-1}$,
    \[
        g(H,K)=\tfrac n2\tr(\Omega^{-1}H\Omega^{-1}K),\qquad A(H,H,H)=-n\tr\bigl((\Omega^{-1}H)^3\bigr).
    \]
    At $\Omega=-I$: $g(H,H)=\frac n2\tr H^2$ and $A(H,H,H)=n\tr H^3$. If $\lambda_i$ are the eigenvalues of $H$, then $\abs{\tr H^3}\le\max_i\abs{\lambda_i}\sum_i\lambda_i^2\le(\tr H^2)^{3/2}$, with equality for $H$ of rank one, so $\gamma=n(2/n)^{3/2}=2\sqrt{2/n}$. Finally $\Omega\mapsto-\Omega$ is an isometry onto $\Pos_d$ with $n$ times the metric $\frac12\tr(P^{-1}HP^{-1}K)$, and multiplying a metric by $n$ divides its sectional curvatures by $n$. The latter metric is that of the totally geodesic fibre $\{0\}\times\Pos_d$ of $\M_d$ (\S\ref{subsec:conventions} and Remark~\ref{rem:fibres}), so by Theorem~\ref{thm:C}(iii) and Corollary~\ref{cor:general-point} its sectional curvatures at every point lie in $[-1,0]$, the value $-1$ being attained. The value $0$ is attained on the plane spanned by $\sqrt2\,e_1e_1^{\!\top}$ and $\sqrt2\,e_2e_2^{\!\top}$, which commute, and since the Grassmannian of $2$-planes of $\Sym(d)$ is connected, every intermediate value is attained.
\end{proof}

\begin{lemma}\label{lem:asimetria discreta}
    Let $Y$ be a random variable with $\E Y=0$ and $\E Y^2=1$ taking finitely many values, each with probability at least $q\in(0,\frac12]$. Then $\abs{\E Y^3}\le(1-2q)/\sqrt{q(1-q)}$.
\end{lemma}

\begin{proof}
    Let $y$ be a value of $Y$, taken with probability $\pi\ge q$. Since $\pi y=-\E[Y;Y\neq y]$, Cauchy--Schwarz gives $\pi^2y^2\le(1-\pi)\E[Y^2;Y\ne y]=(1-\pi)(1-\pi y^2)$, i.e.\ $y^2\le(1-\pi)/\pi\le(1-q)/q$. So $Y\le M:=\sqrt{(1-q)/q}$, and $\E\bigl[(Y-M)(Y+\frac1M)^2\bigr]\le0$. Expanding and using $\E Y=0$, $\E Y^2=1$, this reads $\E Y^3\le M-\frac1M=(1-2q)/\sqrt{q(1-q)}$. Apply the same to $-Y$.
\end{proof}

\begin{proposition}[Multinomial]\label{prop:multinomial}
    Let $k\geq3$, $N\ge1$, and consider the multinomial family with $N$ trials and $k$ categories, with probabilities $p_1,\dots,p_k$ and $T=(N_1,\dots,N_{k-1})$ the first $k-1$ counts ($m=k-1$). Then, with $q:=\min_ip_i$,
    \[
        \gamma=\frac{1-2q}{\sqrt{N\,q(1-q)}},\qquad \sect\equiv\frac1{4N}.
    \]
    In particular $\sup\gamma=\infty$; $\sect<\frac12\gamma^2$ except when $k=3$ and $p=(\frac13,\frac13,\frac13)$, where equality holds; and the lower bound in \eqref{eq:cota general} is never approached, since $\sect>0$.
\end{proposition}

\begin{proof}
    For $N=1$ (the categorical model), $\{\ip XT+c\}$ is the set of all functions of the outcome, each value of which has probability at least $q$. Lemma~\ref{lem:asimetria discreta} gives $\gamma\le(1-2q)/\sqrt{q(1-q)}$, and the indicator of the least likely category, whose skewness is that of a Bernoulli$(q)$ variable, attains it. In the coordinates $(p_1,\dots,p_{k-1})$ the Fisher metric of the categorical model is $\sum_{a<k}dp_a^2/p_a+\frac1{p_k}\bigl(\sum_{a<k}dp_a\bigr)^2$ (a direct computation, identical to that of the weight block in Proposition~\ref{prop:B intrinseco}), so by Lemma~\ref{lem:esfera} below it is a piece of the sphere of radius $2$ and its sectional curvature is $\frac14$ \cite{AmariNagaoka2000,ay2017information}. For general $N$, $T$ is a sum of $N$ independent copies, so its log-partition function is $N$ times that of $N=1$, and Lemma~\ref{lem:invariancias}(ii) gives the formulas. Finally, $h(q)=(1-2q)^2/(q(1-q))$ is decreasing on $(0,\frac12]$ and $q\le\frac1k$, so $\frac12\gamma^2\ge\frac{(k-2)^2}{2N(k-1)}$, with equality only at the uniform distribution; and $\frac{(k-2)^2}{2(k-1)}\ge\frac14$ with equality only for $k=3$.
\end{proof}

\begin{proposition}[Dirichlet]\label{prop:dirichlet}
    Let $k\ge2$ and consider the Dirichlet family $\mathrm{Dir}(\alpha)$, $\alpha\in(0,\infty)^k$, with $T=(\log x_1,\dots,\log x_k)$, so that $\psi(\alpha)=\sum_i\log\Gamma(\alpha_i)-\log\Gamma(\alpha_0)$, $\alpha_0=\sum_i\alpha_i$ ($k=2$ is the beta family). Then $\sup_\alpha\gamma(\alpha)=\infty$. More precisely, if $\alpha_j=a$ is fixed and $\delta:=\alpha_0-a\to0$, then the skewness of $\log x_j$ is $-\varphi_3(a)\,(-\varphi_2(a))^{-3/2}\,\delta^{-1/2}\,(1+O(\delta))$, where $\varphi_n:=(\log\Gamma)^{(n+1)}$ are the polygamma functions ($\varphi_1$ is the trigamma function).
\end{proposition}

\begin{proof}
    For $X=e_j$, $g(X,X)=\varphi_1(a)-\varphi_1(a+\delta)=-\delta\varphi_2(a)+O(\delta^2)$ and $A(X,X,X)=\varphi_2(a)-\varphi_2(a+\delta)=-\delta\varphi_3(a)+O(\delta^2)$ by Taylor's formula, and $\varphi_2<0<\varphi_3$ on $(0,\infty)$ since $\varphi_n(x)=(-1)^{n+1}n!\sum_{i\ge0}(x+i)^{-n-1}$ \cite[6.4.10]{AbramowitzStegun1964}. Hence the skewness $A(X,X,X)/g(X,X)^{3/2}$ is as stated, and it tends to $-\infty$.
\end{proof}

\begin{proposition}[Beta family on the diagonal]\label{prop:beta}
    For the beta family at $(t,t)$, $\gamma\to2\sqrt2$ and $\sect\to-\frac12$ as $t\to\infty$ (the second limit is due to Qi \cite[Thm.~5.1]{Qi2021}). Thus \eqref{eq:cota m2} is asymptotically attained.
\end{proposition}

\begin{proof}
    With $u=(1,1)$, $w=(1,-1)$, the formulas $g(X,Y)=\sum_i\varphi_1(\alpha_i)X_iY_i-\varphi_1(\alpha_0)(\sum X_i)(\sum Y_i)$ and the analogous one for $A$ with $\varphi_2$ give $g(u,w)=0$ and
    \[
        g(u,u)=2\varphi_1(t)-4\varphi_1(2t),\quad g(w,w)=2\varphi_1(t),\]\[ A(u,u,u)=2\varphi_2(t)-8\varphi_2(2t),\quad A(u,w,w)=2\varphi_2(t),
    \]
    while $A(u,u,w)=A(w,w,w)=0$. By $\varphi_1(x)=\frac1x+\frac1{2x^2}+O(x^{-3})$ and $\varphi_2(x)=-\frac1{x^2}-\frac1{x^3}+O(x^{-4})$ \cite[6.4.12--13]{AbramowitzStegun1964}, $g(u,u)=\frac1{2t^2}+O(t^{-3})$, $g(w,w)=\frac2t+O(t^{-2})$, $A(u,u,u)=-\frac1{t^3}+O(t^{-4})$ and $A(u,w,w)=-\frac2{t^2}+O(t^{-3})$. In the orthonormal basis $u/\abs u_g$, $w/\abs w_g$ the components of $A$ therefore converge to $a_{111}=-2\sqrt2$, $a_{122}=-\sqrt2$, $a_{112}=a_{222}=0$, i.e.\ to $-\sqrt2\,(2x_1^3+3x_1x_2^2)$. Since $\gamma$ and $\sect$ are continuous functions of these components, they converge to the values $2\sqrt2$ and $-\frac12$ of Lemma~\ref{lem:igualdad punto}.
\end{proof}

\begin{remark}\label{rem:beta}
    The sectional curvature of the beta family is negative \cite{LeBrigantPuechmorel2019,LeBrigantPrestonPuechmorel2021}, and Le Brigant and Puechmorel conjectured that it is bounded below by $-\frac12$ \cite[Prop.~5]{LeBrigantPuechmorel2019}; see also \cite[Thm.~6]{LeBrigantPrestonPuechmorel2021}. On the diagonal this was proved by Qi \cite[Thm.~5.1]{Qi2021}, who showed $-\frac12<\sect(t,t)<0$ and $\sect(t,t)\to-\frac12$ as $t\to\infty$; the latter limit is the second statement of Proposition~\ref{prop:beta}, which we have included because its proof explains the value $-\frac12$: the cubic form converges to the extremal form of the equality case of \eqref{eq:cota m2}. (Monotonicity of $t\mapsto\sect(t,t)$ is proved in the preprint \cite{Qi2026}.) Theorem~\ref{thm:cota asimetria} gives $\sect\ge-\frac1{16}\gamma^2$ pointwise, which is at least $-\frac12$ wherever $\gamma\le2\sqrt2$; since $\gamma$ is unbounded (Proposition~\ref{prop:dirichlet}), this does not settle the conjecture.
\end{remark}

\section{Exponential families: extremal families, Ricci and scalar curvature}\label{sec:exp2}

This section complements Theorem~\ref{thm:cota asimetria} in two directions. In \S\ref{sec:igualdad} we study the two-parameter families in which \eqref{eq:cota m2} is an equality at every point: they have constant curvature, and besides the univariate normal family there are at least two others, not related to it by affine reparametrisations. In \S\ref{sec:exp-ricci} we give a sharp lower bound for the scalar curvature in terms of $\gamma$ and $m$, an upper bound that is sharp exactly for $m\in\{2,5,8,14,26\}$, a sharp upper bound for the Ricci curvature, and a conjectural sharp lower bound for it, proved in part. We keep the notation of Section~\ref{sec:exp}.

\subsection{\texorpdfstring{Two-parameter families attaining \eqref{eq:cota m2} at every point}{Two-parameter families attaining the lower bound at every point}}\label{sec:igualdad}

In this section $m=2$. For a symmetric trilinear form $A$ on a Euclidean space with orthonormal basis $E_1,\dots,E_m$ we write $p(x)=A(x,x,x)$ and
\[
    \tau(z):=\sum_{i=1}^mA(E_i,E_i,z)
\]
for its trace, a linear form which does not depend on the basis. For $A=A_\theta$ and $g=g_\theta$, Jacobi's formula $\partial_Z\log\det G=\tr(G^{-1}\partial_ZG)$ applied to $G=\nabla^2\psi$ gives
\begin{equation}\label{eq:tau}
    \tau_\theta=d\log\det\nabla^2\psi\,(\theta).
\end{equation}

\subsubsection{The equality case at a point}

\begin{lemma}\label{lem:igualdad punto}
    Let $A\neq0$ be a symmetric trilinear form on a Euclidean plane. Equality holds in $\sect\geq-\frac1{16}\gamma^2$ for $A$ if and only if $\tau\neq0$ and
    \begin{equation}\label{eq:forma igualdad}
        p(x)=\tau(x)\,\abs x^2-\frac{\tau(x)^3}{3\abs\tau^2}\qquad(x\in\R^2).
    \end{equation}
    In that case, with $c:=\abs\tau/3$, we have $\gamma=2c$ and $\sect=-\frac14c^2$.
\end{lemma}

\begin{proof}
    By the equality case in \S\ref{sec:prueba2}, equality holds if and only if $p=c\,(2x_1^3+3x_1x_2^2)$ for some $c>0$ in some orthonormal coordinates. For this form $a_{111}=2c$, $a_{122}=c$, $a_{112}=a_{222}=0$, so $\tau=(3c,0)$, and the right-hand side of \eqref{eq:forma igualdad} is $3cx_1\abs x^2-cx_1^3=p(x)$. Conversely, if \eqref{eq:forma igualdad} holds, choose $E_1=\tau^\sharp/\abs\tau$; then $\tau(x)=\abs\tau x_1$ and \eqref{eq:forma igualdad} reads $p=\frac{\abs\tau}3(2x_1^3+3x_1x_2^2)$. Finally, on the unit circle $p=c\cos\varphi\,(3-\cos^2\varphi)$, whose maximum modulus is $2c$, and \eqref{eq:formula} gives $\sect=\frac14(c^2-2c\cdot c)=-\frac14c^2$.
\end{proof}

\subsubsection{A structure theorem}

\begin{lemma}[Codazzi equation]\label{lem:codazzi}
    For every exponential family, the covariant derivative $\nabla A$ of the cubic form $A=\partial^3\psi$ with respect to the Levi-Civita connection of $g$ is a totally symmetric $4$-tensor.
\end{lemma}

\begin{proof}
    Let $W,X,Y,Z$ be constant vector fields and let $K(X,Y)$ be defined by $g(K(X,Y),Z)=A(X,Y,Z)$. By the proof of Lemma~\ref{lem:formula}, $\nabla_XY=\frac12K(X,Y)$. Hence
    \begin{multline*}
        (\nabla_WA)(X,Y,Z)=\partial^4\psi(W,X,Y,Z)\\
        -\tfrac12\Bigl[g\bigl(K(W,X),K(Y,Z)\bigr)+g\bigl(K(W,Y),K(X,Z)\bigr)+g\bigl(K(W,Z),K(X,Y)\bigr)\Bigr],
    \end{multline*}
    since $A(K(W,X),Y,Z)=g(K(W,X),K(Y,Z))$ and similarly for the other two terms. The bracket is the sum over the three ways of splitting $\{W,X,Y,Z\}$ into two pairs, so it is symmetric in all four arguments, and so is $\partial^4\psi$.
\end{proof}

\begin{theorem}\label{thm:estructura}
    Let $(\Theta,\psi)$ be a minimal exponential family of dimension $2$ in which equality holds in \eqref{eq:cota m2} at every point. Then one of the following holds.
    \begin{enumerate}[(a)]
        \item $A\equiv0$. Then $T\sim\mathcal N(b+S\theta,S)$ under $p_\theta$, for some $b\in\R^2$ and some positive definite $S$, and $\Theta=\R^2$; the Fisher metric is flat.
        \item There is $c>0$ such that $\gamma\equiv2c$ on $\Theta$, the Fisher metric has constant curvature $-\frac14c^2$, and the function $f:=\frac1{3c}\log\det\nabla^2\psi$ satisfies $\abs{\nabla f}_g\equiv1$.
    \end{enumerate}
\end{theorem}

\begin{proof}
    By Lemma~\ref{lem:igualdad punto}, at each point either $A_\theta=0$ or $A_\theta$ has the form \eqref{eq:forma igualdad}; in both cases $\gamma=2c$ with $c:=\abs{\tau}_g/3$, a continuous function on $\Theta$, and $A_\theta=0$ if and only if $c(\theta)=0$.

    \emph{Step 1: $c$ is locally constant on $U:=\{c>0\}$.} On the open set $U$ the vector field $e_1:=\tau^\sharp/\abs\tau$ is smooth; let $e_2$ be $e_1$ rotated by $\frac\pi2$, and let $\omega$ be the connection form, $\nabla_Ve_1=\omega(V)e_2$, $\nabla_Ve_2=-\omega(V)e_1$. By Lemma~\ref{lem:igualdad punto}, in this frame $A_{111}=2c$, $A_{122}=c$ and $A_{112}=A_{222}=0$. Writing $\omega_k=\omega(e_k)$ and $(\nabla_kA)_{ijl}=(\nabla_{e_k}A)(e_i,e_j,e_l)$,
    \begin{align*}
        (\nabla_kA)_{111}&=e_k(2c)-3A(\omega_ke_2,e_1,e_1)=2\,e_kc,\\
        (\nabla_kA)_{112}&=-2A(\omega_ke_2,e_1,e_2)+A(e_1,e_1,\omega_ke_1)=-2c\,\omega_k+2c\,\omega_k=0,\\
        (\nabla_kA)_{122}&=e_kc+2\,\omega_kA(e_1,e_1,e_2)-\omega_kA(e_2,e_2,e_2)=e_kc .
    \end{align*}
    By Lemma~\ref{lem:codazzi}, $(\nabla_2A)_{111}=(\nabla_1A)_{211}$ and $(\nabla_2A)_{112}=(\nabla_1A)_{212}$, that is, $2e_2c=0$ and $0=e_1c$. So $dc=0$ on $U$.

    \emph{Step 2: $U=\emptyset$ or $U=\Theta$.} Let $V$ be a connected component of $U$ and $c_0>0$ the value of $c$ on $V$. If $\theta$ lies in the closure of $V$ in $\Theta$, then $c(\theta)=c_0>0$ by continuity, so $\theta\in U$, and a small disc around $\theta$ contained in $U$ meets $V$, hence is contained in $V$. Thus $V$ is open and closed in the convex set $\Theta$, and $V=\Theta$.

    \emph{Case $U=\emptyset$.} Then $\partial^3\psi\equiv0$ on the convex set $\Theta$, so $\psi(\theta)=a+\ip b\theta+\frac12\theta^{\!\top}S\theta$ with $S=\nabla^2\psi$ positive definite. The Laplace transform of the image measure $\nu\circ T^{-1}$ thus equals that of $e^{a}\mathcal N(b,S)$ on the open set $\Theta$, and the two measures coincide by the uniqueness of Laplace transforms \cite[Ch.~2]{Brown1986}. Hence $\Theta=\R^2$ and $p_\theta\,\nu\circ T^{-1}=\mathcal N(b+S\theta,S)$.

    \emph{Case $U=\Theta$.} Then $c$ is constant, the curvature is $-\frac14c^2$ by Lemma~\ref{lem:igualdad punto}, and by \eqref{eq:tau} $df=\tau/(3c)$, whose $g$-norm is $1$.
\end{proof}

\begin{remark}
    In case (b), $\nabla f$ is a unit gradient field, so its integral curves are geodesics ($\nabla_{\nabla f}\nabla f=\frac12\nabla\abs{\nabla f}^2=0$). Thus a family attaining \eqref{eq:cota m2} everywhere is, as a Hessian manifold, a piece of the hyperbolic plane of curvature $-\frac14c^2$ together with a distance function $f$, and the cubic form is determined by $c$ and $df$ through \eqref{eq:forma igualdad} and \eqref{eq:tau}. One can check that, conversely, every such pair defines locally a Hessian structure attaining \eqref{eq:cota m2}; so locally there are infinitely many, and the question is which of them come from exponential families. We do not use this remark.
\end{remark}

\subsubsection{Examples}

We use the invariance properties of Lemma~\ref{lem:invariancias}.

\begin{example}[Samples]
    If $x_1,\dots,x_n$ are independent $\mathcal N(\mu,\sigma^2)$, the statistic $T=(\sum_ix_i,\sum_ix_i^2)$ generates an exponential family with log-partition function $n\psi_{\mathcal N}$, where $\psi_{\mathcal N}$ is that of the univariate normal family. By Lemma~\ref{lem:invariancias}(ii) it attains \eqref{eq:cota m2} at every point, with $\gamma\equiv2\sqrt{2/n}$ and $\sect\equiv-\frac1{2n}$.
\end{example}

The next two families are not obtained from the normal family in this way.

\begin{proposition}[The dual normal family]\label{prop:dual}
    Let $\nu(dy,du)=(2\pi)^{-1/2}u^{-1}e^{-y^2/(2u)}\,dy\,du$ on $\R\times(0,\infty)$ and $T(y,u)=(y,u)$. Then
    \[
        \Theta=\bigl\{\theta:\ D(\theta)>0\bigr\},\qquad D(\theta):=-\theta_2-\tfrac12\theta_1^2,\qquad \psi(\theta)=\tfrac12\log\pi-\tfrac12\log D(\theta).
    \]
    Under $p_\theta$, $U$ has the Gamma distribution with shape $\frac12$ and rate $D(\theta)$, and $Y$ given $U$ is $\mathcal N(\theta_1U,U)$. The family is minimal, and equality holds in \eqref{eq:cota m2} at every point, with $\gamma\equiv2\sqrt2$ and $\sect\equiv-\frac12$.
\end{proposition}

\begin{proof}
    For $u>0$, $\int_\R e^{\theta_1y}(2\pi u)^{-1/2}e^{-y^2/(2u)}\,dy=e^{\theta_1^2u/2}$. By Tonelli,
    \[
        \int e^{\theta_1y+\theta_2u}\,d\nu=\int_0^\infty u^{-1/2}e^{-D(\theta)u}\,du,
    \]
    which equals $\sqrt\pi\,D(\theta)^{-1/2}$ if $D(\theta)>0$ and $+\infty$ otherwise. This gives $\Theta$, $\psi$ and the stated conditional structure. Since $\nu$ has a positive density on an open set, $\Cov_\theta(T)$ is nonsingular.

    For $\alpha\neq0$ and $\beta\in\R$, the affine map $F(\theta)=(\alpha\theta_1+\beta,\ \alpha^2\theta_2-\alpha\beta\theta_1-\frac12\beta^2)$ satisfies $D\circ F=\alpha^2D$, so it maps $\Theta$ onto $\Theta$ and $\psi\circ F=\psi-\log\abs\alpha$. It maps $(0,-1)$ to $(\beta,-\alpha^2-\frac12\beta^2)$, so these maps act transitively on $\Theta$, and by Lemma~\ref{lem:invariancias}(i) it suffices to work at $\theta_0=(0,-1)$, where $D=1$, $\partial D=(0,-1)$, $\partial^2D=\operatorname{diag}(-1,0)$ and $\partial^3D=0$. From
    \[
        \psi_{ij}=-\frac{D_{ij}}{2D}+\frac{D_iD_j}{2D^2},\qquad \psi_{ijk}=\frac{D_{ij}D_k+D_{ik}D_j+D_{jk}D_i}{2D^2}-\frac{D_iD_jD_k}{D^3}
    \]
    (valid since $\partial^3D=0$) we get $\nabla^2\psi(\theta_0)=\frac12I$ and $\psi_{111}=\psi_{122}=0$, $\psi_{112}=\frac12$, $\psi_{222}=1$. In the orthonormal basis $\sqrt2e_1,\sqrt2e_2$ the components of $A$ are $2\sqrt2\,\psi_{ijk}$, so $p(x)=\sqrt2\,(2x_2^3+3x_2x_1^2)$. This is the extremal form of \S\ref{sec:prueba2} with the coordinates interchanged and $c=\sqrt2$; Lemma~\ref{lem:igualdad punto} gives $\gamma=2\sqrt2$ and $\sect=-\frac12$.
\end{proof}

\begin{remark}
    $\psi$ is, up to an affine change of variables, the Legendre transform of the log-partition function of the univariate normal family: in the mean parameters $\zeta=(\E x,\E x^2)$ of $\mathcal N(\mu,\sigma^2)$ the negative entropy is $-\frac12\log(\zeta_2-\zeta_1^2)$ up to a constant, and $D(\sqrt2\zeta_1,-\zeta_2)=\zeta_2-\zeta_1^2$. Legendre duality is an isometry of the Fisher metrics that changes the sign of the cubic form, which explains the values of $\gamma$ and $\sect$. For every $\lambda>0$ the measure $\nu_\lambda(dy,du)=\Gamma(\lambda/2)^{-1}(2\pi u)^{-1/2}u^{\lambda/2-1}e^{-y^2/(2u)}\,dy\,du$ has Laplace transform $D^{-\lambda/2}$ on $\Theta$, so by Lemma~\ref{lem:invariancias}(ii) we obtain a one-parameter family of examples with $\gamma\equiv2\sqrt{2/\lambda}$.
\end{remark}

\begin{lemma}\label{lem:integral}
    For $a,b>0$ and $\beta\geq0$,
    \[
        \iint_{\{x,y>0,\ xy>\beta\}}e^{-ax-by}\,(xy-\beta)^{-1/2}\,dx\,dy=\frac{\pi}{\sqrt{ab}}\,e^{-2\sqrt{\beta ab}} .
    \]
\end{lemma}

\begin{proof}
    For fixed $x>0$ substitute $y=(\beta+s)/x$: the inner integral is $\int_0^\infty e^{-b(\beta+s)/x}s^{-1/2}\,ds/x=\sqrt{\pi/b}\;x^{-1/2}e^{-b\beta/x}$. It remains to show that $I:=\int_0^\infty x^{-1/2}e^{-ax-B/x}\,dx=\sqrt{\pi/a}\,e^{-2\sqrt{aB}}$ for $B=b\beta\geq0$. For $B=0$ this is the Gamma integral. For $B>0$, write $ax+B/x=(\sqrt{ax}-\sqrt{B/x})^2+2\sqrt{aB}$ and put $x=t^2$, so that $I=2e^{-2\sqrt{aB}}J$ with $J=\int_0^\infty e^{-(\alpha t-\beta'/t)^2}dt$, $\alpha=\sqrt a$, $\beta'=\sqrt B$. The substitution $t\mapsto\beta'/(\alpha t)$ shows $J=\int_0^\infty e^{-(\alpha t-\beta'/t)^2}\frac{\beta'}{\alpha t^2}\,dt$, so $2J=\frac1\alpha\int_0^\infty e^{-(\alpha t-\beta'/t)^2}(\alpha+\beta'/t^2)\,dt=\frac1\alpha\int_{-\infty}^\infty e^{-w^2}dw=\frac{\sqrt\pi}\alpha$ (Cauchy--Schlömilch).
\end{proof}

\begin{proposition}[The equidistant family]\label{prop:equidistante}
    For $z>0$ let
    \[
        F(z):=\frac1\pi\Bigl[(z-\tfrac14)_+^{-1/2}+\int_1^\infty e^{s-1}\bigl(z-\tfrac{s^2}4\bigr)_+^{-1/2}\,ds\Bigr],
    \]
    where $t_+^{-1/2}:=0$ for $t\le0$, let $\nu(dx,dy)=F(xy)\,dx\,dy$ on $(0,\infty)^2$ and $T(x,y)=(x,y)$. Then
    \[
        \Theta=\{\theta_1<0,\ \theta_2<0,\ \theta_1\theta_2>1\},\qquad \psi(\theta)=-v-\log(v-1),\quad v:=\sqrt{\theta_1\theta_2}.
    \]
    The family is minimal, and equality holds in \eqref{eq:cota m2} at every point, with $\gamma\equiv2$ and $\sect\equiv-\frac14$.
\end{proposition}

\begin{proof}
    $F$ is finite, nonnegative and measurable, and positive on $(\frac14,\infty)$. Let $a,b>0$ and $v=\sqrt{ab}$. By Tonelli and Lemma~\ref{lem:integral} with $\beta=\frac14$ and $\beta=\frac{s^2}4$ (so that $2\sqrt{\beta ab}=sv$),
    \[
        \iint e^{-ax-by}F(xy)\,dx\,dy=\frac1v\Bigl[e^{-v}+\int_1^\infty e^{s-1-sv}\,ds\Bigr]=\frac{e^{-v}}v\Bigl[1+\int_0^\infty e^{r(1-v)}dr\Bigr],
    \]
    which equals $e^{-v}/(v-1)$ if $v>1$ and $+\infty$ if $v\le1$. If $a\le0<b$, then $e^{-ax}\ge e^{-a'x}$ for every $a'>0$, and choosing $a'b\le1$ shows that the integral is infinite; similarly if $b\le0$. With $\theta=(-a,-b)$ this gives $\Theta$ and $\psi$; $\Theta$ is convex because $\log(-\theta_1)+\log(-\theta_2)$ is concave. Minimality follows as in Proposition~\ref{prop:dual}.

    The linear maps $(\theta_1,\theta_2)\mapsto(t\theta_1,\theta_2/t)$, $t>0$, preserve $\psi$, and every orbit meets the diagonal, so by Lemma~\ref{lem:invariancias}(i) it suffices to work at $\theta=(-v,-v)$, $v>1$. A direct computation gives there
    \[
        \nabla^2\psi=\frac1{4(v-1)^2}\begin{pmatrix}v&2-v\\2-v&v\end{pmatrix},\qquad \psi_{111}=\psi_{222}=\frac{3v-1}{8(v-1)^3},\qquad \psi_{112}=\psi_{122}=\frac{3-v}{8(v-1)^3}.
    \]
    With $u=(1,1)$ and $w=(1,-1)$ this yields $g(u,u)=(v-1)^{-2}$, $g(w,w)=(v-1)^{-1}$, $g(u,w)=0$, $A(u,u,u)=2(v-1)^{-3}$, $A(u,w,w)=(v-1)^{-2}$ and $A(u,u,w)=A(w,w,w)=0$. In the orthonormal basis $E_1=(v-1)u$, $E_2=(v-1)^{1/2}w$ we get $a_{111}=2$, $a_{122}=1$, $a_{112}=a_{222}=0$, that is, $p=2x_1^3+3x_1x_2^2$, and Lemma~\ref{lem:igualdad punto} applies with $c=1$.
\end{proof}

\begin{proposition}\label{prop:distintas}
    The univariate normal family, the families of samples of size $n\geq2$, the dual normal family and the equidistant family are pairwise not related by affine reparametrisations of $T$.
\end{proposition}

\begin{proof}
    An affine reparametrisation $T'=MT+c$, $M$ invertible, maps the measure $\nu\circ T^{-1}$ to its image under an affine bijection of $\R^2$, and replacing $\nu$ by $e^{\ip{\theta_0}T}\nu$ with $\theta_0\in\Theta$ does not change the family; so the support of $\nu\circ T^{-1}$, up to affine bijections, is an invariant. These supports are, respectively: a parabola, which has empty interior; the closed convex region $\{s_2\geq s_1^2/n\}$; a closed half-plane; and the closed convex region $\{x,y\ge0,\ xy\geq\frac14\}$ (recall that $F$ vanishes on $(0,\frac14]$). The last three have nonempty interior, and their recession cones (also affine invariants, up to linear bijections) are a ray, a half-plane and a quadrant, respectively; so no two of the four families are related. Finally, the function $\gamma$ is invariant under affine reparametrisations, since these do not change the set of linear combinations of $T$ up to constants, and for samples of size $n$ the statistic $T$ is a sum of $n$ independent copies, which divides every skewness by $\sqrt n$, so that $\gamma\equiv2\sqrt{2/n}$; hence families of samples of different sizes are not related either.
\end{proof}

\begin{remark}
    One can check that the level curves of the function $f$ of Theorem~\ref{thm:estructura} are horocycles for the normal and dual normal families, and curves at constant distance from a geodesic for the equidistant family; this explains the name. We do not use this. Which distance functions on the hyperbolic plane come from exponential families remains open.
\end{remark}

\subsection{Ricci and scalar curvature}\label{sec:exp-ricci}

Fix $\theta$ and a $g$-orthonormal basis, so that $A$ is a symmetric trilinear form on Euclidean $\R^m$, $m\ge2$, $\gamma=\max_{\abs x=1}\abs{p(x)}$, $\norm A^2=\sum_{ijk}A_{ijk}^2$, and $\tau$ is as in \S\ref{sec:igualdad}.

\begin{lemma}\label{lem:ricci formula}
    For unit $X$,
    \[
        \Ric(X,X)=\tfrac14\Bigl(\norm{A(X,\cdot,\cdot)}^2-A(X,X,\tau^\sharp)\Bigr),\qquad \scal=\tfrac14\bigl(\norm A^2-\abs\tau^2\bigr)=\tfrac14\norm{A_0}^2-\tfrac{m-1}{4(m+2)}\abs\tau^2,
    \]
    where $A=A_0+B$, $B(x,y,z)=\frac1{m+2}\bigl(\ip xy\tau(z)+\ip yz\tau(x)+\ip xz\tau(y)\bigr)$, and $A_0$ is trace-free.
\end{lemma}

\begin{proof}
    The proof of Lemma~\ref{lem:formula} gives $g(R(X,Y)Y,X)=\frac14\bigl(\abs{A(X,Y,\cdot)}^2-\ip{A(X,X,\cdot)}{A(Y,Y,\cdot)}\bigr)$ for all $X,Y$; summing over $Y=E_j$ gives $\Ric$, and summing $\Ric(E_i,E_i)$ gives $\scal$. One checks that $B$ has trace $\tau$, that $\ip{A_0}B=\frac3{m+2}\sum_k\tau_k\sum_i(A_0)_{iik}=0$, and that $\norm B^2=\frac{3\abs\tau^2}{m+2}$; hence $\norm A^2=\norm{A_0}^2+\frac{3}{m+2}\abs\tau^2$.
\end{proof}

We write $\mathbb S:=\{x\in\R^m:\abs x=1\}$ and $\E_x$ for the average over $x\in\mathbb S$ with respect to the rotation-invariant probability measure. Then
\begin{equation}\label{eq:momentos}
    \E_x[x_ix_j]=\frac{\delta_{ij}}m,\qquad \E_x[x_ix_jx_kx_l]=\frac{\delta_{ij}\delta_{kl}+\delta_{ik}\delta_{jl}+\delta_{il}\delta_{jk}}{m(m+2)}
\end{equation}
\cite{Folland2001}. (Write a standard Gaussian vector as $\abs G\cdot G/\abs G$ with independent factors and use $\E G_iG_jG_kG_l=\delta_{ij}\delta_{kl}+\delta_{ik}\delta_{jl}+\delta_{il}\delta_{jk}$, $\E\abs G^4=m(m+2)$.)

\subsubsection{Scalar curvature}

\begin{theorem}\label{thm:scal sup}
    $\scal\le\frac{m(m+2)}8\gamma^2$. Equality holds with $A\neq0$ if and only if $\Delta p=0$ and $\abs{\nabla p(x)}=3\gamma\abs x^2$ for all $x$. Such forms exist for $m\in\{2,5,8,14,26\}$, and, by Cartan's classification, for no other $m$.
\end{theorem}

\begin{proof}
    By Lemma~\ref{lem:banach}, $\abs{A(x,x,\cdot)}\le\gamma$ for unit $x$. Averaging over $\mathbb{S}$ with \eqref{eq:momentos},
    \[
        \frac{\abs\tau^2+2\norm A^2}{m(m+2)}=\E_x\bigl[\abs{A(x,x,\cdot)}^2\bigr]\le\gamma^2 ,
    \]
    so $\scal=\frac14(\norm A^2-\abs\tau^2)\le\frac{m(m+2)}8\gamma^2-\frac38\abs\tau^2$. Equality forces $\tau=0$ and $\abs{A(x,x,\cdot)}=\gamma$ on $\mathbb S$ (a continuous function equal to its maximum on average); since $\nabla p(x)=3A(x,x,\cdot)$ and $\Delta p(x)=6\tau(x)$, this is the stated condition. Conversely the condition gives equality.

    For $m=2$, $p=\gamma\operatorname{Re}(x_1+ix_2)^3$. For $m=5$, identify $\R^5$ with the trace-free symmetric $3\times3$ matrices with the Frobenius inner product and let $p(H)=3\sqrt6\,\gamma\det H$. The gradient of $\det$ on this space is the trace-free part of $\operatorname{adj}H=H^2-\frac12\abs H^2I$, namely $H^2-\frac13\abs H^2I$, whose squared norm is $\tr H^4-\frac13\abs H^4=\frac16\abs H^4$, because $H^3=\frac12\abs H^2H+(\det H)I$ by Cayley--Hamilton. If $\{F_a\}$ is an orthonormal basis, then $\sum_aF_a^2=\frac53I$, so $\sum_a\operatorname{adj}F_a=-\frac56I$ and $\Delta\det(H)=2\tr\bigl(H\sum_a\operatorname{adj}F_a\bigr)=0$. Analogous cubic forms (determinants of trace-free Hermitian $3\times3$ matrices over $\mathbb C$, $\mathbb H$, $\mathbb O$) exist for $m=8,14,26$ \cite{Cartan1939}. Conversely, a cubic form with $\Delta p=0$ and $\abs{\nabla p}^2=9\abs x^4$ is a Cartan--Münzner polynomial of degree $3$, whose level sets in $\mathbb S$ are isoparametric hypersurfaces with three principal curvatures \cite{Cartan1938,Munzner1980}, and Cartan showed that these exist only for $m=3n+2$ with $n\in\{1,2,4,8\}$ \cite{Cartan1939} (Cartan's classification concerns $m\ge3$; for $m=2$ every harmonic cubic form is $\operatorname{Re}\bigl(c(x_1+ix_2)^3\bigr)$, which gives the example above); see also \cite[Ch.~3]{CecilRyan2015}.
\end{proof}

\begin{remark}
    If $\Delta p=0$ and $\abs{\nabla p}=3\abs x^2$, then $\gamma=1$ automatically: by Euler's formula $3p(x)=\ip x{\nabla p(x)}$, so $\abs p\le1$ on $\mathbb S$, with equality at a maximum point of $p|_{\mathbb S}$, where $\nabla p$ is parallel to $x$. By Corollary~\ref{cor:realizacion}, equality in Theorem~\ref{thm:scal sup} is attained by exponential families exactly in dimensions $2,5,8,14,26$. For the other $m$ the sharp constant is strictly smaller than $\frac{m(m+2)}8$ and is not known.
\end{remark}

\begin{lemma}\label{lem:K}
    Let $\mathcal K=\{(w,u)\in\R^2:\ \abs{ws^3+us}\le1\text{ for }s\in[-1,1]\}$. For $u>0$, $(w,u)\in\mathcal K$ for some $w$ if and only if $u\le3$, and then
    \[
        \max\{w:(w,u)\in\mathcal K\}=W(u):=\begin{cases}1-u,&0<u\le\frac32,\\ -\frac4{27}u^3,&\frac32\le u\le3.\end{cases}
    \]
\end{lemma}

\begin{proof}
    Let $q(s)=us+ws^3$; by oddness it suffices to consider $s\in[0,1]$. \emph{Necessity.} $q(1)\le1$ gives $w\le1-u$. If $u\ge\frac32$, then $s_1=\frac3{2u}\in(0,1]$ and $q(s_1)=\frac32+\frac{27w}{8u^3}\le1$ gives $w\le-\frac4{27}u^3$. Also $q(1)\ge-1$ gives $w\ge-1-u$, which is compatible with $w\le-\frac4{27}u^3$ only if $4u^3-27u-27=(u-3)(2u+3)^2\le0$, i.e.\ $u\le3$. \emph{Sufficiency.} If $u\le\frac32$ and $w=1-u$, then $q'(s)=u+3(1-u)s^2\geq\min(u,3-2u)\geq0$ on $[0,1]$, so $0\le q\le q(1)=1$. If $\frac32\le u\le3$ and $w=-\frac4{27}u^3$, put $t=\frac23us\in[0,2]$; then $q=\frac12(3t-t^3)\in[-1,1]$.
\end{proof}

\begin{theorem}\label{thm:scal inf}
    $\scal\ge-c_m\gamma^2$, with
    \[
        c_m=\frac{(m-1)(m+2)^2}{128}\quad(2\le m\le14),\qquad c_m=\frac{(m-1)(m-6)}4\quad(m\ge14),
    \]
    and the constant is sharp for every $m$. For $m=2$ this is \eqref{eq:cota m2}. Equality holds for $p(x)=(u+w)x_m^3+u\abs{x'}^2x_m$, $x=(x',x_m)$, with $u=\frac34\sqrt{m+2}$, $w=-\frac4{27}u^3$ if $m\le14$, and for $p=3\abs{x'}^2x_m-x_m^3$ if $m\ge14$.
\end{theorem}

\begin{proof}
    \emph{Symmetrisation.} Let $A$ satisfy $\scal(A)<0$ (such $A$ exist, e.g.\ the extremal ones below). By Lemma~\ref{lem:ricci formula}, $\tau\ne0$; let $e=\tau^\sharp/\abs\tau$, let $G\subset O(m)$ be the stabiliser of $e$ with its Haar probability measure, and let $\bar A=\int_Gh\cdot A\,dh$, where $(h\cdot A)(x,y,z)=A(h^{-1}x,h^{-1}y,h^{-1}z)$. Since $\gamma$ is an $O(m)$-invariant norm, $\gamma(\bar A)\le\gamma(A)$. The maps $A\mapsto\tau$ and $A\mapsto A_0$ are linear and $O(m)$-equivariant, so $\tau(\bar A)=\int_Gh\tau\,dh=\tau$ and $\norm{\bar A_0}\le\norm{A_0}$. By Lemma~\ref{lem:ricci formula}, $\scal(\bar A)\le\scal(A)<0$, and therefore $\scal(\bar A)/\gamma(\bar A)^2\le\scal(A)/\gamma(A)^2$.

    \emph{Zonal forms.} Take $e=e_m$. A $G$-invariant cubic form is $p=\sum_jx_m^{3-j}h_j(x')$ with $h_j$ homogeneous of degree $j$ and $O(m-1)$-invariant; then $h_j$ is constant on spheres, so $h_j=c_j\abs{x'}^j$, and $c_j=0$ for odd $j$ because $-I\in O(m-1)$. Hence $p=ax_m^3+b\abs{x'}^2x_m$, i.e.\ $A_{mmm}=a$, $A_{iim}=\frac b3$ ($i<m$), all other components $0$. Then $\norm A^2=a^2+\frac{m-1}3b^2$ and $\tau=(a+\frac{m-1}3b)e_m$, so, with $u=b$ and $w=a-b$,
    \[
        \scal=-\frac{m-1}{36}\,u\bigl((m+2)u+6w\bigr),\qquad \gamma=\max_{s\in[-1,1]}\abs{ws^3+us},
    \]
    the latter because $p=(a-b)s^3+bs$ on $\mathbb S$, with $s=x_m$.

    \emph{The one-dimensional problem.} We must compute $Z:=\max\{u((m+2)u+6w):(w,u)\in\mathcal K\}$. The function is even under $(w,u)\mapsto(-w,-u)$ and vanishes for $u=0$, so we may take $u>0$, and it is increasing in $w$. By Lemma~\ref{lem:K}, $Z=\max_{0<u\le3}\phi(u)$ with $\phi(u)=u((m-4)u+6)$ on $(0,\frac32]$ and $\phi(u)=(m+2)u^2-\frac89u^4$ on $[\frac32,3]$. On $(0,\frac32]$, $\phi'(u)=2(m-4)u+6\ge\min(6,3m-6)\geq0$, so the maximum there is $\phi(\frac32)$. On $[\frac32,3]$, $\phi'(u)=2u\bigl((m+2)-\frac{16}9u^2\bigr)$ vanishes only at $u_0=\frac34\sqrt{m+2}$. If $m\le14$, $u_0\in[\frac32,3]$ and $Z=\phi(u_0)=\frac9{32}(m+2)^2$. If $m\ge14$, $\phi$ is increasing on $[\frac32,3]$ and $Z=\phi(3)=9(m-6)$. By homogeneity, every zonal form satisfies $\scal\ge-\frac{m-1}{36}Z\,\gamma^2$, with equality at the maximiser; by the symmetrisation step the same inequality holds for every $A$, so $c_m=\frac{m-1}{36}Z$. The maximisers are the forms in the statement.
\end{proof}

\subsubsection{Ricci curvature}

\begin{proposition}\label{prop:ric sup}
    $-\frac{m-1}4\gamma^2<\Ric(X,X)\le\frac{m-1}2\gamma^2$ for unit $X$ and $A\ne0$. The upper bound is attained for $p=3\abs{x'}^2x_m-x_m^3$ and $X=e_m$.
\end{proposition}

\begin{proof}
    $\Ric(X,X)$ is a sum of $m-1$ sectional curvatures, so Theorem~\ref{thm:cota asimetria} gives both inequalities, the first one non-strict. For the given form, $\gamma=1$ (\S\ref{sec:prueba2}), $A(e_m,e_m,\cdot)=-e_m$, $A(e_i,e_i,\cdot)=e_m$ and $A(e_i,e_m,\cdot)=e_i$ ($i<m$), so \eqref{eq:formula} gives $\sect(e_m,e_i)=\frac14(1+1)=\frac12$ for each $i<m$. Suppose that the lower bound were attained. By the equality case in the proof of the lower bound in \eqref{eq:cota general}, for every unit $Y\perp X$ we would have $A(X,Y,\cdot)=0$ and $A(Y,Y,\cdot)=A(X,X,\cdot)=:v$ with $\abs v=\gamma$. Then $\ip vY=A(X,X,Y)=A(X,Y,X)=0$ for $Y\perp X$ and $\ip vX=A(Y,Y,X)=A(X,Y,Y)=0$, so $v=0$ and $\gamma=0$.
\end{proof}

For the lower bound, fix a unit vector $X$ and decompose $A$ with respect to $\R X\oplus X^\perp$:
\[
    \alpha=A(X,X,X),\quad \beta=A(X,X,\cdot)|_{X^\perp},\quad M=A(X,\cdot,\cdot)|_{X^\perp\times X^\perp},\quad t=\sum_iA(E_i,E_i,\cdot)|_{X^\perp},
\]
where $E_i$ runs over an orthonormal basis of $X^\perp$. Lemma~\ref{lem:ricci formula} becomes
\begin{equation}\label{eq:ric descompuesto}
    4\,\Ric(X,X)=\bigl(\abs\beta^2-\ip\beta t\bigr)+\bigl(\norm M^2-\alpha\tr M\bigr).
\end{equation}
The first bracket only involves the part $A_{\rm ev}$ of $A$ that is even under the reflection $\rho_X$ in $X^\perp$, and the second only the odd part; $A_{\rm ev}=\frac12(A+\rho_X\cdot A)$, so $\gamma(A_{\rm ev})\le\gamma(A)$.

\begin{theorem}\label{thm:ric par}
    Let $m\ge3$ and put $b_m=\frac{m^2}{64}$ for $m\le8$ and $b_m=\frac{m-4}4$ for $m\ge8$. Then
    \[
        \abs\beta^2-\ip\beta t\ \ge\ -4b_m\,\gamma(A_{\rm ev})^2 .
    \]
    Consequently $\Ric(X,X)\ge-b_m\gamma^2$ whenever $\norm M^2\ge\alpha\tr M$, in particular whenever $A(X,X,X)=0$. The constant is sharp: equality holds for the zonal form $p=a\ip fx^3+b\bigl(\abs x^2-\ip fx^2\bigr)\ip fx$ with $f\perp X$ unit and $b=\frac34\sqrt{2m}$, $a=b(1-\frac m6)$ if $m\le8$, $(a,b)=(-1,3)$ if $m\ge8$.
\end{theorem}

\begin{proof}
    We may assume $A=A_{\rm ev}$ (so $\alpha=0$, $M=0$), $\gamma(A)=1$ and $\beta\ne0$. Let $f=\beta/\abs\beta$ and let $H\cong O(m-2)$ be the subgroup of $O(m)$ fixing $X$ and $f$. Averaging over $H$ preserves evenness, $\beta$ and $\ip\beta t$ (because $\beta\parallel f$ is $H$-fixed and the average of $t$ is its projection onto $\R f$), and does not increase $\gamma$. So we may assume $A$ is $H$-invariant and even; as in the proof of Theorem~\ref{thm:scal inf}, writing $x=sX+rf+y$ with $y\perp X,f$,
    \[
        p=3\beta s^2r+\delta r^3+3\varepsilon r\abs y^2,\qquad \abs\beta^2-\ip\beta t=\beta^2-\beta\bigl(\delta+(m-2)\varepsilon\bigr),
    \]
    with $\beta,\delta,\varepsilon\in\R$. Replacing $A$ by $-A$ we may take $\beta>0$. Let $k\in(0,1)$, $\sigma=\sqrt{1-k^2}$, $y_0\perp X,f$ a unit vector, and $\varkappa:=3k\sigma^2$. Evaluating $p\le1$ at $kf+\sigma y_0$, the average of $p\le1$ at $kf\pm\sigma X$, and $p\ge-1$ at $f$:
    \begin{equation}\label{eq:certificado}
        \delta k^3+\varkappa\varepsilon\le1,\qquad \delta k^3+\varkappa\beta\le1,\qquad \delta\ge-1.
    \end{equation}
    By the first inequality, $\beta^2-\beta(\delta+(m-2)\varepsilon)\ge\beta^2-\beta\bigl(\lambda\delta+\frac{m-2}\varkappa\bigr)$ with $\lambda=1-\frac{(m-2)k^2}{3\sigma^2}$.

    \emph{$3\le m\le8$.} Take $k^2=\frac2m$. Then $\lambda=\frac13$, and the second inequality in \eqref{eq:certificado} gives $\lambda\delta\le\frac{1-\varkappa\beta}{3k^3}$. Since $\frac\varkappa{3k^3}=\frac{\sigma^2}{k^2}=\frac{m-2}2$ and $\frac1{3k^3}+\frac{m-2}\varkappa=\bigl(\frac m2\bigr)^{3/2}$,
    \[
        \beta^2-\beta\bigl(\delta+(m-2)\varepsilon\bigr)\ge\frac m2\beta^2-\Bigl(\frac m2\Bigr)^{3/2}\beta\ge-\frac{m^2}{16}.
    \]

    \emph{$m\ge8$.} Take $k=\frac12$, so $\varkappa=\frac98$ and $\lambda=\frac{11-m}9$. Write $\lambda=\vartheta-(\vartheta-\lambda)$ with $\vartheta=\frac{m-5}9\ge0$ and $\vartheta-\lambda=\frac{2m-16}9\ge0$. The second and third inequalities in \eqref{eq:certificado} give $\lambda\delta\le8\vartheta(1-\frac98\beta)+(\vartheta-\lambda)$, hence
    \[
        \beta^2-\beta\bigl(\delta+(m-2)\varepsilon\bigr)\ge(1+9\vartheta)\beta^2-\bigl(9\vartheta-\lambda+\tfrac89(m-2)\bigr)\beta=(m-4)\beta^2-2(m-4)\beta\ge-(m-4).
    \]

    The consequence follows from \eqref{eq:ric descompuesto}. For the extremal forms, $\beta=\varepsilon=\frac b3$, $\delta=a$, so $4\,\Ric=-\frac b9\bigl((m-3)b+3a\bigr)$, which equals $-\frac{m^2}{16}$ and $-(m-4)$ respectively; and on $\mathbb S$, $p=(a-b)r^3+br$ with $(a-b,b)=(-\frac4{27}b^3,b)$, $b\in[\frac32,3]$ (resp.\ $=(-4,3)$), so $\gamma=1$ by Lemma~\ref{lem:K}.
\end{proof}

\begin{remark}
    For $m=2$ the value $-\frac{m^2}{64}=-\frac1{16}$ is \eqref{eq:cota m2}. The bound of Theorem~\ref{thm:ric par} improves on $-\frac{m-1}4\gamma^2$ for every $m\ge3$.
\end{remark}

\begin{conjecture}\label{conj:ricci}
    $\Ric\ge-b_m\gamma^2$ for every symmetric trilinear form, i.e.\ for every exponential family of dimension $m\ge2$.
\end{conjecture}

What remains is to control the odd part in \eqref{eq:ric descompuesto}. By itself it is harmless: averaging the odd part over the stabiliser of $X$ and solving a problem of the type of Lemma~\ref{lem:K} shows (we only sketch this computation; combined with Theorem~\ref{thm:ric par} it would give $\Ric\ge-(b_m+\frac{m-1}{16})\gamma^2$ for all forms, which improves Proposition~\ref{prop:ric sup} for $3\le m\le12$)$\norm M^2-\alpha\tr M\ge-\frac{m-1}4\gamma^2$, and $\frac{m-1}{16}<b_m$ for $m\ge3$. The difficulty is that the two brackets can be negative simultaneously. After averaging over the stabiliser of $X$ and $f$, the problem has six parameters; numerically, the extremal forms of Theorem~\ref{thm:ric par} are local minimisers of $\Ric/\gamma^2$ in this six-parameter space for $m=3,4,6,10$, and no random search has produced smaller values.

\section{The Fisher metric of separated Gaussian mixtures}\label{sec:mixtures}

In this section and the next we study the Fisher metric of mixtures of $n$ Gaussians on $\R^d$ when the components are far apart. In this section we show that it converges, together with all its derivatives, to an explicit limit metric $\boldsymbol B$ (\S\ref{subsec:convergencia}); to keep the geometric line of the argument in view, the analytic estimates behind this convergence are proved in Appendix~\ref{app:convergencia}. In Section~\ref{sec:limit} we identify $\boldsymbol B$ as a multiply warped product of $n$ copies of $\M_d$ over a piece of a round sphere, and compute its sectional curvatures. Throughout, $\mathcal N(x;\mu,\Sigma)$ denotes the Gaussian density and $\|\cdot\|$ the Euclidean norm on $\R^d$; for matrices written in the coordinates of the mixture family, $\|\cdot\|$ is the operator norm (in Theorem~\ref{teo warped}, for tensors, any fixed norm).

\subsection{Setting}\label{subsec:mezclas}

A mixture of $n$ Gaussians has density
\[
    P(x;\omega,\theta)=\sum_{k=1}^{n}w_kP_k(x;\theta_k),\qquad P_k(x;\theta_k)=\mathcal N(x;\mu_k,\Sigma_k),
\]
with $\theta_k=(\mu_k,\Sigma_k)\in\M_d$ and weights $w_k>0$ adding up to $1$. We parametrise the weights by $\omega=(w_1,\dots,w_{n-1})$ and put $w_n:=1-\sum_{k<n}w_k$, so that the full parameter vector is
\[
    \alpha=(w_1,\dots,w_{n-1},\theta_1,\dots,\theta_n),
\]
ranging over an open subset of $\R^{(n-1)+n\dim\M_d}$. We write
\begin{equation}\label{eq:piezas}
    Q_k:=w_kP_k\quad(k=1,\dots,n),\qquad\text{so that}\qquad P=\sum_{k=1}^nQ_k ,
\end{equation}
and call $Q_k$ the \emph{pieces} of the mixture; every statement below is a comparison between the mixture and its pieces. Since the $Q_k$ are nonnegative and add up to $P$, for all $i,j,k$ and $x\in\R^d$,
\begin{equation}\label{ineq 1}
    0\leq\frac{Q_k(x)}{P(x)}\leq1,
\end{equation}
\begin{equation}\label{ineq 3}
    \frac{1}{P(x)}\leq\frac{1}{\min(w_i,w_j)\bigl(P_i(x)+P_j(x)\bigr)} ,
\end{equation}
the second by discarding all but two terms of the mixture. These are the only pointwise estimates we shall need.

\paragraph{The separation regime.} We fix constants $w_{\min}>0$ and $0<\lambda_{\min}\leq\lambda_{\max}$ and consider mixtures with
\begin{equation}\label{eq:regimen}
    w_k\geq w_{\min},\qquad\lambda_{\min}I\preceq\Sigma_k\preceq\lambda_{\max}I\qquad(k=1,\dots,n),
\end{equation}
and measure the separation of the components by
\begin{equation}\label{eq:separacion}
    S:=\min_{i\neq j}\|\mu_i-\mu_j\| .
\end{equation}
Every constant $C$ below depends only on $n,d,w_{\min},\lambda_{\min},\lambda_{\max}$, and never on the mean vectors. The role of the bound on the covariances is visible in
\begin{equation}\label{eq:Dij vs S}
    D_{ij}:=\tfrac18(\mu_i-\mu_j)^{\!\top}\Bigl(\tfrac{\Sigma_i+\Sigma_j}{2}\Bigr)^{-1}(\mu_i-\mu_j)\ \geq\ \frac{\|\mu_i-\mu_j\|^2}{8\lambda_{\max}}\ \geq\ \frac{S^2}{8\lambda_{\max}} ,
\end{equation}
which converts every estimate of Appendix~\ref{app:convergencia} into an estimate in $S$ alone. The quantity $D_{ij}$ is the Bhattacharyya distance between two Gaussians with the same covariance $\frac{\Sigma_i+\Sigma_j}{2}$; it enters the estimates of Appendix~\ref{app:convergencia} through the product formula of Lemma~\ref{lem:producto gaussianas}.

\subsection{\texorpdfstring{The limit metric}{The limit metric}}

The Fisher matrix of the mixture family is $\boldsymbol G_{\alpha\beta}=\set{E}_P[\partial_\alpha\log P\,\partial_\beta\log P]$, which we write without the logarithm. For a positive smooth function $q$ of $x$ depending smoothly on the parameters and decaying fast enough, put
\begin{equation}\label{eq:funcional}
    \mathcal F_{\alpha\beta}[q]:=\int_{\R^d}\frac{(\partial_\alpha q)(\partial_\beta q)}{q}\,dx ,
\end{equation}
so that $\boldsymbol G=\mathcal F[P]$. The limit metric is obtained by applying the same functional to the pieces separately.

\begin{proposition}\label{prop:B intrinseco}
    Define $\boldsymbol B_{\alpha\beta}:=\sum_{k=1}^n\mathcal F_{\alpha\beta}[Q_k]$. Then, identically in the parameters, for a tangent vector $\dot\alpha=(\dot w_1,\dots,\dot w_{n-1},\dot\theta_1,\dots,\dot\theta_n)$,
    \[
        \boldsymbol B(\dot\alpha,\dot\alpha)=\sum_{a,b=1}^{n-1}\Bigl(\frac{\delta_{ab}}{w_a}+\frac1{w_n}\Bigr)\dot w_a\dot w_b+\sum_{k=1}^nw_k\,G_k(\dot\theta_k,\dot\theta_k),
    \]
    where $G_k$ is the Fisher metric \eqref{eq:metric} of $\M_d$ at $\theta_k$. In particular $\boldsymbol B$ does not depend on the means.
\end{proposition}

\begin{proof}
    Each $Q_k$ depends only on the weights and on $\theta_k$, so no term of $\sum_k\mathcal F[Q_k]$ couples parameters of two distinct components. For $\varphi,\psi$ parameters of $\theta_k$, $\partial_\varphi Q_k=w_k\partial_\varphi P_k$, hence $\mathcal F_{\varphi\psi}[Q_k]=w_k\int(\partial_\varphi P_k)(\partial_\psi P_k)/P_k\,dx=w_k(G_k)_{\varphi\psi}$. For two weights, $\partial_{w_a}Q_k=\delta_{ak}P_k$ for $k\leq n-1$ and $\partial_{w_a}Q_n=-P_n$, whence $\sum_k\mathcal F_{w_aw_b}[Q_k]=\delta_{ab}/w_a+1/w_n$. For a weight $w_a$ against a parameter $\varphi$ of $\theta_k$, the only possible contribution is a constant multiple of $\int\partial_\varphi P_k\,dx=\partial_\varphi\int P_k\,dx=0$. Finally $G_k$ depends only on $\Sigma_k$.
\end{proof}

The metric $\boldsymbol B$ is positive definite, uniformly on \eqref{eq:regimen}: the weight block satisfies $\sum_{a,b}(\frac{\delta_{ab}}{w_a}+\frac1{w_n})v_av_b=\sum_av_a^2/w_a+\frac1{w_n}(\sum_av_a)^2\geq|v|^2$, and $G_k\bigl((u,H),(u,H)\bigr)\geq\lambda_{\max}^{-1}|u|^2+\frac12\lambda_{\max}^{-2}\|H\|^2$. Hence, in the coordinates $\alpha$, $\lambda_{\min}(\boldsymbol B)\geq\lambda_0>0$ with $\lambda_0$ depending only on the data of \eqref{eq:regimen}. All the dependence of the mixture metric on the means is therefore carried by $\boldsymbol G-\boldsymbol B$, which is estimated in Theorem~\ref{teo warped} below (proved in Appendix~\ref{app:convergencia}).

\begin{remark}[Complete-data information]\label{rem:completa}
$\boldsymbol B$ is the Fisher metric of the complete-data model in which the label of the component is observed: the joint density of $(x,k)$ is $Q_k(x)=w_kP_k(x)$, and $\sum_k\mathcal F[Q_k]$ is its Fisher information. The mixture family is the image of this model under the statistic $(x,k)\mapsto x$, so the monotonicity of the Fisher metric under statistics \cite[Thm.~2.1]{AmariNagaoka2000}, \cite{AyJostLeSchwachhofer2015} gives $\boldsymbol G\preceq\boldsymbol B$ at every parameter point, with no separation assumption, and $\boldsymbol B-\boldsymbol G$ is the missing information of \cite{OrchardWoodbury1972,Louis1982}. Theorem~\ref{teo warped} below says that the missing information is exponentially small in $S^2$, together with all its derivatives. A related fact is that the local convergence rate of the EM algorithm for Gaussian mixtures, which is governed by the fraction of missing information, tends to zero as the overlap of the components vanishes \cite{MaXuJordan2000}.
\end{remark}

\subsection{Convergence of the metric and its derivatives}\label{subsec:convergencia}

The main analytic result of this section is that $\boldsymbol G\to\boldsymbol B$ in $C^m$ for every $m$, uniformly on the set defined by \eqref{eq:regimen}. Its proof rests on estimates for the overlap integrals of two distinct components against the mixture, and on the polynomial structure of the scores of Gaussian densities; it is given in Appendix~\ref{app:convergencia}.

\begin{thm}\label{teo warped}
    Let $\eta$ be a multi-index in the mixture parameters with $|\eta|=m$, and let $0<\kappa<(8\lambda_{\max})^{-1}$. There is a constant $C_m$ depending only on $m,\kappa,n,d,w_{\min},\lambda_{\min},\lambda_{\max}$ such that, at every parameter point satisfying \eqref{eq:regimen},
    \begin{equation}\label{eq:Cm}
        \Bigl\|\,\partial^{\eta}\boldsymbol G(\omega,\theta)-\partial^{\eta}\boldsymbol B(\omega,\theta)\,\Bigr\|
        \ \leq\ C_m\,e^{-\kappa S^{2}} .
    \end{equation}
    That is, $\boldsymbol G\to\boldsymbol B$ in $C^m$ for every $m$, uniformly on the region \eqref{eq:regimen}, at a rate exponential in the square of the separation.
\end{thm}

\begin{corollary}\label{cor:convergencia FIM}
    Under \eqref{eq:regimen}, $\boldsymbol G=\boldsymbol B+\boldsymbol T$ with $\|\boldsymbol T\|\leq C_0e^{-\kappa S^2}$. Moreover there is $S_0$, depending only on $n,d,w_{\min},\lambda_{\min},\lambda_{\max},\kappa$, such that for $S\geq S_0$ the matrix $\boldsymbol G$ is positive definite and $|\lambda_r(\boldsymbol G)-\lambda_r(\boldsymbol B)|\leq C_0e^{-\kappa S^2}$ for every eigenvalue index $r$.
\end{corollary}

\begin{proof}
    The first claim is Theorem~\ref{teo warped} with $\eta$ empty. The others follow from $\lambda_{\min}(\boldsymbol B)\geq\lambda_0$ and Weyl's inequality for symmetric matrices.
\end{proof}

Convergence of the metrics is not enough to compare curvatures, which involve the first and second derivatives of the metric; this is where the full strength of Theorem~\ref{teo warped} is used.

\begin{corollary}\label{cor:convergencia curvaturas}
    Let $\Pi$ be a plane spanned by two fixed linearly independent coordinate directions of $\alpha$. Under \eqref{eq:regimen}, for every $\kappa<(8\lambda_{\max})^{-1}$ there are $S_1$ and $C$ such that
    \[
        \bigl|K_{\boldsymbol G}(\Pi)-K_{\boldsymbol B}(\Pi)\bigr|\leq C\,e^{-\kappa S^2}\qquad\text{for }S\geq S_1 .
    \]
\end{corollary}

\begin{proof}
    In coordinates, the sectional curvature of a plane spanned by two fixed coordinate directions is a rational function of the entries of the metric, of its inverse and of its first and second derivatives, whose denominator is the Gram determinant of the two directions. On the set of $2$-jets with $g\succeq\frac{\lambda_0}2I$ and $\|g\|+\|\partial g\|+\|\partial^2g\|\leq\bar C$ this function is Lipschitz, with a constant depending on $\lambda_0$ and $\bar C$. Take for $\bar C$ twice a bound for the $2$-jet of $\boldsymbol B$ on \eqref{eq:regimen}, which exists because $\boldsymbol B$ is an explicit expression in the weights and the covariances, which range over a compact set, and does not depend on the means. By Theorem~\ref{teo warped} with $m=2$, the $2$-jet of $\boldsymbol G$ is within $C_2e^{-\kappa S^2}$ of that of $\boldsymbol B$; for $S$ large both jets lie in the set above, and the Lipschitz bound gives the claim.
\end{proof}

\begin{remark}\label{rem:limitaciones}
    The same proof applies to planes varying with $S$, provided their two spanning vectors remain uniformly linearly independent. The constants deteriorate as $w_{\min}\to0$, $\lambda_{\min}\to0$ or $\lambda_{\max}\to\infty$: components of vanishing weight, or whose covariances degenerate or spread at a rate comparable to the separation, fall outside \eqref{eq:regimen}, consistently with the fact that the components then cease to be distinguishable. The threshold $S_1$ is not explicit, and it can be large in practice: for $d=1$, $n=2$ and equal weights and variances, the curvature of the plane spanned by the two variance directions is approximately $0.84$, $0.31$, $0.251$ and $0.25001$ at separations of $7$, $9$, $11$ and $13$ standard deviations, against the limit value $\frac14$.
\end{remark}

\section{The curvature of the limit metric}\label{sec:limit}

We now determine the sectional curvatures of the limit metric $\boldsymbol B$ of Proposition~\ref{prop:B intrinseco}, which by Corollary~\ref{cor:convergencia curvaturas} approximate those of the Fisher metric $\boldsymbol G$ of the mixture up to an error $O(e^{-\kappa S^2})$. The key observation is that $\boldsymbol B$ is a \emph{multiply warped product}: a base (the weights) carrying $n$ fibres (the components), each one rescaled by its own warping function. We first develop the few facts about such products that we need, with complete proofs (\S\ref{ssec:mwp}), and then apply them to $\boldsymbol B$ (\S\ref{subsec:limite separado}-\ref{subsec:todos planos}). We keep the notation of Section~\ref{sec:mixtures}.

Throughout, $R(X,Y)Z=\nabla_X\nabla_YZ-\nabla_Y\nabla_XZ-\nabla_{[X,Y]}Z$ and the sectional curvature of the plane spanned by linearly independent $X,Y$ is
\[
    K(X,Y)=\frac{g(R(X,Y)Y,X)}{g(X,X)g(Y,Y)-g(X,Y)^2},
\]
as in \S\ref{subsec:conventions}.

\subsection{Multiply warped products}\label{ssec:mwp}

\begin{dfn}\label{dfn:multiply warped}
    Let $(B,g_B)$ and $(F_1,g_1),\dots,(F_n,g_n)$ be Riemannian manifolds and let $f_1,\dots,f_n:B\to\set{R}_+$ be smooth. The \emph{multiply warped product}
    \[
        M=B\times_{f_1}F_1\times_{f_2}\cdots\times_{f_n}F_n
    \]
    is the manifold $B\times F_1\times\cdots\times F_n$ with the metric
    \begin{equation}\label{eq:metrica mw}
        g=g_B+f_1^2\,g_1+\cdots+f_n^2\,g_n ,
    \end{equation}
    where, as usual, $g_B$, $g_k$ and $f_k$ are pulled back to $M$ by the projections.
\end{dfn}

For $n=1$ this is the warped product introduced by Bishop and O'Neill \cite{bishop1969manifolds}; the general case was introduced by \"Unal \cite{unal2000multiply}, and its curvature was studied by Dobarro and \"Unal \cite{dobarro2005curvature}. Note that every warping function $f_k$ is defined on the base $B$ alone.

\begin{remark}\label{rem:iterado}
    An iterated warped product gives the same Riemannian manifold. Indeed, put $M_0=B$ and $M_k=M_{k-1}\times_{f_k}F_k$, where $f_k$ is extended to $M_{k-1}$ as a function constant along $F_1,\dots,F_{k-1}$. By induction the metric of $M_k$ is $g_B+f_1^2g_1+\cdots+f_k^2g_k$, so $M_n$ is \eqref{eq:metrica mw}. The difference between the two points of view lies only in how the curvature is computed; see Remark~\ref{rem:termino cruzado}.
\end{remark}

\paragraph{Lifts.} Fix $p=(b,q_1,\dots,q_n)\in M$. The tangent space splits orthogonally as
\[
    T_pM=T_bB\oplus T_{q_1}F_1\oplus\cdots\oplus T_{q_n}F_n .
\]
A vector field on $B$ (or on $F_k$) defines a vector field on $M$, its \emph{lift}, which is tangent to the corresponding factor and does not depend on the other coordinates; we use the same letter for a field and its lift. Lifts of fields on $B$ are called \emph{horizontal}, lifts of fields on $F_k$ are called \emph{vertical of type $k$}. Lifts from different factors commute, and the bracket of two lifts from the same factor is the lift of their bracket. A function $\varphi$ on $B$ is identified with $\varphi\circ\pi_B$; then $V\varphi=0$ for every vertical $V$, and $\grad\varphi$ (on $M$) is the lift of $\grad\varphi$ (on $B$), because both have the same inner product with horizontal and with vertical vectors.

\begin{lemma}[Levi-Civita connection]\label{lem:conexion mw}
    Let $X,Y$ be horizontal, let $V,W$ be vertical of type $k$ and let $U$ be vertical of type $l\neq k$. Then
    \begin{enumerate}[(i)]
        \item $\nabla_XY$ is the lift of $\nabla^B_XY$;
        \item $\nabla_XV=\nabla_VX=\dfrac{Xf_k}{f_k}\,V$;
        \item $\nabla_VW=-\dfrac{g(V,W)}{f_k}\,\grad f_k+\nabla^{F_k}_VW$, where the last term is the lift of the Levi-Civita connection of $F_k$;
        \item $\nabla_UV=0$.
    \end{enumerate}
\end{lemma}

\begin{proof}
    These are the standard formulas for warped and multiply warped products \cite[Ch.~7]{o1983semi}, \cite{unal2000multiply,dobarro2005curvature}. They follow from the Koszul formula, using that lifts from different factors are orthogonal and commute, that $g(X,Y)=g_B(X,Y)$ is a function on $B$, and that $g(V,W)=f_k^2\,g_k(V,W)$ depends only on $B\times F_k$.
\end{proof}

\begin{proposition}[Sectional curvatures]\label{prop:curvatura mw}
    Let $p\in M$, let $X,Y\in T_bB$, let $V,W\in T_{q_k}F_k$ and let $U\in T_{q_l}F_l$ with $l\neq k$, where $X,Y$ and $V,W$ are linearly independent and $X,V,U\neq0$. Then
    \begin{enumerate}[(a)]
        \item $K(X,Y)=K_B(X,Y)$;
        \item $\ds K(X,V)=-\frac{\operatorname{Hess}f_k(X,X)}{f_k\,g_B(X,X)}$;
        \item $\ds K(V,W)=\frac{K_{F_k}(V,W)-\norm{\grad f_k}^2}{f_k^2}$;
        \item $\ds K(U,V)=-\frac{g_B(\grad f_k,\grad f_l)}{f_k\,f_l}$.
    \end{enumerate}
    Here $\operatorname{Hess}$, $\grad$ and $\norm{\cdot}$ are taken in $(B,g_B)$ and evaluated at $b$.
\end{proposition}

\begin{proof}
    Since $R$ is a tensor, we may extend $X,Y$ to vector fields on $B$ and $V,W$, $U$ to vector fields on $F_k$, $F_l$, and work with their lifts. We write $f=f_k$.

    (a) By Lemma~\ref{lem:conexion mw}(i), $\nabla_X\nabla_YY$, $\nabla_Y\nabla_XY$ and $\nabla_{[X,Y]}Y$ are the lifts of the corresponding fields on $B$, so $g(R(X,Y)Y,X)=g_B(R^B(X,Y)Y,X)$, and the denominators coincide.

    (b) Here $[X,V]=0$. By Lemma~\ref{lem:conexion mw}(iii), $\nabla_VV=-f\,g_k(V,V)\grad f+\nabla^{F_k}_VV$. Differentiating along $X$ with (i)-(ii), and keeping only the component along $X$ (the derivative of the vertical term is vertical),
    \begin{align*}
        g(\nabla_X\nabla_VV,X)&=-(Xf)\,g_k(V,V)\,g(\grad f,X)-f\,g_k(V,V)\,g(\nabla_X\grad f,X)\\
        &=-g_k(V,V)\bigl[(Xf)^2+f\operatorname{Hess}f(X,X)\bigr].
    \end{align*}
    On the other hand $\nabla_XV=\varphi V$ with $\varphi=Xf/f$ a function on $B$, so $\nabla_V\nabla_XV=\varphi\nabla_VV$ and $g(\nabla_V\nabla_XV,X)=-\varphi\,f\,g_k(V,V)\,Xf=-g_k(V,V)(Xf)^2$. Subtracting,
    $g(R(X,V)V,X)=-f\,g_k(V,V)\operatorname{Hess}f(X,X)$. Since $g(X,V)=0$ and $g(V,V)=f^2g_k(V,V)$, the claim follows.

    (c) By Lemma~\ref{lem:conexion mw}(ii) with $X=\grad f$, we have $\nabla_V\grad f=\frac{\norm{\grad f}^2}{f}V$. Using (iii) twice and discarding horizontal components, which are orthogonal to $V$,
    \[
        g(\nabla_V\nabla_WW,V)=-g_k(W,W)\norm{\grad f}^2g(V,V)+f^2g_k\bigl(\nabla^{F_k}_V\nabla^{F_k}_WW,V\bigr),
    \]
    and the same computation with the roles of the derivatives exchanged gives
    \[
        g(\nabla_W\nabla_VW,V)=-g_k(V,W)\norm{\grad f}^2g(W,V)+f^2g_k\bigl(\nabla^{F_k}_W\nabla^{F_k}_VW,V\bigr).
    \]
    Finally $[V,W]$ is vertical of type $k$, so $g(\nabla_{[V,W]}W,V)=f^2g_k(\nabla^{F_k}_{[V,W]}W,V)$. Subtracting, and using $g=f^2g_k$ on vertical vectors of type $k$,
    \[
        g(R(V,W)W,V)=f^2\,g_k\bigl(R^{F_k}(V,W)W,V\bigr)-f^2\norm{\grad f}^2\bigl[g_k(V,V)g_k(W,W)-g_k(V,W)^2\bigr].
    \]
    Dividing by $g(V,V)g(W,W)-g(V,W)^2=f^4\bigl[g_k(V,V)g_k(W,W)-g_k(V,W)^2\bigr]$ gives (c).

    (d) Here $[U,V]=0$ and $\nabla_UV=0$ by (iv). By (iii), $\nabla_VV=-f_k\,g_k(V,V)\grad f_k+\nabla^{F_k}_VV$. The coefficient $f_kg_k(V,V)$ is constant along $U$, the term $\nabla^{F_k}_VV$ has $\nabla_U\nabla^{F_k}_VV=0$ by (iv), and by (ii) $\nabla_U\grad f_k=\frac{g_B(\grad f_k,\grad f_l)}{f_l}U$. Hence
    \[
        g(R(U,V)V,U)=g(\nabla_U\nabla_VV,U)=-f_k\,g_k(V,V)\,\frac{g_B(\grad f_k,\grad f_l)}{f_l}\,g(U,U).
    \]
    Dividing by $g(U,U)g(V,V)=g(U,U)\,f_k^2g_k(V,V)$ gives (d).
\end{proof}

Items (a)-(c) are the classical formulas for a single warped product \cite[Ch.~7]{o1983semi}; item (d) is the feature that distinguishes a multiply warped product from a single one, and it is contained in the curvature formulas of \cite{dobarro2005curvature}.

\begin{remark}[Where the cross term comes from]\label{rem:termino cruzado}
    In the iterated description of Remark~\ref{rem:iterado}, a plane spanned by $U\in TF_l$ and $V\in TF_k$ with $l<k$ is a \emph{mixed} plane of the single warped product $M_k=M_{k-1}\times_{f_k}F_k$, because $U$ is tangent to the base $M_{k-1}$. Proposition~\ref{prop:curvatura mw}(b), applied to this single warped product, gives
    \[
        K(U,V)=-\frac{\operatorname{Hess}^{M_{k-1}}f_k(U,U)}{f_k\,g(U,U)} ,
    \]
    and the relevant Hessian is that of $f_k$ on $M_{k-1}$, not on $B$. Since $U$ is vertical in $M_{k-1}$, Lemma~\ref{lem:conexion mw}(ii) gives $\operatorname{Hess}^{M_{k-1}}f_k(U,U)=g(\nabla_U\grad f_k,U)=\frac{g_B(\grad f_l,\grad f_k)}{f_l}\,g(U,U)$, which recovers (d). This term depends on two warping functions at once, and it is invisible if one only uses the Hessian of $f_k$ on the base $B$.
\end{remark}

\subsection{The limit metric as a multiply warped product}\label{subsec:limite separado}

Let
\[
    \Delta:=\Bigl\{w=(w_1,\dots,w_{n-1})\in\set{R}^{n-1}:\ w_a>0,\ \sum_{a=1}^{n-1}w_a<1\Bigr\},
    \qquad w_n:=1-\sum_{a=1}^{n-1}w_a ,
\]
be the open simplex of weights, with the metric given by the weight block of $\boldsymbol B$,
\begin{equation}\label{eq:metrica simplex}
    g_\Delta=\sum_{a,b=1}^{n-1}\Bigl(\frac{\delta_{ab}}{w_a}+\frac1{w_n}\Bigr)dw_a\,dw_b ,
\end{equation}
and let $f_k:\Delta\to\set{R}_+$, $f_k(w)=\sqrt{w_k}$, for $k=1,\dots,n$. Recall that $\M_d$ denotes the manifold of nondegenerate Gaussians on $\set{R}^d$ with its Fisher metric $G$.

\begin{proposition}\label{prop:B multiply warped}
    The space of parameters $(w,\theta_1,\dots,\theta_n)$ with the metric $\boldsymbol B$ is the multiply warped product
    \[
        (\Delta,g_\Delta)\times_{f_1}\M_d\times_{f_2}\M_d\times\cdots\times_{f_n}\M_d .
    \]
\end{proposition}

\begin{proof}
    By Proposition~\ref{prop:B intrinseco}, $\boldsymbol B=g_\Delta+\sum_{k=1}^nw_k\,G_k$, where $G_k$ is the Fisher metric of $\M_d$ in the variable $\theta_k$. Since $w_k=f_k^2$ and each $f_k$ depends only on $w$, this is \eqref{eq:metrica mw}.
\end{proof}

The base is a piece of a round sphere. This is well known (see e.g.\ \cite{ay2017information}); we include the short proof.

\begin{lemma}[\cite{ay2017information}]\label{lem:esfera}
    Let $\mathcal S_+:=\{x\in\set{R}^n:\ \norm{x}=2,\ x_k>0\ \text{for all }k\}$, with the metric induced by $\set{R}^n$. The map
    \[
        \Psi:\Delta\to \mathcal S_+,\qquad \Psi(w)=2\bigl(\sqrt{w_1},\dots,\sqrt{w_n}\bigr),
    \]
    is an isometry from $(\Delta,g_\Delta)$ onto $\mathcal S_+$. In particular $(\Delta,g_\Delta)$ has constant sectional curvature $\tfrac14$.
\end{lemma}

\begin{proof}
    $\Psi$ takes values in $\mathcal S_+$ because $\sum_kx_k^2=4\sum_kw_k=4$, and it is a bijection with smooth inverse $x\mapsto(x_1^2/4,\dots,x_{n-1}^2/4)$. Writing $x_k=2\sqrt{w_k}$ we have $dx_k=dw_k/\sqrt{w_k}$, with $dw_n=-\sum_{a<n}dw_a$; hence
    \[
        \sum_{k=1}^ndx_k^2=\sum_{a=1}^{n-1}\frac{dw_a^2}{w_a}+\frac{1}{w_n}\Bigl(\sum_{a=1}^{n-1}dw_a\Bigr)^2=g_\Delta .
    \]
    So $\Psi$ is an isometry onto an open subset of the sphere of radius $2$, whose sectional curvature is $1/2^2=\tfrac14$.
\end{proof}

On $\mathcal S_+$ the warping functions become linear: $f_k\circ\Psi^{-1}(x)=x_k/2$. This makes their gradients and Hessians immediate.

\begin{lemma}\label{lem:lineales esfera}
    Let $\mathcal S\subset\set{R}^n$ be the sphere of radius $r$ with the induced metric, let $a\in\set{R}^n$ and $\ell(x)=\langle a,x\rangle$ restricted to $\mathcal S$. Then, at $x\in \mathcal S$,
    \[
        \grad\ell=a-\frac{\langle a,x\rangle}{r^2}\,x,\qquad
        \operatorname{Hess}\ell=-\frac{\ell}{r^2}\,g_{\mathcal S} .
    \]
\end{lemma}

\begin{proof}
    The gradient of $\ell$ on $\mathcal S$ is the orthogonal projection of $a$ onto $T_x\mathcal S=x^\perp$, which is the stated vector. For the Hessian, let $Y,Z$ be vector fields tangent to $\mathcal S$ and let $D$ be the Euclidean derivative. Then $Z\ell=\langle a,Z\rangle$, so $Y(Z\ell)=\langle a,D_YZ\rangle$, while $\nabla^{\mathcal S}_YZ$ is the tangential component of $D_YZ$ \cite[Ch.~8]{lee1997riemannian}. Differentiating $\langle Z,x\rangle=0$ along $Y$ gives $\langle D_YZ,x\rangle=-\langle Y,Z\rangle$, so the normal component of $D_YZ$ is $-\frac{\langle Y,Z\rangle}{r^2}x$. Therefore
    \[
        \operatorname{Hess}\ell(Y,Z)=Y(Z\ell)-(\nabla^{\mathcal S}_YZ)\ell=\bigl\langle a,\,D_YZ-\nabla^{\mathcal S}_YZ\bigr\rangle=-\frac{\langle Y,Z\rangle}{r^2}\langle a,x\rangle. \qedhere
    \]
\end{proof}

\begin{corollary}\label{cor:fk}
    For $k,l=1,\dots,n$ and at every $w\in\Delta$,
    \[
        g_\Delta(\grad f_k,\grad f_l)=\frac14\bigl(\delta_{kl}-\sqrt{w_kw_l}\bigr),
        \qquad
        \operatorname{Hess}f_k=-\frac{f_k}{4}\,g_\Delta .
    \]
    In particular $\norm{\grad f_k}^2=\frac{1-w_k}{4}$.
\end{corollary}

\begin{proof}
    By Lemma~\ref{lem:esfera} we may compute on $\mathcal S_+$, where $f_k=\ell$ with $a=\frac12e_k$ and $r=2$. Lemma~\ref{lem:lineales esfera} gives $\grad f_k=\frac12\bigl(e_k-\frac{x_k}{4}x\bigr)$ and $\operatorname{Hess}f_k=-\frac{x_k/2}{4}g=-\frac{f_k}{4}g$. Using $\norm{x}^2=4$,
    \[
        \langle\grad f_k,\grad f_l\rangle=\frac14\Bigl(\delta_{kl}-\frac{x_kx_l}{4}-\frac{x_kx_l}{4}+\frac{x_kx_l\norm{x}^2}{16}\Bigr)=\frac14\Bigl(\delta_{kl}-\frac{x_kx_l}{4}\Bigr),
    \]
    and $x_kx_l/4=\sqrt{w_kw_l}$.
\end{proof}

Note that Corollary~\ref{cor:fk} treats all components, including the last one, $f_n=\sqrt{w_n}$ with $w_n=1-\sum_{a<n}w_a$, in the same way, and holds for all tangent vectors, not only for coordinate directions.

\subsection{Curvature on planes of the factors}

\begin{thm}\label{thm:curvatura B}
    Let $p=(w,\theta_1,\dots,\theta_n)$, let $X,Y\in T_w\Delta$, let $V,W\in T_{\theta_k}\M_d$ (the $k$-th fibre) and let $U\in T_{\theta_l}\M_d$ with $l\neq k$, with $X,Y$ and $V,W$ linearly independent and $X,U,V\neq0$. Then, for the metric $\boldsymbol B$,
    \begin{enumerate}[(a)]
        \item $K(X,Y)=\tfrac14$;
        \item $K(X,V)=\tfrac14$;
        \item $\ds K(V,W)=\frac{1}{w_k}\Bigl(K_{\M_d}(V,W)-\frac{1-w_k}{4}\Bigr)$;
        \item $K(U,V)=\tfrac14$.
    \end{enumerate}
    Here $K_{\M_d}(V,W)$ is the sectional curvature of $\M_d$ at $\theta_k$.
\end{thm}

\begin{proof}
    Combine Propositions~\ref{prop:B multiply warped} and~\ref{prop:curvatura mw} with Lemma~\ref{lem:esfera} and Corollary~\ref{cor:fk}:
    (a) $K_\Delta\equiv\frac14$;
    (b) $-\operatorname{Hess}f_k(X,X)/(f_kg_\Delta(X,X))=\frac{f_k}{4}/f_k=\frac14$;
    (c) $\bigl(K_{\M_d}-\frac{1-w_k}{4}\bigr)/f_k^2$ with $f_k^2=w_k$;
    (d) $-g_\Delta(\grad f_k,\grad f_l)/(f_kf_l)=\frac14\sqrt{w_kw_l}/\sqrt{w_kw_l}=\frac14$.
\end{proof}

Thus every plane spanned by vectors from two different factors (weights and a component, or two different components) has curvature exactly $\frac14$, independently of the point; all the dependence on the parameters is concentrated in planes inside a single component. Since every plane spanned by two coordinate directions of $(w,\theta_1,\dots,\theta_n)$ is of one of the types (a)-(d), Theorem~\ref{thm:curvatura B} contains the curvatures of $\boldsymbol B$ in all canonical directions. For instance, for two mean directions $e_i,e_j$ of the same component, $K_{\M_d}(e_i,e_j)=\frac14$ and (c) gives again $K=\frac14$.

\begin{corollary}\label{cor:rango B}
    Let $V,W$ span a plane in the $k$-th fibre.
    \begin{enumerate}[(i)]
        \item If $d=1$, then $K_{\M_d}\equiv-\frac12$ (Theorem~\ref{thm:D}), and $K(V,W)=-\dfrac{3-w_k}{4w_k}$.
        \item If $d\geq2$, then, as $V,W$ range over $T_{\theta_k}\M_d$, the curvature $K(V,W)$ takes exactly the values in
        \[
            \Bigl[-\frac{5-w_k}{4w_k},\ \frac{1+7w_k}{28w_k}\Bigr].
        \]
    \end{enumerate}
    Consequently, under \eqref{eq:regimen} and for $d\ge2$, every plane of types (a)-(d) has $\boldsymbol B$-curvature in $\bigl[-\frac{5-w_{\min}}{4w_{\min}},\frac{1+7w_{\min}}{28w_{\min}}\bigr]$.
\end{corollary}

\begin{proof}
    (i) follows from (c) with $K_{\M_d}=-\frac12$. (ii) For $d\ge2$ the set of sectional curvatures of $\M_d$ at any point is exactly $[-1,\frac27]$ by Theorem~\ref{thm:D}, and (c) is an increasing affine function of $K_{\M_d}$; substituting the endpoints gives $\frac{1}{w_k}\bigl(-1-\frac{1-w_k}{4}\bigr)=-\frac{5-w_k}{4w_k}$ and $\frac{1}{w_k}\bigl(\frac27-\frac{1-w_k}{4}\bigr)=\frac{1+7w_k}{28w_k}$. For the last statement, $w\mapsto-\frac{5-w}{4w}=-\frac{5}{4w}+\frac14$ is increasing and $w\mapsto\frac{1+7w}{28w}=\frac{1}{28w}+\frac14$ is decreasing, so on $w_k\ge w_{\min}$ the extreme values are attained at $w_k=w_{\min}$; and the value $\frac14$ of types (a), (b), (d) lies in this interval.
\end{proof}

Theorem~\ref{thm:rango B todos} below shows that no plane whatsoever, including planes in general position, has curvature outside the interval of Corollary~\ref{cor:rango B} for the lightest component. In particular, for $d\ge2$ every component contains planes of positive curvature, up to $\frac{1+7w_k}{28w_k}$, as well as planes of negative curvature, for every value of the weights, while for $d=1$ the curvature inside the $k$-th component is the negative constant $-\frac{3-w_k}{4w_k}$; in all cases it blows up like $w_k^{-1}$ as $w_k\to0$. This is consistent with Remark~\ref{rem:limitaciones}: a component of vanishing weight leaves the regime \eqref{eq:regimen}.

Combined with Corollary~\ref{cor:convergencia curvaturas}, Theorem~\ref{thm:curvatura B} gives the curvature of the mixture itself on coordinate planes in the separated regime; Corollary~\ref{cor:mezcla todos} below extends this to all planes.

%[v1] corollary superseded by Corollary cor:mezcla todos:
\iffalse
\begin{corollary}\label{cor:curvatura mezcla}
    Let $\Pi$ be a plane spanned by two fixed linearly independent coordinate directions of $(w,\theta_1,\dots,\theta_n)$. Under \eqref{eq:regimen}, for every $\kappa<(8\lambda_{\max})^{-1}$ there are $S_1$ and $C$ such that, for $S\ge S_1$, the Fisher curvature $K_{\boldsymbol G}(\Pi)$ of the mixture satisfies
    \[
        \bigl|K_{\boldsymbol G}(\Pi)-K_{\boldsymbol B}(\Pi)\bigr|\le C\,e^{-\kappa S^2},
    \]
    where $K_{\boldsymbol B}(\Pi)$ is given by Theorem~\ref{thm:curvatura B}. In particular $K_{\boldsymbol G}(\Pi)\to\frac14$ whenever the two directions belong to different factors.
\end{corollary}
\fi

\subsection{Curvature on all planes}\label{subsec:todos planos}

Theorem~\ref{thm:curvatura B} computes the curvature of $\boldsymbol B$ on planes spanned by vectors of the factors. Planes in general position, such as $\operatorname{span}\{X+V,W\}$ with $X\in T\Delta$ and $V,W$ in the same fibre, also involve the mixed components of the curvature tensor. We now compute the whole curvature tensor of $\boldsymbol B$ and determine the exact range of its sectional curvature. The key observation is that $\boldsymbol B$ is, up to a factor, the link of a product of metric cones.

For a symmetric bilinear form $b$ we write $(b\wedge b)(X,Y):=b(X,X)\,b(Y,Y)-b(X,Y)^2$, so that $\sect(X,Y)=R(X,Y,Y,X)/(g\wedge g)(X,Y)$. For a Riemannian manifold $(L,h)$, the \emph{metric cone} over $L$ is $C(L,h):=(0,\infty)\times L$ with the metric $dr^2+r^2h$, i.e.\ the warped product $(0,\infty)\times_fL$ with $f(r)=r$.

\begin{lemma}[Curvature of a cone]\label{lem:cono}
    Let $(L,h)$ be a Riemannian manifold and $C=C(L,h)$. At a point $(r,q)\in C$, let $X=a\,\partial_r+V$ and $Y=b\,\partial_r+W$ with $a,b\in\set{R}$ and $V,W\in T_qL$. Then
    \[
        R_C(X,Y,Y,X)=r^2\Bigl[R^h(V,W,W,V)-(h\wedge h)(V,W)\Bigr].
    \]
\end{lemma}

\begin{proof}
    We apply Lemma~\ref{lem:conexion mw} with $n=1$, base $((0,\infty),dr^2)$ and $f(r)=r$, so that $\grad f=\partial_r$, $\norm{\grad f}=1$ and $\nabla_{\partial_r}\partial_r=0$ by part (i). Let $V,W$ be lifts of vector fields on $L$; then $[\partial_r,V]=0$ and, by part (ii), $\nabla_{\partial_r}V=\nabla_V\partial_r=V/r$. By part (iii) and $g(V,W)=r^2h(V,W)$,
    \[
        \nabla_VW=-r\,h(V,W)\,\partial_r+\nabla^L_VW .
    \]
    Since $h(V,W)$ does not depend on $r$, and $\nabla^L_VW$ is the lift of a field on $L$,
    \[
        \nabla_{\partial_r}\nabla_VW=-h(V,W)\,\partial_r+\tfrac1r\nabla^L_VW=\tfrac1r\nabla_VW=\nabla_V\bigl(\tfrac1rW\bigr)=\nabla_V\nabla_{\partial_r}W,
    \]
    where we used $V(1/r)=0$. Hence $R(\partial_r,V)W=0$. Next, $R(V,W)\partial_r=\nabla_V(W/r)-\nabla_W(V/r)-[V,W]/r=\frac1r\bigl(\nabla_VW-\nabla_WV-[V,W]\bigr)=0$, and $R(\partial_r,V)\partial_r=\nabla_{\partial_r}(V/r)-\nabla_V\nabla_{\partial_r}\partial_r=-V/r^2+V/r^2=0$. By the symmetries of the curvature tensor, every component $R(A,B,D,E)$ containing $\partial_r$ in one of its slots can be written, up to sign, as $g(R(A',B')\partial_r,E')$ with $A',B'\in\{\partial_r\}\cup TL$, and all of these vanish by the three identities above and $R(\partial_r,\partial_r)=0$. Expanding $R_C(X,Y,Y,X)$ multilinearly, only $R_C(V,W,W,V)$ survives. Finally, the computation in the proof of Proposition~\ref{prop:curvatura mw}(c), which is valid for arbitrary $V,W$, gives $g(R(V,W)W,V)=f^2R^h(V,W,W,V)-f^2\norm{\grad f}^2(h\wedge h)(V,W)$, which is the claim since $f=r$ and $\norm{\grad f}=1$.
\end{proof}

Note that $R^{ch}=c\,R^h$ as $(0,4)$-tensors for every constant $c>0$, since the Levi-Civita connection, and hence $R(X,Y)Z$, does not change when the metric is multiplied by a constant.

\begin{proposition}[$\boldsymbol B$ as the link of a product of cones]\label{prop:conos}
    Let $C_k:=C(\M_d,\frac14G)$ for $k=1,\dots,n$, and let $N:=C_1\times\cdots\times C_n$ with the product metric $\sum_k\bigl(dr_k^2+\frac{r_k^2}4G_k\bigr)$, in the coordinates $(r_1,\dots,r_n,\theta_1,\dots,\theta_n)$. The map
    \[
        \Xi:(0,\infty)\times\Delta\times\M_d^{\,n}\longrightarrow N,\qquad \Xi(\rho,w,\theta)=\bigl(\rho\sqrt{w_1},\dots,\rho\sqrt{w_n},\ \theta\bigr),
    \]
    is a diffeomorphism, and
    \[
        \Xi^*g_N=d\rho^2+\rho^2\cdot\tfrac14\boldsymbol B .
    \]
    In other words, $N$ is the metric cone over $\bigl(\Delta\times\M_d^{\,n},\frac14\boldsymbol B\bigr)$, and its slice $\{\rho=2\}$ is isometric to $\bigl(\Delta\times\M_d^{\,n},\boldsymbol B\bigr)$.
\end{proposition}

\begin{proof}
    The inverse of $\Xi$ is $(r,\theta)\mapsto\bigl(\abs r,\ (r_1^2/\abs r^2,\dots,r_{n-1}^2/\abs r^2),\ \theta\bigr)$, which is smooth on $N$. Put $x_k:=2\sqrt{w_k}$, so that $x=\Psi(w)\in\mathcal S_+$ in the notation of Lemma~\ref{lem:esfera}, $\sum_kx_k^2=4$, $\sum_kx_k\,dx_k=0$, and $r_k=\frac\rho2x_k$. Then $dr_k=\frac{x_k}2d\rho+\frac\rho2dx_k$ and
    \[
        \sum_kdr_k^2=\frac{d\rho^2}4\sum_kx_k^2+\frac{\rho\,d\rho}2\sum_kx_k\,dx_k+\frac{\rho^2}4\sum_kdx_k^2=d\rho^2+\frac{\rho^2}4\,g_\Delta ,
    \]
    by Lemma~\ref{lem:esfera}. Moreover $\frac{r_k^2}4G_k=\frac{\rho^2}4\,w_kG_k$. Adding, and using Proposition~\ref{prop:B intrinseco}, $\Xi^*g_N=d\rho^2+\frac{\rho^2}4\bigl(g_\Delta+\sum_kw_kG_k\bigr)=d\rho^2+\frac{\rho^2}4\boldsymbol B$.
\end{proof}

For a tangent vector $X$ of the parameter space at $(w,\theta)$ we write $X_k\in T_{\theta_k}\M_d$ for its $\theta_k$-component, so that $X$ is determined by its weight part and by $X_1,\dots,X_n$, and $\boldsymbol B(X,X)=g_\Delta(X_\Delta,X_\Delta)+\sum_kw_kG_k(X_k,X_k)$.

\begin{thm}[Curvature tensor of the limit metric]\label{thm:tensor B}
    At every point $(w,\theta)$ and for all tangent vectors $X,Y$,
    \begin{equation}\label{eq:tensor B}
        R_{\boldsymbol B}(X,Y,Y,X)=\tfrac14(\boldsymbol B\wedge\boldsymbol B)(X,Y)+\sum_{k=1}^nw_k\Bigl[R^{\M_d}(X_k,Y_k,Y_k,X_k)-\tfrac14(G_k\wedge G_k)(X_k,Y_k)\Bigr],
    \end{equation}
    where $R^{\M_d}$ and $G_k$ are evaluated at $\theta_k$.
\end{thm}

\begin{proof}
    By Proposition~\ref{prop:conos}, $(\Delta\times\M_d^{\,n},\boldsymbol B)$ is the slice $\{\rho=2\}$ of the cone $N=C(\Delta\times\M_d^{\,n},\frac14\boldsymbol B)$, and a tangent vector $X$ at $(w,\theta)$ corresponds to the vector $\hat X:=(0,X)$ at $(2,w,\theta)$. Lemma~\ref{lem:cono} with $h=\frac14\boldsymbol B$ and $r=\rho=2$ gives
    \[
        \begin{aligned}
        R_N(\hat X,\hat Y,\hat Y,\hat X)&=4\Bigl[\tfrac14R_{\boldsymbol B}(X,Y,Y,X)-\tfrac1{16}(\boldsymbol B\wedge\boldsymbol B)(X,Y)\Bigr]\\
        &=R_{\boldsymbol B}(X,Y,Y,X)-\tfrac14(\boldsymbol B\wedge\boldsymbol B)(X,Y).
        \end{aligned}
    \]
    On the other hand $N$ is a Riemannian product, whose Levi-Civita connection is the product connection, so its curvature tensor is the sum of the curvature tensors of the factors evaluated on the components. Since $\Xi$ is the identity in the variables $\theta$, the $C_k$-component of $d\Xi(\hat X)$ is $\dot r_k\,\partial_{r_k}+X_k$ for some $\dot r_k\in\set{R}$, at the point with $r_k=2\sqrt{w_k}$. Lemma~\ref{lem:cono} with $h=\frac14G$ gives
    \[
        \begin{aligned}
        R_{C_k}&=4w_k\Bigl[\tfrac14R^{\M_d}(X_k,Y_k,Y_k,X_k)-\tfrac1{16}(G_k\wedge G_k)(X_k,Y_k)\Bigr]\\
        &=w_k\Bigl[R^{\M_d}(X_k,Y_k,Y_k,X_k)-\tfrac14(G_k\wedge G_k)(X_k,Y_k)\Bigr].
        \end{aligned}
    \]
    Summing over $k$ and comparing with the previous display gives \eqref{eq:tensor B}.
\end{proof}

By polarisation, \eqref{eq:tensor B} says that the curvature tensor of $\boldsymbol B$ is that of a space of constant curvature $\frac14$, plus the sum over the components of $w_k$ times the curvature tensor of $\M_d$ shifted by the constant $-\frac14$. Theorem~\ref{thm:curvatura B} is recovered as a special case: if $X,Y$ belong to two different factors, or to the base, every summand of \eqref{eq:tensor B} vanishes and $K=\frac14$; if $X=V$, $Y=W$ lie in the $k$-th fibre, then $(\boldsymbol B\wedge\boldsymbol B)(V,W)=w_k^2(G_k\wedge G_k)(V,W)$ and \eqref{eq:tensor B} gives $K(V,W)=\frac14+\bigl(K_{\M_d}(V,W)-\frac14\bigr)/w_k$, which is Theorem~\ref{thm:curvatura B}(c).

\begin{thm}[Exact range of the curvature of $\boldsymbol B$]\label{thm:rango B todos}
    Let $n\geq2$, let $p=(w,\theta)$ and $w_*:=\min_kw_k$. Let $X,Y$ be a $\boldsymbol B$-orthonormal basis of a plane $\Pi\subset T_p$, and put $A_k:=(\boldsymbol B\wedge\boldsymbol B)(X_k,Y_k)=w_k^2(G_k\wedge G_k)(X_k,Y_k)$, where $X_k,Y_k$ are viewed as tangent to the $k$-th factor. Then $\sum_kA_k\leq1$ and
    \begin{equation}\label{eq:sec B general}
        K_{\boldsymbol B}(\Pi)=\frac14+\sum_{k=1}^n\frac{K_k-\frac14}{w_k}\,A_k ,
    \end{equation}
    where $K_k$ is the sectional curvature of $\M_d$ on the plane spanned by $X_k,Y_k$ (the $k$-th term is absent if $X_k,Y_k$ are linearly dependent, in which case $A_k=0$). Consequently, the set of sectional curvatures of $\boldsymbol B$ at $p$ is exactly
    \[
        \Bigl[-\frac{5-w_*}{4w_*},\ \frac{1+7w_*}{28w_*}\Bigr]\quad\text{if }d\geq2,
        \qquad
        \Bigl[-\frac{3-w_*}{4w_*},\ \frac14\Bigr]\quad\text{if }d=1 .
    \]
\end{thm}

\begin{proof}
    \emph{The formula.} Since $X,Y$ are orthonormal, $K_{\boldsymbol B}(\Pi)=R_{\boldsymbol B}(X,Y,Y,X)$ and $(\boldsymbol B\wedge\boldsymbol B)(X,Y)=1$. If $X_k,Y_k$ are linearly independent, $R^{\M_d}(X_k,Y_k,Y_k,X_k)=K_k(G_k\wedge G_k)(X_k,Y_k)$, so the $k$-th summand of \eqref{eq:tensor B} is $w_k(K_k-\frac14)(G_k\wedge G_k)(X_k,Y_k)=(K_k-\frac14)A_k/w_k$; if they are dependent, the summand and $A_k$ vanish. This proves \eqref{eq:sec B general}.

    \emph{The constraint $\sum_kA_k\leq1$.} The tangent space splits $\boldsymbol B$-orthogonally as $E_0\oplus E_1\oplus\cdots\oplus E_n$, with $E_0$ the weight directions and $E_k$ the $k$-th fibre. Write $X=\sum_jX^{(j)}$, $Y=\sum_jY^{(j)}$ with $X^{(j)},Y^{(j)}\in E_j$, so that $X^{(k)},Y^{(k)}$ are $X_k,Y_k$ viewed in $E_k$. With the inner product induced by $\boldsymbol B$ on $\Lambda^2T_p$, for which $\abs{X\wedge Y}^2=(\boldsymbol B\wedge\boldsymbol B)(X,Y)$, we have
    \[
        X\wedge Y=\sum_jX^{(j)}\wedge Y^{(j)}+\sum_{i<j}\bigl(X^{(i)}\wedge Y^{(j)}+X^{(j)}\wedge Y^{(i)}\bigr),
    \]
    and the summands lie in the mutually orthogonal subspaces $\Lambda^2E_j$ and $E_i\wedge E_j$ $(i<j)$ of $\Lambda^2T_p$. Hence $1=\abs{X\wedge Y}^2\geq\sum_{k\geq1}\abs{X^{(k)}\wedge Y^{(k)}}^2=\sum_kA_k$.

    \emph{The bounds for $d\geq2$.} By Theorem~\ref{thm:D}, $K_k\in[-1,\frac27]$, so $c_k:=(K_k-\frac14)/w_k$ lies in $[-\frac5{4w_k},\frac1{28w_k}]\subset[-\frac5{4w_*},\frac1{28w_*}]$. Since $A_k\geq0$ and $\sum_kA_k\leq1$,
    \[
        -\frac5{4w_*}\ \leq\ \min\{0,\min_kc_k\}\ \leq\ \sum_kc_kA_k\ \leq\ \max\{0,\max_kc_k\}\ \leq\ \frac1{28w_*},
    \]
    and \eqref{eq:sec B general} gives $K_{\boldsymbol B}(\Pi)\in[\frac14-\frac5{4w_*},\frac14+\frac1{28w_*}]$, which is the stated interval. Let $k_*$ be an index with $w_{k_*}=w_*$. For a plane inside the $k_*$-th fibre we have $A_{k_*}=1$ and $A_k=0$ for $k\neq k_*$; choosing its projection to be one of the extremal planes of Theorem~\ref{thm:D}, with $K_{k_*}=\frac27$ or $K_{k_*}=-1$, attains both endpoints. The Grassmannian of $2$-planes of $T_p$ is connected and $K_{\boldsymbol B}$ is continuous on it, so every intermediate value is attained.

    \emph{The case $d=1$.} Now $K_k=-\frac12$ for every plane of $\M_1$, so $K_{\boldsymbol B}(\Pi)=\frac14-\frac34\sum_kA_k/w_k\in[\frac14-\frac3{4w_*},\frac14]$. The lower endpoint is attained by a plane inside the $k_*$-th fibre, and the upper one by a plane spanned by a weight direction and a fibre direction, which exists because $n\geq2$. Connectedness gives the intermediate values.
\end{proof}

Thus no plane in general position leaves the interval obtained from the planes inside the factors: the extreme curvatures of $\boldsymbol B$ are those of the lightest component.

\begin{corollary}[Curvature of separated mixtures on all planes]\label{cor:mezcla todos}
    \begin{enumerate}[(i)]
        \item Let $d\geq2$. Under \eqref{eq:regimen}, every sectional curvature of $\boldsymbol B$ lies in $\bigl[-\frac{5-w_{\min}}{4w_{\min}},\frac{1+7w_{\min}}{28w_{\min}}\bigr]$.
        \item For every $\kappa<(8\lambda_{\max})^{-1}$ there are $S_1$ and $C$, depending only on $\kappa,n,d,w_{\min},\lambda_{\min},\lambda_{\max}$, such that for $S\geq S_1$, at every parameter point satisfying \eqref{eq:regimen} and for \emph{every} plane $\Pi$,
        \[
            \bigl|K_{\boldsymbol G}(\Pi)-K_{\boldsymbol B}(\Pi)\bigr|\leq C\,e^{-\kappa S^2}.
        \]
        In particular, if $d\ge2$ and $w_*$ denotes the smallest weight at that point, the set of sectional curvatures of the Fisher metric of the mixture at that point is an interval whose endpoints differ from $-\frac{5-w_*}{4w_*}$ and $\frac{1+7w_*}{28w_*}$ by at most $C\,e^{-\kappa S^2}$; for $d=1$ the same holds with the endpoints $-\frac{3-w_*}{4w_*}$ and $\frac14$ of Theorem~\ref{thm:rango B todos}.
    \end{enumerate}
\end{corollary}

\begin{proof}
    (i) follows from Theorem~\ref{thm:rango B todos}, since $w\mapsto-\frac{5-w}{4w}$ is increasing and $w\mapsto\frac{1+7w}{28w}$ is decreasing, and $w_*\geq w_{\min}$.

    (ii) In the coordinates $\alpha$, the matrix of $\boldsymbol B$ satisfies $\lambda_0I\preceq\boldsymbol B\preceq\Lambda_0I$ on \eqref{eq:regimen}, with $\lambda_0$ as after Proposition~\ref{prop:B intrinseco} and $\Lambda_0$ depending only on $n,d,w_{\min},\lambda_{\min}$: the weight block has entries at most $2/w_{\min}$, and $G_k((u,H),(u,H))\leq\lambda_{\min}^{-1}\abs u^2+\frac12\lambda_{\min}^{-2}\norm H^2$. Given a plane $\Pi$, choose a $\boldsymbol B$-orthonormal basis $a,b$; then $\abs a,\abs b\leq\lambda_0^{-1/2}$ in coordinates. For any metric $g$ in coordinates, $K_g(\Pi)=R_g(a,b,b,a)/(g\wedge g)(a,b)$, where $R_g(a,b,b,a)$ is a polynomial in the entries of $g^{-1}$, $\partial g$, $\partial^2g$, multilinear of degree four in the entries of $a,b$. On the set of $2$-jets with $g\succeq\frac{\lambda_0}2I$ and $\norm g+\norm{\partial g}+\norm{\partial^2g}\leq\bar C$, with $\bar C$ as in the proof of Corollary~\ref{cor:convergencia curvaturas}, the numerator is therefore Lipschitz in the jet, uniformly over $\abs a,\abs b\leq\lambda_0^{-1/2}$. For the denominator, $(\boldsymbol B\wedge\boldsymbol B)(a,b)=1$ and $\abs{(\boldsymbol G\wedge\boldsymbol G)(a,b)-1}\leq C\norm{\boldsymbol G-\boldsymbol B}\leq\frac12$ for $S$ large, by Theorem~\ref{teo warped}. Together with Theorem~\ref{teo warped} for $m=2$ this gives $\abs{K_{\boldsymbol G}(\Pi)-K_{\boldsymbol B}(\Pi)}\leq Ce^{-\kappa S^2}$ uniformly in $\Pi$. Finally, $\Pi\mapsto K_{\boldsymbol G}(\Pi)$ is continuous on the connected Grassmannian, so its image is an interval, and by the uniform estimate its infimum and supremum are within $Ce^{-\kappa S^2}$ of those of $K_{\boldsymbol B}$, which are given by Theorem~\ref{thm:rango B todos}.
\end{proof}

\section{Concluding remarks and open problems}\label{sec:open}

The three parts of the paper fit together as follows. Theorem~\ref{thm:D} gives the exact range of the sectional curvature of the Gaussian manifold, and Theorem~\ref{thm:A} explains its sign structure: the ambient symmetric space contributes all the negative curvature, and the extrinsic bending of the mean directions all the positive curvature. Theorems~\ref{thm:no cota} and~\ref{thm:cota asimetria} show that these constants are not universal: across exponential families there is no bound for the curvature at all, and the skewness $\gamma$ is the quantity that controls it, Gaussians sitting at $\gamma\equiv2\sqrt2$. Theorem~\ref{thm:mix} shows that, in the separated regime, Gaussian mixtures inherit the Gaussian constants component by component: a plane of curvature $K$ in the $k$-th copy of $\M_d$ acquires curvature $\frac14+(K-\frac14)/w_k$, so that the lightest component dominates.

These results have clear limitations. For mixtures, everything is asymptotic in the separation $S$, and the constants deteriorate as $w_{\min}\to0$, $\lambda_{\min}\to0$ or $\lambda_{\max}\to\infty$; nothing is said about overlapping components, which is the regime most relevant for density estimation and, for instance, for diffusion models outside the smallest noise levels (where, moreover, $w_{\min}=1/N$ for $N$ data points). For exponential families the bounds are pointwise and depend on $\gamma(\theta)$, which need not be bounded on $\Theta$; the sharp upper constant for the scalar curvature is known only in the five dimensions $m=2,5,8,14,26$, and the sharp lower bound for the Ricci curvature is proved only in part (Theorem~\ref{thm:ric par}) and conjectured in general (Conjecture~\ref{conj:ricci}). Finally, for the applications to optimisation mentioned in the introduction, curvature bounds are an input to complexity bounds for specific algorithms, not a substitute for them, and such bounds may also require control of the derivatives of the curvature (item~(5) below). We close with some open problems.

% TODO: items (5)-(6) are taken from remarks in the text; keep, rewrite or drop.
\begin{enumerate}[label=\textup{(\arabic*)},leftmargin=2.2em]

    \item \emph{Extremal two-parameter families.} Which distance functions on the hyperbolic plane (Theorem~\ref{thm:estructura}) come from two-parameter exponential families? Are the normal, dual normal and equidistant families, with their rescalings, the only ones up to affine reparametrisation?
    \item \emph{The beta family.} For the Dirichlet family, describe the region where $\gamma\le2\sqrt2$, on which \eqref{eq:cota m2} gives the conjectured bound $\sect\geq-\frac12$ for the beta family (Remark~\ref{rem:beta}).
    \item \emph{Scalar curvature.} Determine the smallest constant $c$ such that $\scal\le c\,\gamma^2$ for all exponential families of dimension $m\notin\{2,5,8,14,26\}$ (Theorem~\ref{thm:scal sup}).
    \item \emph{Ricci curvature.} Prove Conjecture~\ref{conj:ricci}.
    \item \emph{Derivatives of the curvature.} Since $\M_d$ is homogeneous, $\nabla R$ is bounded, and it is nonzero, since $\M_d$ is complete and simply connected but not symmetric (Corollary~\ref{cor:consequences}(i)), hence not locally symmetric; its norm, which enters some complexity bounds for Riemannian optimisation, is not computed here.
    \item \emph{Mixtures beyond the separated regime.} The constants of Theorem~\ref{teo warped} deteriorate as $w_{\min}\to0$, $\lambda_{\min}\to0$ or $\lambda_{\max}\to\infty$ (Remark~\ref{rem:limitaciones}). The curvature of the Fisher metric of mixtures with overlapping components remains open.
\end{enumerate}

\section*{Statements and Declarations}
\paragraph{Funding.} Both authors were partially supported by ANID FONDECYT Regular grant No.1210462
and M.P. was partially supported by the Centro Nacional de Inteligencia Artificial (CenIA), ANID Basal Center FB210017.
\paragraph{Competing interests.} The authors have no relevant
financial or non-financial interests to disclose.

\paragraph{Use of generative AI.}
In the course of this work the authors used Claude (Anthropic, model
Claude Opus 5.5) to check intermediate steps in the
computation of sectional curvatures, locate references for known
results and to improve the language and \LaTeX{} presentation. All
statements and proofs were independently verified by the authors, and
all references were checked against the original sources. The authors
take full responsibility for the content of this article.
\appendix

\section{A commutator inequality for symmetric matrices}\label{app:BW}

The general Böttcher-Wenzel inequality $\norm{[A,B]}\le\sqrt2\norm{A}\norm{B}$ for arbitrary real square matrices was conjectured in \cite{BottcherWenzel2005} and proved in \cite{VongJin2008,BottcherWenzel2008}. For \emph{symmetric} matrices — the only case we need — there is a two-line proof, which we include with its equality case to keep the paper self-contained.

\begin{lemma}\label{lem:BW}
Let $H,K\in\Sym(m)$. Then
\[
\norm{[H,K]}^2\ \le\ 2\,\norm{H}^2\norm{K}^2 .
\]
Equality holds with $H,K\ne0$ if and only if there is an orthonormal basis $f_1,\dots,f_m$ of $\R^m$ and $a,b\ne0$ with
\[
H=a\big(f_1f_1^{\!\top}-f_2f_2^{\!\top}\big),\qquad K=b\big(f_1f_2^{\!\top}+f_2f_1^{\!\top}\big).
\]
Moreover, for all $H,K$, $\norm{[H,K]}^2\le2\big(\norm{H}^2\norm{K}^2-\ip{H}{K}^2\big)$.
\end{lemma}

\begin{proof}
Both sides are invariant under $H\mapsto O H O^{\!\top}$, $K\mapsto OKO^{\!\top}$, so assume $H=\mathrm{diag}(h_1,\dots,h_m)$. Then $[H,K]_{ij}=(h_i-h_j)K_{ij}$ and
\[
\norm{[H,K]}^2=\sum_{i\ne j}(h_i-h_j)^2K_{ij}^2 .
\]
For $i\ne j$, $(h_i-h_j)^2\le2(h_i^2+h_j^2)\le2\sum_k h_k^2=2\norm{H}^2$, whence
\[
\norm{[H,K]}^2\le2\norm{H}^2\sum_{i\ne j}K_{ij}^2\le2\norm{H}^2\norm{K}^2 .
\]
Equality forces (a) $K_{ii}=0$ for all $i$, and (b) $(h_i-h_j)^2=2\norm{H}^2$ for every pair with $K_{ij}\ne0$. Since $(h_i-h_j)^2\le2(h_i^2+h_j^2)$ with equality iff $h_i=-h_j$, and $h_i^2+h_j^2\le\norm{H}^2$ with equality iff $h_k=0$ for $k\notin\{i,j\}$, condition (b) forces a single such pair $\{i,j\}$ with $h_i=-h_j=a\ne0$ and all other $h_k=0$, and then (a) plus (b) force $K$ to be supported on the entries $(i,j),(j,i)$, i.e.\ $K=b(f_if_j^{\!\top}+f_jf_i^{\!\top})$. Conversely such a pair gives $\norm{[H,K]}^2=8a^2b^2=2(2a^2)(2b^2)$.

For the last statement, note $[H,K]=[H,K-\lambda H]$ for every $\lambda\in\R$; taking $\lambda=\ip{H}{K}/\norm{H}^2$ (for $H\ne0$) and applying the inequality to the pair $(H,K-\lambda H)$ gives
$\norm{[H,K]}^2\le2\norm{H}^2\big(\norm{K}^2-\ip{H}{K}^2/\norm{H}^2\big)$, as claimed.
\end{proof}

\section{\texorpdfstring{Convergence of the Fisher metric of separated mixtures}{Convergence of the Fisher metric of separated mixtures}}\label{app:convergencia}

This appendix contains the proof of Theorem~\ref{teo warped}. We keep the notation and the standing assumptions of \S\ref{subsec:mezclas}. The quantity $D_{ij}$ of \eqref{eq:Dij vs S} enters through the following identity.

\begin{lemma}[Product of two Gaussian densities]\label{lem:producto gaussianas}
    Let $p_1=\mathcal N(\mu_1,\Sigma_1)$ and $p_2=\mathcal N(\mu_2,\Sigma_2)$ be densities on $\R^d$, put $\overline\Sigma^{-1}:=\frac12(\Sigma_1^{-1}+\Sigma_2^{-1})$, $\overline\mu:=\overline\Sigma\,\frac12(\Sigma_1^{-1}\mu_1+\Sigma_2^{-1}\mu_2)$, and let $D_{12}$ be as in \eqref{eq:Dij vs S}. Then
    \[
        \sqrt{p_1(x)p_2(x)}=\frac{|\overline\Sigma|^{1/2}}{|\Sigma_1|^{1/4}|\Sigma_2|^{1/4}}\;e^{-D_{12}}\;\mathcal N(x;\overline\mu,\overline\Sigma).
    \]
\end{lemma}

\begin{proof}
    Write $A=\Sigma_1^{-1}$, $B=\Sigma_2^{-1}$. The exponent of $\sqrt{p_1p_2}$ is $-q(x)$ with $q(x)=\frac14\bigl[(x-\mu_1)^{\!\top}A(x-\mu_1)+(x-\mu_2)^{\!\top}B(x-\mu_2)\bigr]$. Its quadratic part is $\frac12x^{\!\top}\overline\Sigma^{-1}x$ and its linear part is $-x^{\!\top}\overline\Sigma^{-1}\overline\mu$, so $q(x)=\frac12(x-\overline\mu)^{\!\top}\overline\Sigma^{-1}(x-\overline\mu)+D$ with
    \[
        D=\tfrac14\bigl[\mu_1^{\!\top}A\mu_1+\mu_2^{\!\top}B\mu_2-(A\mu_1+B\mu_2)^{\!\top}(A+B)^{-1}(A\mu_1+B\mu_2)\bigr]=\tfrac14(\mu_1-\mu_2)^{\!\top}A(A+B)^{-1}B(\mu_1-\mu_2),
    \]
    as one checks by inserting $(A+B)^{-1}(A+B)$ in the first two terms. Since $(A(A+B)^{-1}B)^{-1}=B^{-1}(A+B)A^{-1}=\Sigma_1+\Sigma_2$, we get $D=\frac14(\mu_1-\mu_2)^{\!\top}(\Sigma_1+\Sigma_2)^{-1}(\mu_1-\mu_2)=D_{12}$. Comparing the normalising constants gives the prefactor.
\end{proof}

\subsection{Overlap integrals}

All the error terms we shall meet are integrals of a product of two distinct components against the mixture, weighted by powers of the distances to their centres. We estimate them once and for all. Throughout we write
\[
    \langle x\rangle_k\ :=\ 1+\|x-\mu_k\|\qquad(k=1,\dots,n),
\]
and every constant $C$ depends only on the indicated exponents and on $n,d,w_{\min},\lambda_{\min},\lambda_{\max}$, never on the mean vectors.

\begin{thm}\label{Theo gauss}
    Let $i\neq j$ and $a,b\geq0$. Under \eqref{eq:regimen},
    \[
        J_{ij}^{a,b}\ :=\ \int_{\set{R}^d}
        \frac{P_i(x;\theta_i)\,P_j(x;\theta_j)}{P(x;\omega,\theta)}\,
        \langle x\rangle_i^{a}\,\langle x\rangle_j^{b}\,dx
        \ \leq\ C\,\bigl(1+\|\mu_i-\mu_j\|\bigr)^{a+b}\,e^{-D_{ij}},
    \]
    with $C=C(a+b,d,w_{\min},\lambda_{\min},\lambda_{\max})$. In particular $T_{ij}:=J_{ij}^{0,0}\leq C\,e^{-D_{ij}}$.
\end{thm}

\begin{proof}
    By \eqref{ineq 3} and the inequality $2\sqrt{uv}\leq u+v$,
    \[
        \frac{P_iP_j}{P}\ \leq\ \frac{P_iP_j}{w_{\min}(P_i+P_j)}\ \leq\ \frac{\sqrt{P_iP_j}}{2w_{\min}} .
    \]
    By Lemma~\ref{lem:producto gaussianas},
    $\sqrt{P_iP_j}=c_{ij}\,e^{-D_{ij}}\,\mathcal N(x;\overline\mu,\overline\Sigma)$ with $c_{ij}=|\overline\Sigma|^{1/2}|\Sigma_i|^{-1/4}|\Sigma_j|^{-1/4}$. Since $\overline\Sigma^{-1}=\frac12(\Sigma_i^{-1}+\Sigma_j^{-1})$ lies between $\lambda_{\max}^{-1}I$ and $\lambda_{\min}^{-1}I$, we have $\lambda_{\min}I\preceq\overline\Sigma\preceq\lambda_{\max}I$, hence $c_{ij}\leq(\lambda_{\max}/\lambda_{\min})^{d/2}$.

    Next we compare the centres. From the definition of $\overline\mu$,
    \[
        \overline\mu-\mu_i=\overline\Sigma\,\tfrac12\Sigma_j^{-1}(\mu_j-\mu_i),
        \qquad\text{so}\qquad
        \|\overline\mu-\mu_i\|\leq L\,\|\mu_i-\mu_j\|,\quad L:=\frac{\lambda_{\max}}{2\lambda_{\min}},
    \]
    and the same bound holds for $\|\overline\mu-\mu_j\|$. Using $1+s+t\leq(1+s)(1+t)$ for $s,t\geq0$,
    \[
        \langle x\rangle_i\leq\bigl(1+\|x-\overline\mu\|\bigr)\bigl(1+L\|\mu_i-\mu_j\|\bigr),
    \]
    and likewise for $\langle x\rangle_j$. Therefore
    \[
        J_{ij}^{a,b}\ \leq\ \frac{(\lambda_{\max}/\lambda_{\min})^{d/2}}{2w_{\min}}\,
        \bigl(1+L\|\mu_i-\mu_j\|\bigr)^{a+b}\,e^{-D_{ij}}\;
        \set{E}_{Z\sim\mathcal N(0,\overline\Sigma)}\Bigl[\bigl(1+\|Z\|\bigr)^{a+b}\Bigr].
    \]
    Writing $Z=\overline\Sigma^{1/2}Y$ with $Y\sim\mathcal N(0,I)$, we get $\|Z\|\leq\lambda_{\max}^{1/2}\|Y\|$, so the expectation is bounded by $\set{E}\bigl[(1+\lambda_{\max}^{1/2}\|Y\|)^{a+b}\bigr]<\infty$. Finally $(1+Lr)\leq\max(1,L)(1+r)$.
\end{proof}

The polynomial factor in Theorem~\ref{Theo gauss} is always absorbed by the Gaussian factor.

\begin{lemma}\label{lem:decaimiento}
    Let $q\geq0$ and $0<\kappa<(8\lambda_{\max})^{-1}$. Under \eqref{eq:regimen}, for all $i\neq j$,
    \[
        \bigl(1+\|\mu_i-\mu_j\|\bigr)^{q}\,e^{-D_{ij}}\ \leq\ C\,e^{-\kappa S^2},
        \qquad C=C(q,\kappa,\lambda_{\max}).
    \]
\end{lemma}

\begin{proof}
    Put $r=\|\mu_i-\mu_j\|$ and $\varepsilon=(8\lambda_{\max})^{-1}-\kappa>0$. By \eqref{eq:Dij vs S}, $D_{ij}\geq r^2/(8\lambda_{\max})$, so
    \[
        (1+r)^qe^{-D_{ij}}\leq\Bigl[(1+r)^qe^{-\varepsilon r^2}\Bigr]e^{-\kappa r^2}\leq C\,e^{-\kappa r^2}\leq C\,e^{-\kappa S^2},
    \]
    with $C=\sup_{t\geq0}(1+t)^qe^{-\varepsilon t^2}<\infty$, and where the last step uses $r\geq S$.
\end{proof}

The next lemma is what makes all constants independent of the configuration of the means when $n\geq3$. It says that a polynomial weight centred at $\mu_k$ can be re-centred at any other mean $\mu_l$, provided it is multiplied by the relative mass $Q_k/P$ of the $k$-th component.

\begin{lemma}\label{lem:transferencia}
    Let $p\geq0$. Under \eqref{eq:regimen} there is $C=C(p,d,w_{\min},\lambda_{\min},\lambda_{\max})$ such that, for all $k,l$ and all $x\in\set{R}^d$,
    \[
        \frac{Q_k(x)}{P(x)}\,\langle x\rangle_k^{\,p}\ \leq\ C\,\langle x\rangle_l^{\,p}.
    \]
\end{lemma}

\begin{proof}
    For $k=l$ this is \eqref{ineq 1}. Let $k\neq l$ and put $A:=2(\lambda_{\max}/\lambda_{\min})^{1/2}\geq2$.

    If $\|x-\mu_k\|\leq A\|x-\mu_l\|$, then $\langle x\rangle_k\leq A\langle x\rangle_l$, and \eqref{ineq 1} gives the claim with $C=A^p$.

    If $\|x-\mu_k\|>A\|x-\mu_l\|$, we use $P\geq Q_l$:
    \[
        \frac{Q_k}{P}\leq\frac{Q_k}{Q_l}
        =\frac{w_k}{w_l}\Bigl(\frac{|\Sigma_l|}{|\Sigma_k|}\Bigr)^{1/2}
        \exp\Bigl(-\tfrac12(x-\mu_k)^{\!\top}\Sigma_k^{-1}(x-\mu_k)+\tfrac12(x-\mu_l)^{\!\top}\Sigma_l^{-1}(x-\mu_l)\Bigr).
    \]
    The prefactor is at most $w_{\min}^{-1}(\lambda_{\max}/\lambda_{\min})^{d/2}$. In the exponent, $(x-\mu_k)^{\!\top}\Sigma_k^{-1}(x-\mu_k)\geq\|x-\mu_k\|^2/\lambda_{\max}$, and
    \[
        (x-\mu_l)^{\!\top}\Sigma_l^{-1}(x-\mu_l)\leq\frac{\|x-\mu_l\|^2}{\lambda_{\min}}<\frac{\|x-\mu_k\|^2}{A^2\lambda_{\min}}=\frac{\|x-\mu_k\|^2}{4\lambda_{\max}} .
    \]
    Hence the exponent is at most $-\frac{3}{8\lambda_{\max}}\|x-\mu_k\|^2$, and
    \[
        \frac{Q_k}{P}\,\langle x\rangle_k^{\,p}\leq\frac{(\lambda_{\max}/\lambda_{\min})^{d/2}}{w_{\min}}\,\sup_{t\geq0}(1+t)^pe^{-3t^2/(8\lambda_{\max})}\ \leq\ C\leq C\langle x\rangle_l^{\,p}. \qedhere
    \]
\end{proof}

\subsection{\texorpdfstring{Scores}{Scores}}

Since $P=\sum_kQ_k$, the weights enter linearly and the parameters of each component enter only through that component:
\begin{equation}\label{eq:der pesos}
    \frac{\partial P}{\partial w_k}=P_k-P_n ,
\end{equation}
\begin{equation}\label{eq:der media}
    \frac{\partial\log P}{\partial\mu^k_i}=\frac{Q_k}{P}\bigl(\Sigma_k^{-1}(x-\mu_k)\bigr)_i ,
\end{equation}
\begin{equation}\label{eq:der covarianza}
    \frac{\partial\log P}{\partial(\Sigma_k)_{ij}}=\frac{Q_k}{P}\,\frac{\partial\log P_k}{\partial(\Sigma_k)_{ij}} ,
\end{equation}
where $\partial\log P_k/\partial(\Sigma_k)_{ij}$ is a polynomial of degree two in $x-\mu_k$ with coefficients polynomial in the entries of $\Sigma_k^{-1}$.

The feature of \eqref{eq:der pesos}-\eqref{eq:der covarianza} that matters is not the precise form of the scores but the following structural statement. For every multi-index $c$ in the parameters and every $k$,
\begin{equation}\label{eq:score polinomial}
    \partial^{c}Q_k\ =\ Q_k\cdot\pi_{c,k},
    \qquad
    \pi_{c,k}(x)=p_{c,k}(x-\mu_k),
\end{equation}
where $p_{c,k}$ is a polynomial of degree at most $2|c|$ whose coefficients are bounded, under \eqref{eq:regimen}, by a constant depending only on $|c|$, $d$, $w_{\min}$ and $\lambda_{\min}$. Consequently
\begin{equation}\label{eq:cota score}
    |\pi_{c,k}(x)|\ \leq\ C\,\langle x\rangle_k^{\,2|c|}\qquad(x\in\set{R}^d).
\end{equation}
It is essential that the polynomial is centred at the mean of its own component: written in powers of $x$, its coefficients would depend on $\mu_k$ and would not be bounded.

\begin{proof}[Proof of \eqref{eq:score polinomial}]
    Write $y=x-\mu_k$ and $\Lambda=\Sigma_k^{-1}$, so that $\log P_k=-\frac d2\log(2\pi)+\frac12\log|\Lambda|-\frac12y^{\!\top}\Lambda y$. Call \emph{admissible} a polynomial in $y$ whose coefficients are polynomials in the entries of $\Lambda$ and in $1/w_1,\dots,1/w_n$. Since $|\Lambda_{ab}|\leq\lambda_{\min}^{-1}$ and $1/w_a\leq w_{\min}^{-1}$ under \eqref{eq:regimen}, the coefficients of an admissible polynomial of fixed shape are bounded by a constant depending only on $\lambda_{\min}$, $w_{\min}$ and that shape. We show by induction on $|c|$ that $\partial^cP_k=P_k\,p$ with $p$ admissible of degree at most $2|c|$; the case $c=0$ is trivial. If $\partial^cP_k=P_kp$, then for one more derivative $\partial$,
    \[
        \partial(P_kp)=P_k\bigl(p\,\partial\log P_k+\partial p\bigr).
    \]
    A derivative in a weight gives $\partial\log P_k=0$ and $\partial p=0$. A derivative in $(\mu_k)_a$ gives $\partial\log P_k=(\Lambda y)_a$, of degree one, and $\partial p=-\partial_{y_a}p$. A derivative in an entry of $\Sigma_k$ along the symmetric direction $E$ gives $\partial\Lambda=-\Lambda E\Lambda$, hence $\partial\log P_k=-\frac12\tr(\Lambda E)+\frac12y^{\!\top}\Lambda E\Lambda y$, of degree two, while $\partial p$ is obtained by differentiating the coefficients of $p$, which remain polynomials in the entries of $\Lambda$. Derivatives in the parameters of another component vanish. In every case the new polynomial is admissible and its degree grows by at most two. Finally $Q_k=w_kP_k$, and $\partial_{w_a}Q_k=Q_k\cdot\frac{\delta_{ak}}{w_k}$ for $k\leq n-1$, $\partial_{w_a}Q_n=Q_n\cdot\bigl(-\frac1{w_n}\bigr)$, so the weights only contribute admissible constant factors.
\end{proof}

\subsection{\texorpdfstring{Proof of Theorem~\ref{teo warped}}{Proof of the convergence theorem}}\label{subsec:convergencia-prueba}

We prove the convergence $\boldsymbol G\to\boldsymbol B$ directly in $C^m$, for every $m$ at once. Nothing is gained by treating the metric first and its derivatives afterwards: the argument is the same, and the case $m=0$ is recovered by taking $\eta$ empty.

\begin{lemma}\label{lem:estructura derivadas}
    Let $\eta$ be a multi-index in the parameters with $|\eta|=m$. Then
    \begin{equation}\label{eq:expansion}
        \partial^{\eta}\mathcal F_{\alpha\beta}[q]
        \ =\ \sum_{\text{finite}} c\,
        \int_{\set{R}^d}
        \frac{\bigl(\partial^{c_0}q\bigr)\bigl(\partial^{c_1}q\bigr)\cdots\bigl(\partial^{c_{j+1}}q\bigr)}{q^{\,j+1}}\,dx ,
    \end{equation}
    a finite sum with integer coefficients $c$, over indices $0\leq j\leq m$ and multi-indices $c_0,\dots,c_{j+1}$ with $\sum_r|c_r|=m+2$. The expansion is purely algebraic: the coefficients and the multi-indices do not depend on $q$.
\end{lemma}

\begin{proof}
    For $m=0$ this is \eqref{eq:funcional}, with $j=0$ and $|c_0|=|c_1|=1$. Differentiating a term of the displayed shape either raises the order of one of the $\partial^{c_r}$, leaving $j$ unchanged, or differentiates the denominator, producing $-(j+1)\bigl(\partial q\bigr)/q^{\,j+2}$ times the same numerator and thus raising $j$ by one. In both cases the total order $\sum_r|c_r|$ increases by exactly one and the shape is preserved, so the claim follows by induction on $m$.
\end{proof}

Since $\partial^{c}P=\sum_k\partial^{c}Q_k$, expanding \eqref{eq:expansion} multilinearly for $q=P$ writes each of its terms as a sum over tuples $(k_0,\dots,k_{j+1})\in\{1,\dots,n\}^{j+2}$ of
\begin{equation}\label{eq:termino tupla}
    \int_{\set{R}^d}
    \frac{\bigl(\partial^{c_0}Q_{k_0}\bigr)\cdots\bigl(\partial^{c_{j+1}}Q_{k_{j+1}}\bigr)}{P^{\,j+1}}\,dx
    \ =\ \int_{\set{R}^d} Q_{k_0}\prod_{r=1}^{j+1}\frac{Q_{k_r}}{P}\cdot\prod_{r=0}^{j+1}\pi_{c_r,k_r}\,dx ,
\end{equation}
where we used \eqref{eq:score polinomial}.

\paragraph{Differentiation under the integral sign.} Fix a parameter point $\alpha^*$ and a compact neighbourhood $U$ of it on which the means stay in a ball of radius $R$ and the covariances satisfy $\lambda'I\preceq\Sigma_k\preceq\Lambda'I$ for some $0<\lambda'\leq\Lambda'$. By \eqref{ineq 1} and \eqref{eq:cota score}, the integrand of \eqref{eq:termino tupla} is bounded in absolute value by $C\,P_{k_0}(x)\prod_r\langle x\rangle_{k_r}^{2|c_r|}\leq C'(1+\|x\|)^{2(m+2)}e^{-\|x\|^2/(4\Lambda')}$ for all parameters in $U$, with $C'$ depending on $U$ (the constant of \eqref{eq:cota score} being computed with $\lambda'$ and $\min_U\min_kw_k$ in place of $\lambda_{\min}$ and $w_{\min}$); the last function is integrable. The same holds with $P$ replaced by $Q_k$ and all $k_r=k$. This dominates every integrand appearing in Lemma~\ref{lem:estructura derivadas} and its induction step, and justifies the differentiation under the integral sign performed there.

\begin{proof}[Proof of Theorem~\ref{teo warped}]
    By Proposition~\ref{prop:B intrinseco} and Lemma~\ref{lem:estructura derivadas} applied to $q=P$ and to each $q=Q_k$, the difference $\partial^{\eta}\boldsymbol G_{\alpha\beta}-\partial^{\eta}\boldsymbol B_{\alpha\beta}$ is a finite integer combination, with coefficients independent of the parameters, of expressions of two kinds: the terms \eqref{eq:termino tupla} whose tuple $(k_0,\dots,k_{j+1})$ is not constant, and, for each $k$, the difference between the constant tuple $(k,\dots,k)$ computed with denominator $P^{\,j+1}$ and the same expression with denominator $Q_k^{\,j+1}$, the latter coming from $\mathcal F[Q_k]$. The number of terms depends only on $m$, $n$ and the number of parameters, hence on $m,n,d$. Put $p_r:=2|c_r|$, so that $\sum_rp_r=2(m+2)$.

    \emph{Non-constant tuples.} There is $s\geq1$ with $k_s\neq k_0$, for otherwise all entries would equal $k_0$. By \eqref{eq:cota score}, the absolute value of the integrand of \eqref{eq:termino tupla} is at most
    \[
        C\;Q_{k_0}\langle x\rangle_{k_0}^{\,p_0}\;\cdot\;\frac{Q_{k_s}}{P}\langle x\rangle_{k_s}^{\,p_s}\;\cdot\prod_{r\notin\{0,s\}}\frac{Q_{k_r}}{P}\langle x\rangle_{k_r}^{\,p_r}.
    \]
    By Lemma~\ref{lem:transferencia} with $l=k_0$, each factor of the last product is at most $C\langle x\rangle_{k_0}^{\,p_r}$; this is the step that re-centres at $\mu_{k_0}$ the polynomial weights of all the other components. Since $Q_{k_0}Q_{k_s}/P\leq P_{k_0}P_{k_s}/P$, the term is bounded by
    \[
        C\,J_{k_0k_s}^{\,a,\,p_s},\qquad a:=\sum_{r\neq s}p_r,\qquad a+p_s=2(m+2).
    \]

    \emph{Constant tuples.} If the tuple is constant equal to $k$, the numerator of \eqref{eq:termino tupla} is $Q_k^{\,j+2}h$ with $h=\prod_r\pi_{c_r,k}$, and by \eqref{eq:cota score} $|h|\leq C\langle x\rangle_k^{\,2(m+2)}$; here all polynomials are centred at the same mean $\mu_k$. The difference to be estimated is
    \[
        \int_{\set{R}^d}Q_k^{\,j+2}\left(\frac{1}{P^{\,j+1}}-\frac{1}{Q_k^{\,j+1}}\right)h\,dx
        \ =\ \int_{\set{R}^d}Q_k\,h\left[\left(\frac{Q_k}{P}\right)^{j+1}-1\right]dx .
    \]
    Write $Q_k/P=1-\tau$ with $\tau:=\sum_{l\neq k}Q_l/P\in[0,1]$, the mass of the remaining components relative to the mixture. Since $t\mapsto t^{j+1}$ is $(j+1)$-Lipschitz on $[0,1]$, $\bigl|(1-\tau)^{j+1}-1\bigr|\leq(j+1)\tau$, and the displayed quantity is bounded in absolute value by
    \[
        (j+1)\sum_{l\neq k}\int_{\set{R}^d}\frac{Q_kQ_l}{P}\,|h|\,dx\ \leq\ C\sum_{l\neq k}J_{kl}^{\,2(m+2),\,0}.
    \]
    This is the step at which the comparison is actually made, and it requires no identification of which terms survive in the limit: the discrepancy between using $P$ and using $Q_k$ in the denominator \emph{is} an overlap, by construction.

    \emph{Conclusion.} In both cases the contribution is bounded by $C\,J_{ab}^{a',b'}$ for some $a\neq b$ and $a'+b'=2(m+2)$. By Theorem~\ref{Theo gauss} and Lemma~\ref{lem:decaimiento} with $q=2(m+2)$, each such term is at most $C\,e^{-\kappa S^2}$, with $C$ depending only on $m,\kappa,n,d,w_{\min},\lambda_{\min},\lambda_{\max}$. Summing the boundedly many terms, and using that all norms on a fixed finite-dimensional matrix space are equivalent, gives \eqref{eq:Cm}.
\end{proof}

\begin{remark}\label{rem:n=2}
    For $n=2$ every non-constant tuple only involves the two indices $k_0,k_s$, so all the polynomial weights are already centred at $\mu_{k_0}$ or $\mu_{k_s}$, and Lemma~\ref{lem:transferencia} is not needed. For $n\geq3$ a tuple may contain a third index $k_r$ whose mean is far from both $\mu_{k_0}$ and $\mu_{k_s}$. Bounding $Q_{k_r}/P$ by $1$ alone would leave the factor $\langle x\rangle_{k_r}^{p_r}$, which on the overlap region of $k_0$ and $k_s$ is of order $\|\mu_{k_r}-\mu_{k_0}\|^{p_r}$. This quantity is not controlled by $S$, because it involves the \emph{largest} distance between means rather than the smallest. Lemma~\ref{lem:transferencia} removes it by keeping $Q_{k_r}/P$ and $\langle x\rangle_{k_r}^{p_r}$ together.
\end{remark}


\begin{thebibliography}{99}

\bibitem{Andai2009}
A. Andai,
\emph{On the geometry of generalized Gaussian distributions},
J. Multivariate Anal.\ \textbf{100} (2009), 777--793.
\href{https://arxiv.org/abs/0706.0606}{arXiv:0706.0606}

\bibitem{AmariNagaoka2000}
S.-I. Amari and H. Nagaoka,
\emph{Methods of Information Geometry},
Translations of Mathematical Monographs \textbf{191}, American Mathematical Society, 2000.

\bibitem{AtkinsonMitchell1981}
C. Atkinson and A. F. S. Mitchell,
\emph{Rao's distance measure},
Sankhy\=a Ser.\ A \textbf{43} (1981), 345--365.

\bibitem{Bhatia2007}
R. Bhatia,
\emph{Positive Definite Matrices},
Princeton University Press, 2007 (Chapter 6: the geometry of $\Pos_d$ with the affine-invariant metric).

\bibitem{BottcherWenzel2005}
A. B\"ottcher and D. Wenzel,
\emph{How big can the commutator of two matrices be and how big is it typically?},
Linear Algebra Appl.\ \textbf{403} (2005), 216--228.
\href{https://doi.org/10.1016/j.laa.2005.02.012}{doi:10.1016/j.laa.2005.02.012}

\bibitem{BottcherWenzel2008}
A. B\"ottcher and D. Wenzel,
\emph{The Frobenius norm and the commutator},
Linear Algebra Appl.\ \textbf{429} (2008), 1864--1885.
\href{https://doi.org/10.1016/j.laa.2008.05.020}{doi:10.1016/j.laa.2008.05.020}

\bibitem{CalvoOller1990}
M. Calvo and J. M. Oller,
\emph{A distance between multivariate normal distributions based in an embedding into the Siegel group},
J. Multivariate Anal.\ \textbf{35} (1990), 223--242.
\href{https://doi.org/10.1016/0047-259X(90)90026-E}{doi:10.1016/0047-259X(90)90026-E}

\bibitem{CostaSantosStrapasson2015}
S. I. R. Costa, S. A. Santos and J. E. Strapasson,
\emph{Fisher information distance: a geometrical reading},
Discrete Appl.\ Math.\ \textbf{197} (2015), 59--69.

\bibitem{CriscitielloBoumal2022}
C. Criscitiello and N. Boumal,
\emph{An accelerated first-order method for non-convex optimization on manifolds},
Found.\ Comput.\ Math.\ (2022).
\href{https://doi.org/10.1007/s10208-022-09573-9}{doi:10.1007/s10208-022-09573-9};
\href{https://arxiv.org/abs/2008.02252}{arXiv:2008.02252}

\bibitem{CheegerEbin}
J. Cheeger and D. G. Ebin,
\emph{Comparison Theorems in Riemannian Geometry},
North-Holland, 1975; reprinted AMS Chelsea, 2008. (Rauch comparison and conjugate points.)

\bibitem{doCarmo1992}
M. P. do Carmo,
\emph{Riemannian Geometry},
Birkh\"auser, 1992. (Gauss equation, de Rham decomposition, symmetric spaces.)

\bibitem{GlobkeQuirogaBarranco2021}
W. Globke and R. Quiroga-Barranco,
\emph{Information geometry and asymptotic geodesics on the space of normal distributions},
Information Geometry \textbf{4} (2021), 131--153.
\href{https://arxiv.org/abs/1904.12921}{arXiv:1904.12921}

\bibitem{Helgason}
S. Helgason,
\emph{Differential Geometry, Lie Groups, and Symmetric Spaces},
Academic Press, 1978; reprinted AMS Graduate Studies in Mathematics \textbf{34}, 2001.

\bibitem{LovricMinOoRuh2000}
M. Lovri\v{c}, M. Min-Oo and E. A. Ruh,
\emph{Multivariate normal distributions parametrized as a Riemannian symmetric space},
J. Multivariate Anal.\ \textbf{74} (2000), 36--48.

\bibitem{Moakher2005}
M. Moakher,
\emph{A differential geometric approach to the geometric mean of symmetric positive-definite matrices},
SIAM J. Matrix Anal.\ Appl.\ \textbf{26} (2005), 735--747.

\bibitem{Nielsen2023a}
F. Nielsen,
\emph{A simple approximation method for the Fisher-Rao distance between multivariate normal distributions},
Entropy \textbf{25} (2023), 654.
\href{https://www.ncbi.nlm.nih.gov/pmc/articles/PMC10137715/}{PMC10137715}

\bibitem{Nielsen2023b}
F. Nielsen,
\emph{Fisher-Rao distance and pullback SPD cone distances between multivariate normal distributions},
preprint,
\href{https://arxiv.org/abs/2307.10644}{arXiv:2307.10644}

\bibitem{ONeill1966}
B. O'Neill,
\emph{The fundamental equations of a submersion},
Michigan Math.\ J.\ \textbf{13} (1966), 459--469.

\bibitem{Rao1945}
C. R. Rao,
\emph{Information and the accuracy attainable in the estimation of statistical parameters},
Bull.\ Calcutta Math.\ Soc.\ \textbf{37} (1945), 81--91.

\bibitem{SatoSugawaKawaguchi1979}
Y. Sato, K. Sugawa and M. Kawaguchi,
\emph{The geometrical structure of the parameter space of the two-dimensional normal distribution},
Rep.\ Math.\ Phys.\ \textbf{16} (1979), no.~1, 111--119.

\bibitem{Skovgaard1984}
L. T. Skovgaard,
\emph{A Riemannian geometry of the multivariate normal model},
Scand.\ J. Statist.\ \textbf{11} (1984), no.~4, 211--223.
\href{https://www.jstor.org/stable/4615960}{JSTOR:4615960}

\bibitem{Skovgaard1981}
L. T. Skovgaard,
\emph{A Riemannian geometry of the multivariate normal model},
Research Report 81/3, Statistical Research Unit, Danish Medical Research Council and Danish Social Science Research Council, 1981.

\bibitem{VongJin2008}
S.-W. Vong and X.-Q. Jin,
\emph{Proof of B\"ottcher and Wenzel's conjecture},
Oper.\ Matrices \textbf{2} (2008), 435--442.

\bibitem{ay2017information}
N.~Ay, J.~Jost, H.~V.~L\^e and L.~Schwachh\"ofer,
\emph{Information Geometry},
Ergebnisse der Mathematik und ihrer Grenzgebiete 64, Springer, 2017.

\bibitem{bishop1969manifolds}
R.~L.~Bishop and B.~O'Neill,
\emph{Manifolds of negative curvature},
Trans.\ Amer.\ Math.\ Soc.\ \textbf{145} (1969), 1--49.

\bibitem{dobarro2005curvature}
F.~Dobarro and B.~\"Unal,
\emph{Curvature of multiply warped products},
J. Geom.\ Phys.\ \textbf{55} (2005), no.~1, 75--106.

\bibitem{lee1997riemannian}
J.~M.~Lee,
\emph{Riemannian Manifolds: An Introduction to Curvature},
Graduate Texts in Mathematics 176, Springer, 1997.

\bibitem{o1983semi}
B.~O'Neill,
\emph{Semi-Riemannian Geometry, with Applications to Relativity},
Academic Press, 1983.

\bibitem{unal2000multiply}
B.~\"Unal,
\emph{Multiply warped products},
J. Geom.\ Phys.\ \textbf{34} (2000), no.~3--4, 287--301.

% \bibitem{CompanionOpt}
% [Authors], % TODO
% \emph{Inexact and block Riemannian gradient descent on the Gaussian manifold},
% in preparation.

\bibitem{AbramowitzStegun1964}
M. Abramowitz and I. A. Stegun (eds.),
\emph{Handbook of Mathematical Functions},
National Bureau of Standards, Applied Mathematics Series \textbf{55}, 1964.

\bibitem{Banach1938}
S. Banach,
\emph{\"Uber homogene Polynome in $(L^2)$},
Studia Math.\ \textbf{7} (1938), 36--44.

\bibitem{Brown1986}
L. D. Brown,
\emph{Fundamentals of Statistical Exponential Families, with Applications in Statistical Decision Theory},
IMS Lecture Notes--Monograph Series \textbf{9}, Institute of Mathematical Statistics, 1986.

\bibitem{Cartan1938}
\'E. Cartan,
\emph{Familles de surfaces isoparam\'etriques dans les espaces \`a courbure constante},
Ann.\ Mat.\ Pura Appl.\ \textbf{17} (1938), 177--191.

\bibitem{Cartan1939}
\'E. Cartan,
\emph{Sur des familles remarquables d'hypersurfaces isoparam\'etriques dans les espaces sph\'eriques},
Math.\ Z.\ \textbf{45} (1939), 335--367.

\bibitem{CecilRyan2015}
T. E. Cecil and P. J. Ryan,
\emph{Geometry of Hypersurfaces},
Springer Monographs in Mathematics, Springer, 2015.

\bibitem{Duistermaat2001}
J. J. Duistermaat,
\emph{On Hessian Riemannian structures},
Asian J. Math.\ \textbf{5} (2001), 79--91.

\bibitem{Folland2001}
G. B. Folland,
\emph{How to integrate a polynomial over a sphere},
Amer.\ Math.\ Monthly \textbf{108} (2001), 446--448.

\bibitem{LeBrigantPuechmorel2019}
A. Le Brigant and S. Puechmorel,
\emph{The Fisher-Rao geometry of beta distributions applied to the study of canonical moments},
preprint (2019),
\href{https://arxiv.org/abs/1904.08247}{arXiv:1904.08247}.

\bibitem{LeBrigantPrestonPuechmorel2021}
A. Le Brigant, S. C. Preston and S. Puechmorel,
\emph{Fisher-Rao geometry of Dirichlet distributions},
Differential Geom.\ Appl.\ \textbf{74} (2021), 101702.
\href{https://arxiv.org/abs/2005.05608}{arXiv:2005.05608}

\bibitem{Muirhead1982}
R. J. Muirhead,
\emph{Aspects of Multivariate Statistical Theory},
Wiley, 1982.

\bibitem{Munzner1980}
H. F. M\"unzner,
\emph{Isoparametrische Hyperfl\"achen in Sph\"aren},
Math.\ Ann.\ \textbf{251} (1980), 57--71.

\bibitem{Qi2021}
F. Qi,
\emph{Lower bound of sectional curvature of Fisher-Rao manifold of beta distributions and complete monotonicity of functions involving polygamma functions},
Results Math.\ \textbf{76} (2021), no.~4, Paper No.~217.
\href{https://doi.org/10.1007/s00025-021-01530-2}{doi:10.1007/s00025-021-01530-2}

\bibitem{Qi2026}
F. Qi,
\emph{Convexity of a ratio function involving polygamma functions and monotonicity of the sectional curvature of the Fisher-Rao manifold},
preprint (2026),
\href{https://arxiv.org/abs/2609.10628}{arXiv:2609.10628}.

\bibitem{Shima2007}
H. Shima,
\emph{The Geometry of Hessian Structures},
World Scientific, 2007.

\bibitem{Totaro2004}
B. Totaro,
\emph{The curvature of a Hessian metric},
Internat.\ J. Math.\ \textbf{15} (2004), 369--391.

\bibitem{vanderCorputSchaake1935}
J. G. van der Corput and G. Schaake,
\emph{Ungleichungen f\"ur Polynome und trigonometrische Polynome},
Compositio Math.\ \textbf{2} (1935), 321--361.


\bibitem{ArvanitidisGonzalezDuque2022}
G. Arvanitidis, M. Gonz\'alez-Duque, A. Pouplin, D. Kalatzis and S. Hauberg,
\emph{Pulling back information geometry},
Proceedings of the 25th International Conference on Artificial Intelligence and Statistics (AISTATS), PMLR \textbf{151} (2022), 4872--4894.

\bibitem{Boumal2023}
N. Boumal,
\emph{An introduction to optimization on smooth manifolds},
Cambridge University Press, Cambridge, 2023.

\bibitem{OllivierArnoldAugerHansen2017}
Y. Ollivier, L. Arnold, A. Auger and N. Hansen,
\emph{Information-geometric optimization algorithms: a unifying picture via invariance principles},
J. Mach.\ Learn.\ Res.\ \textbf{18} (2017), no.~18, 1--65.

\bibitem{PineleStrapassonCosta2020}
J. Pinele, J. E. Strapasson and S. I. R. Costa,
\emph{The Fisher-Rao distance between multivariate normal distributions: special cases, bounds and applications},
Entropy \textbf{22} (2020), no.~4, Art.~404.

\bibitem{Amari1998}
S. Amari,
\emph{Natural gradient works efficiently in learning},
Neural Comput.\ \textbf{10} (1998), no.~2, 251--276.


\bibitem{ChenHuangHuangReichStuart2023}
Y. Chen, D. Z. Huang, J. Huang, S. Reich and A. M. Stuart,
\emph{Gradient flows for sampling: mean-field models, Gaussian approximations and affine invariance},
preprint, arXiv:2302.11024, 2023.

\bibitem{HoJainAbbeel2020}
J. Ho, A. Jain and P. Abbeel,
\emph{Denoising diffusion probabilistic models},
Advances in Neural Information Processing Systems \textbf{33} (2020), 6840--6851.


\bibitem{KhanRue2023}
M. E. Khan and H. Rue,
\emph{The Bayesian learning rule},
J. Mach.\ Learn.\ Res.\ \textbf{24} (2023), no.~281, 1--46.

\bibitem{KingmaWelling2014}
D. P. Kingma and M. Welling,
\emph{Auto-encoding variational Bayes},
International Conference on Learning Representations (ICLR), 2014.


\bibitem{LinSchmidtKhan2020}
W. Lin, M. Schmidt and M. E. Khan,
\emph{Handling the positive-definite constraint in the Bayesian learning rule},
Proceedings of the 37th International Conference on Machine Learning (ICML), PMLR \textbf{119} (2020), 6116--6126.

\bibitem{Lipman2023}
Y. Lipman, R. T. Q. Chen, H. Ben-Hamu, M. Nickel and M. Le,
\emph{Flow matching for generative modeling},
International Conference on Learning Representations (ICLR), 2023.

\bibitem{Martens2020}
J. Martens,
\emph{New insights and perspectives on the natural gradient method},
J. Mach.\ Learn.\ Res.\ \textbf{21} (2020), no.~146, 1--76.

\bibitem{RezendeMohamedWierstra2014}
D. J. Rezende, S. Mohamed and D. Wierstra,
\emph{Stochastic backpropagation and approximate inference in deep generative models},
Proceedings of the 31st International Conference on Machine Learning (ICML), PMLR \textbf{32} (2014), 1278--1286.

\bibitem{SohlDickstein2015}
J. Sohl-Dickstein, E. Weiss, N. Maheswaranathan and S. Ganguli,
\emph{Deep unsupervised learning using nonequilibrium thermodynamics},
Proceedings of the 32nd International Conference on Machine Learning (ICML), PMLR \textbf{37} (2015), 2256--2265.

\bibitem{Song2021}
Y. Song, J. Sohl-Dickstein, D. P. Kingma, A. Kumar, S. Ermon and B. Poole,
\emph{Score-based generative modeling through stochastic differential equations},
International Conference on Learning Representations (ICLR), 2021.


\bibitem{ZhangSra2016}
H. Zhang and S. Sra,
\emph{First-order methods for geodesically convex optimization},
Conference on Learning Theory (COLT), PMLR \textbf{49} (2016), 1617--1638.


\bibitem{AmariArmstrong2014}
S. Amari and J. Armstrong,
\emph{Curvature of Hessian manifolds},
Differential Geom.\ Appl.\ \textbf{33} (2014), 1--12.

\bibitem{AyJostLeSchwachhofer2015}
N. Ay, J. Jost, H. V. L\^e and L. Schwachh\"ofer,
\emph{Information geometry and sufficient statistics},
Probab.\ Theory Related Fields \textbf{162} (2015), no.~1--2, 327--364.

\bibitem{Louis1982}
T. A. Louis,
\emph{Finding the observed information matrix when using the EM algorithm},
J. Roy.\ Statist.\ Soc.\ Ser.~B \textbf{44} (1982), no.~2, 226--233.

\bibitem{MaXuJordan2000}
J. Ma, L. Xu and M. I. Jordan,
\emph{Asymptotic convergence rate of the EM algorithm for Gaussian mixtures},
Neural Comput.\ \textbf{12} (2000), no.~12, 2881--2907.

\bibitem{Opozda2016}
B. Opozda,
\emph{A sectional curvature for statistical structures},
Linear Algebra Appl.\ \textbf{497} (2016), 134--161.

\bibitem{Opozda2022}
B. Opozda,
\emph{Some inequalities and applications of Simons' type formulas in Riemannian, affine, and statistical geometry},
J. Geom.\ Anal.\ \textbf{32} (2022), no.~4, Paper No.~108.

\bibitem{OrchardWoodbury1972}
T. Orchard and M. A. Woodbury,
\emph{A missing information principle: theory and applications},
in: Proceedings of the Sixth Berkeley Symposium on Mathematical Statistics and Probability, Vol.~1, University of California Press, Berkeley, 1972, 697--715.

\end{thebibliography}
\end{document}